\documentclass{article}

    \usepackage[utf8]{inputenc}
    \usepackage[T1]{fontenc}
    \usepackage{amsfonts}
    \usepackage{amsmath}
    \usepackage{amsthm}
    \usepackage{amssymb}
    \usepackage{newpxtext,eulerpx}
    \usepackage{comment}
    \usepackage{mathtools}
    \usepackage{subcaption}
    \usepackage{enumitem}
    \usepackage[title]{appendix}
        \AtBeginEnvironment{appendices}{\crefalias{section}{appendix}}
    \usepackage[colorlinks=true, linkcolor=MidnightBlue, citecolor=magenta, filecolor=magenta, urlcolor=Gray]{hyperref}
    \PassOptionsToPackage{hyphens}{url}
    \usepackage{epigraph}
    \usepackage{bm}
    \usepackage[dvipsnames]{xcolor}
    \usepackage[noabbrev,nameinlink,capitalise]{cleveref}
    \usepackage[backend=biber,style=alphabetic]{biblatex}
    \usepackage{tikz}
        \usetikzlibrary{cd}
        \usetikzlibrary{
            calc,
            arrows,
            }
        \tikzset{every picture/.style=very thick}
        \tikzset{marked/.style = {shape=circle,draw,fill=black,inner sep=1.25pt, outer sep=1.25pt}}
        \tikzset{branch/.style = {shape=circle,draw,fill=white,inner sep=1.5pt, outer sep=1.25pt}}
        
\def\forkindep{\mathrel{\raise0.2ex\hbox{\ooalign{\hidewidth$\vert$\hidewidth\cr\raise-0.9ex\hbox{$\smile$}}}}}

    \newcounter{intro}
    \theoremstyle{plain}
        \newtheorem{theorem}{Theorem}[section]
        \newtheorem{corollary}[theorem]{Corollary}
        \newtheorem{lemma}[theorem]{Lemma}
        \newtheorem{proposition}[theorem]{Proposition}
        \newtheorem{introproposition}[intro]{Proposition}

        \newtheorem{introtheorem}[intro]{Theorem}
        \newtheorem{introcorollary}[intro]{Corollary}
    \theoremstyle{definition}
        \newtheorem{definition}[theorem]{Definition}
        \newtheorem{example}[theorem]{Example}

        \newtheorem{setup}[theorem]{Setup}
            \crefname{setup}{Setup}{Setup}

        \newtheorem{introdefinition}[intro]{Definition}
    \theoremstyle{remark}
        \newtheorem{remark}[theorem]{Remark}

    \DeclareEmphSequence{\bfseries}
    \newcommand{\tune}{\star}
    
    \DeclareMathOperator{\Aut}{Aut}
    
    \DeclareMathOperator{\Ker}{Ker}
    \DeclareMathOperator{\Arg}{Arg}
    \DeclareMathOperator{\Sym}{Sym}
    
    \DeclareMathOperator{\Homeo}{Homeo}
    \DeclareMathOperator{\Br}{Br}
    \DeclareMathOperator{\Ends}{Ends}
    \DeclareMathOperator{\orb}{orb}
    \newcommand{\DyadEnds}{\Ends_2}

    \DeclareMathOperator{\CP}{CP}
    \DeclareMathOperator{\CCP}{CCP}
    \DeclareMathOperator{\NRC}{NRC}
    \newcommand{\Circles}{\mathcal{C}}
    \newcommand{\CM}{\mathcal{CM}}
    \newcommand{\N}{\mathbf{N}}
    \newcommand{\Z}{\mathbf{Z}}
    \newcommand{\Q}{\mathbf{Q}}

    \newcommand{\RR}{\mathbf{R}}
    \newcommand{\C}{\mathbf{C}}
    \newcommand{\U}{\mathcal{U}}
    \newcommand{\K}{\mathcal{K}}
    \newcommand{\M}{\mathcal{M}}

    \DeclareMathOperator{\order}{ord}

\title{Homeomorphism types and groups\\of hyperbolic quadratic Julia sets}
\author{Bruno Duchesne \and Matteo Tarocchi}
\date{}

\hypersetup{hypertexnames=false}

\begin{document}

\maketitle

\begin{abstract}
In this paper, we classify all hyperbolic quadratic Julia sets up to homeomorphism. We prove that the homeomorphism types are obtained in a unique minimalist way by tuning rabbits and UFOs finitely many times. The latter forms a class of Julia sets that we introduce, study and characterize. This class includes the Airplane and many others yet unidentified Julia sets.

This minimalist decomposition is reflected in the homeomorphism groups of these spaces. We prove that these groups are obtained by iterating the kaleidoscopic or universal construction for groups acting on dendrites or regular trees with prescribed local action.
More precisely, the local actions are stabilizers of countable dense subsets of endpoints of dendrites or trees.

As a consequence, these groups are simple (except in one case) non-Archimedean Polish groups and they are oligomorphic if and only the leftmost term in the minimalist decomposition is primitive.
\end{abstract}

\epigraph{You saw exactly what I saw in the sky tonight. What do you think they were?}{\textit{Fox Mulder}}

\section{Introduction}

\subsection{Hyperbolic quadratic Julia sets and tuning}
\label{sub:hyperbolic:Julia:sets}

\begin{figure}\centering
    \includegraphics{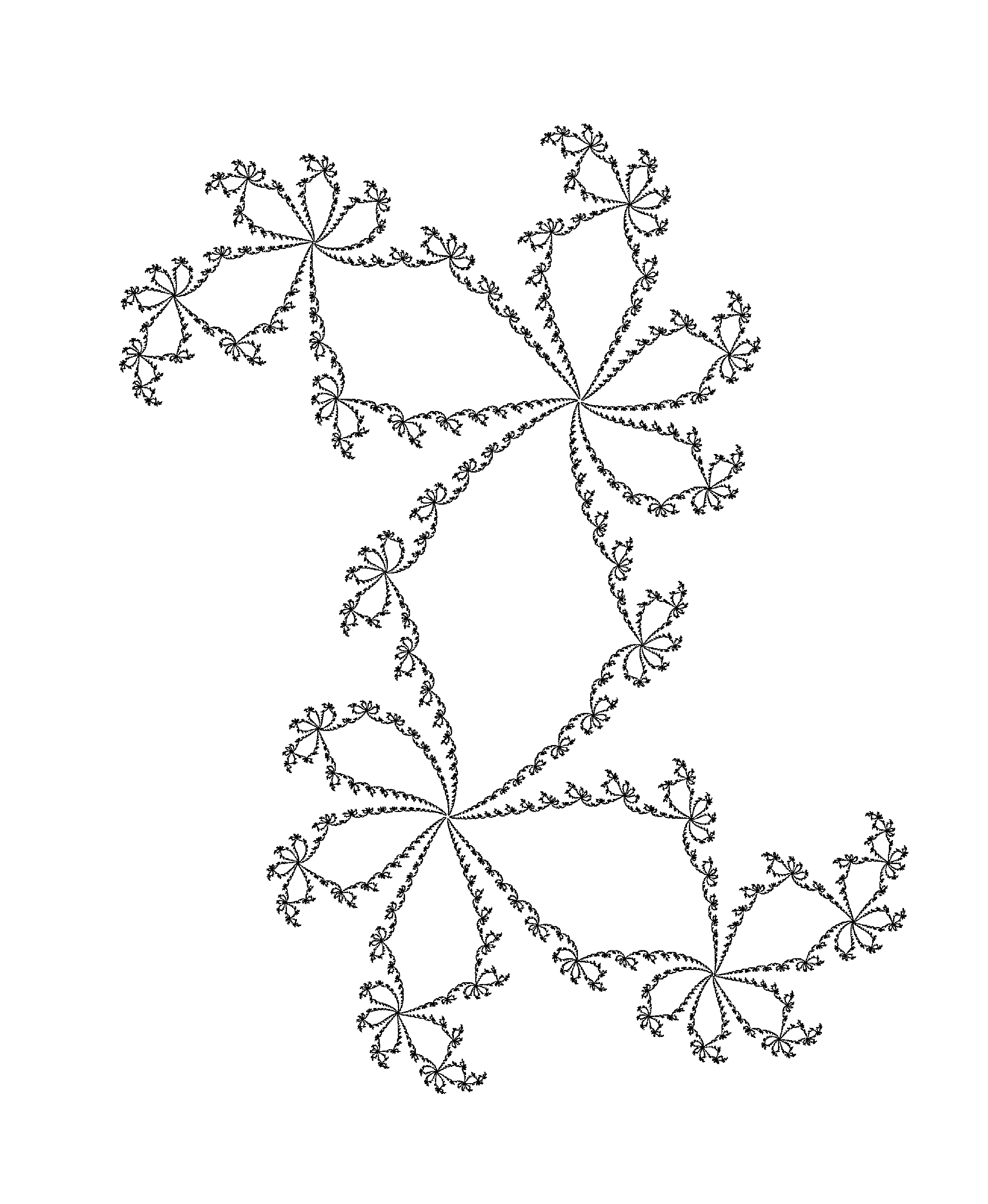}
    \caption{A 5-rabbit ($c\simeq0,3795+0,3349i$).}
    \label{fig:5-rabbit}
\end{figure}

\begin{figure}\centering
    \includegraphics[width=\textwidth]{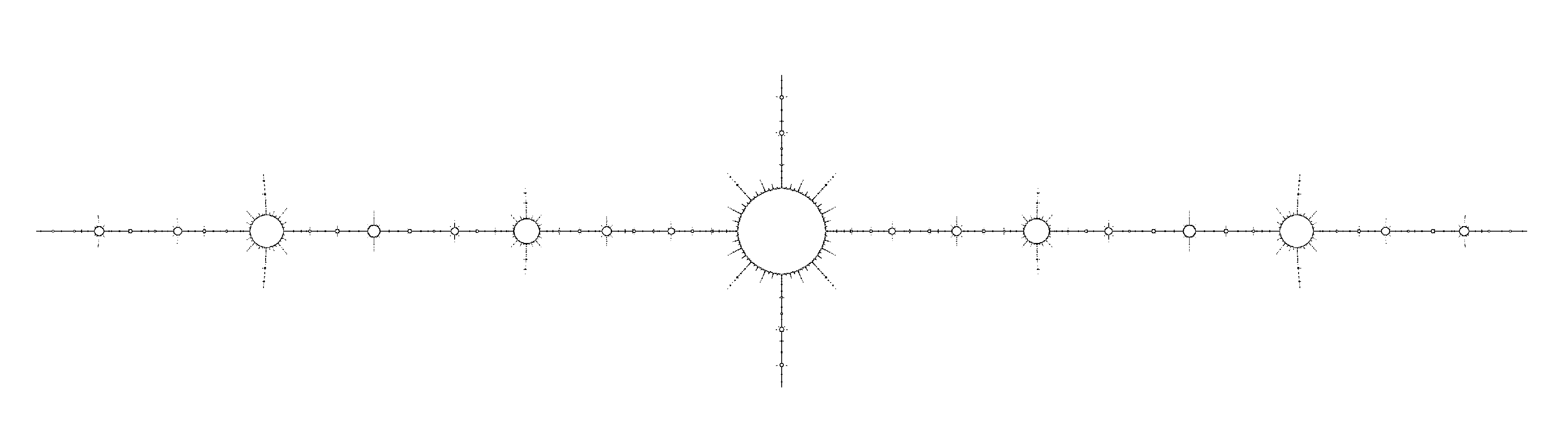}
    \caption{The Airplane Julia set, which is a UFO with empty order set ($c\simeq-1,7548$).}
    \label{fig:airplane}
\end{figure}

Any complex number $c$ gives rise to a dynamical system by iterating the quadratic polynomial map $f_c\colon z\mapsto z^2+c$. The \emph{filled Julia set} $K_c$ is the set of points $z\in\C$ with bounded orbit. The \emph{Julia set} $J_c$ is where the dynamics is chaotic and it coincides with the topological boundary of $K_c$. The Mandelbrot set $\M$ is the subset of parameters $c$ such that $J_c$ is connected. The topology of $\M$ is still mysterious in some aspects, in particular its local connectedness is not known, but some parts are known to behave nicely. The parameter $c\in\M$ is \emph{hyperbolic} if $f_c$ has an attracting periodic orbit, i.e. there is $z\in K_c$ and $n\in \N$ such that $f_c^n(z)=z$ and $|(f_c^n)'(z)|<1$. Well-known examples of Julia sets of hyperbolic parameters are given by rabbits and the airplane Julia sets (\cref{fig:5-rabbit} and \cref{fig:airplane}).  We refer to \cite{Douady-Hubbard-English} as general reference on quadratic Julia sets.

The goal of this paper is to understand the homeomorphism type and the homeomorphism group of $J_c$ for every hyperbolic parameter $c$. That is, we consider $J_c$ purely as a topological space and no more as a dynamical system. This extends, in full generality, the study of the specific cases of airplanes and rabbits done in \cite{HomeoABC}.
On the space of hyperbolic parameters, the period of the attracting orbit is locally constant and thus constant on connected components. These connected components are called hyperbolic components of $\M$ and each of them is parametrized by the multiplier $(f_c^n)'(z)$ of the $n$-periodic point $z$. In particular, the parameter in the hyperbolic component with vanishing multiplier is called the \emph{center} of the hyperbolic component, the \emph{root} of the component is the point on the boundary with multiplier $1$. The component is \emph{primitive}, and by extension its center is said to be primitive as well if the root belongs to the boundary of a unique hyperbolic component. For example, the component that includes $0$ is primitive, but the ones attached to it are not.

Let us denote by $\CM\subset\M$ the set of all centers of hyperbolic components. By stability of hyperbolic systems \cite[Theorem 4.4]{McMullen-renormalization}, for each hyperbolic parameter $c$, its Julia set $J_c$ is homeomorphic to the one of the center of the corresponding component. So we reduce our study of homeomorphism types and groups of Julia sets of hyperbolic parameters to the ones of Julia sets of centers.

\begin{figure}
    \centering%
    \includegraphics[width=.5\textwidth]{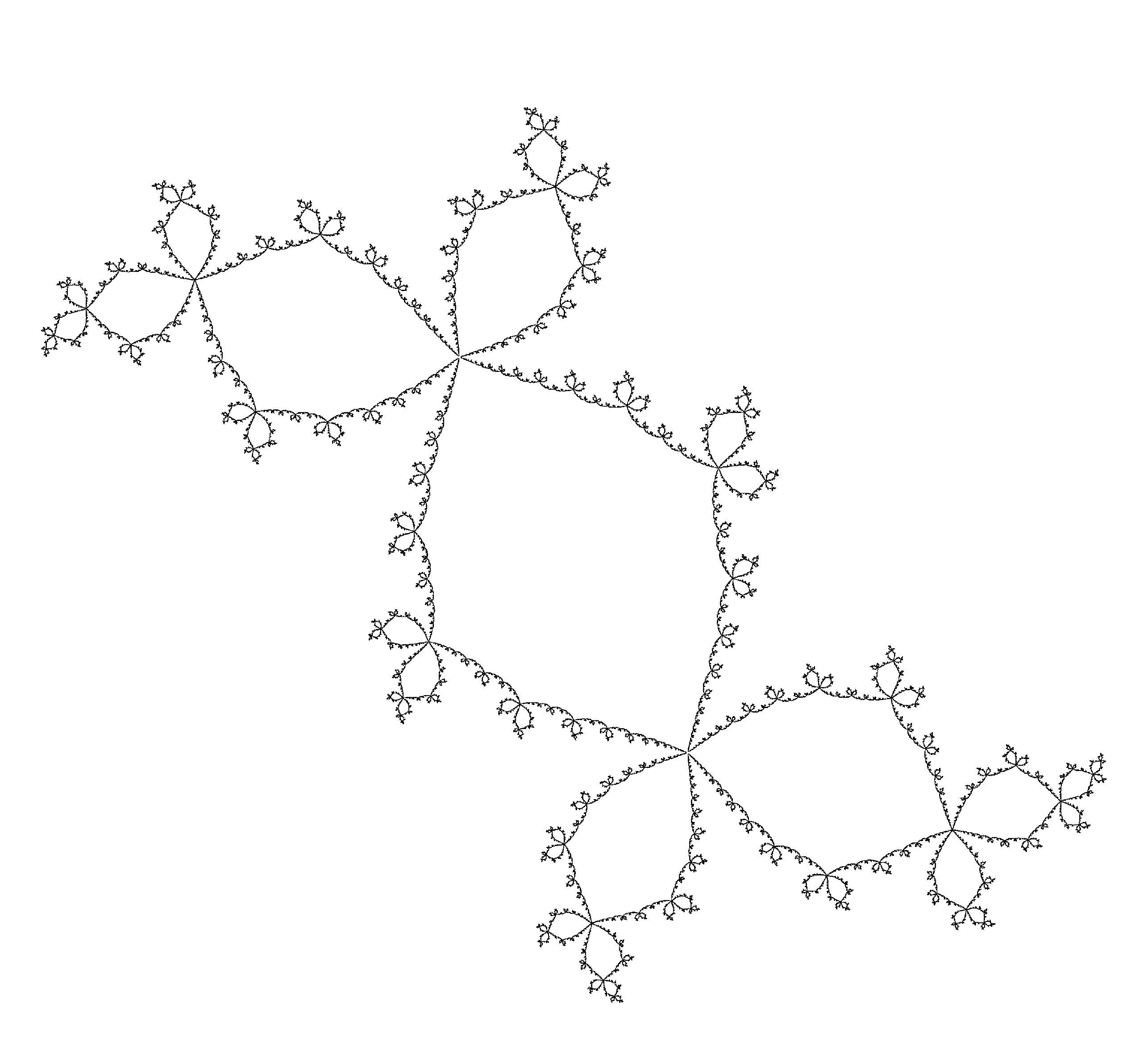}%
    \hfill%
    \includegraphics[width=.5\textwidth]{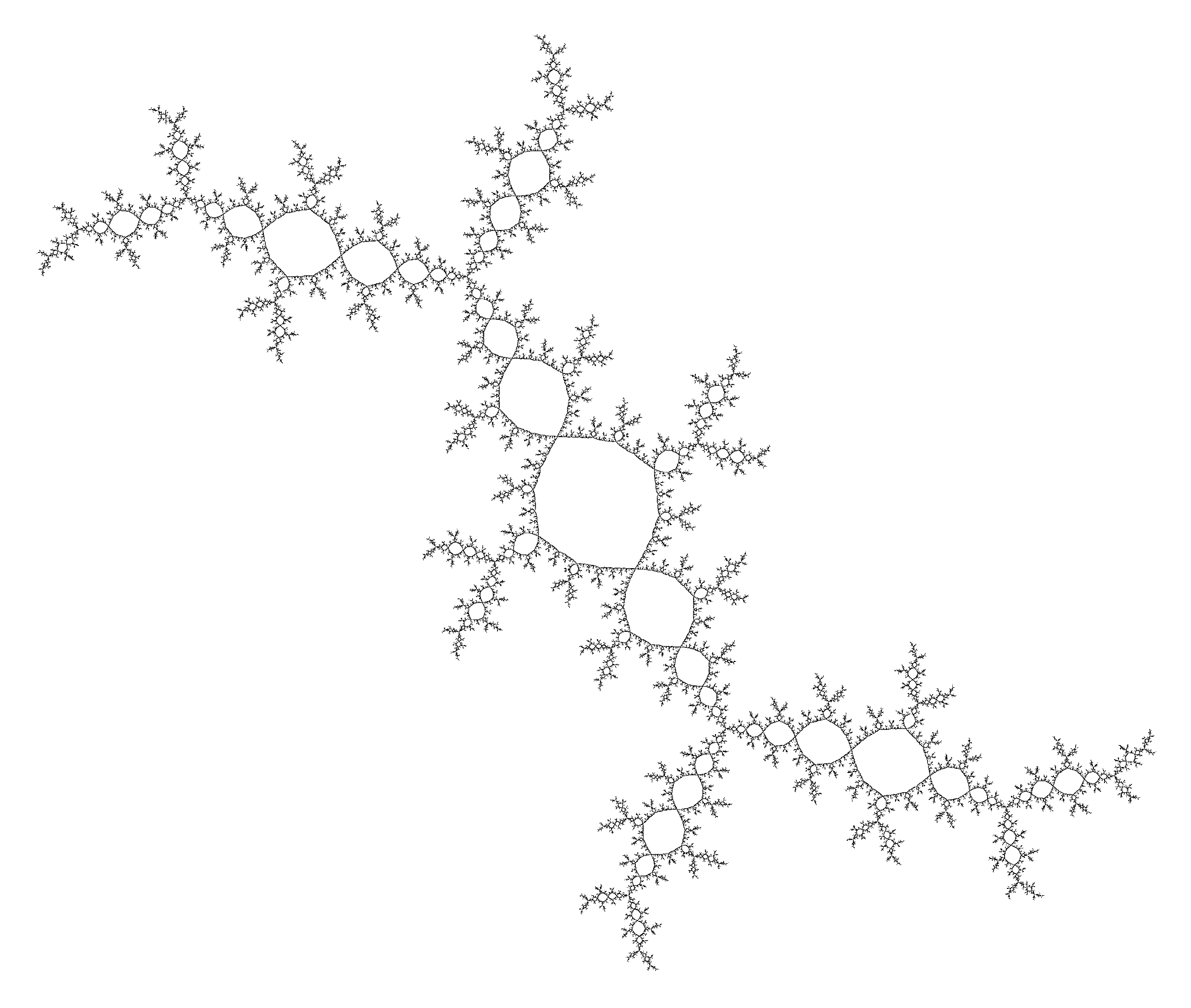}%
    \caption{The Douady rabbit ($z\simeq-0,1260+0,7425i$) beside the Douady rabbit tuned by the Basilica ($z\simeq-0,1138+0,8603i$)}
    \label{fig:R3:by:B}
\end{figure}

To explain the visual observation that one finds copies of the Mandelbrot set in itself (see \cref{fig:mandelbrot_small_copy}), Douady and Hubbard introduced the \emph{tuning  operation} in \cite{Douady-Hubbard-1985} (see \cref{app:douady_tuning_theorem} for details about this construction). This defines a binary operation $(c_1,c_2)\mapsto c_1\tune c_2$ on $\CM$. There are two important points for us about tuning.
\begin{enumerate}
    \item There is a description of the Julia set $J_{c_1\tune c_2}$ built from the Julia sets $J_{c_1}$ and $J_{c_2}$: the Julia set $J_{c_1\tune c_2}$ is obtained by replacing each circle of $J_{c_1}$ by a copy of $J_{c_2}$ (see \cref{fig:R3:by:B} for a simple example and \cite{animation} for an animation that illustrates a tuning of the Basilica by the Douady rabbit).
    \item The tuning operation defines a structure of a free monoid on $\CM$. This was claimed by Milnor in \cite{Milnor-1989} and we prove it in \cref{prop:CM:free}. In particular, the tuning operation is associative and any $c\in\CM$ has a unique decomposition into irreducible parameters.
\end{enumerate}


So, to understand homeomorphism types of hyperbolic Julia sets, we proceed in two steps. First, we need to identify exactly what the Julia sets of irreducible parameters are. Second, we figure out how to recover (if possible) the factors of the decomposition from purely topological arguments.

\subsection{UFOs}

Among Julia sets of irreducible parameters, the basilica, the Douady rabbit and their siblings, simply called rabbits in \cite[Definition A]{HomeoABC} (see \cref{fig:5-rabbit} for example), are well known, but there are many more irreducible Julia sets. 

To describe all irreducible parameters, we need to introduce a class of topological spaces. The following definition encompasses the one of airplanes \cite[Definition B]{HomeoABC} and includes objects that have not been previously identified. Let us recall that a Peano continuum is a connected, locally connected, compact metrizable space. The \emph{order} of a point is the number of connected components in its complement, a \emph{cut point} is a point with order at least 2 and if it has order at least 3, it is a \emph{branch point}. If $X$ is a Peano continuum, a circle of $X$ is a subspace homeomorphic to $S^1$.

\begin{introdefinition}[\cref{thm:UFOs}]
Let $S$ a finite subset of $\N_{\geq3}$. A \emph{UFO with order set }$S$ (or an $S$-UFO for short) is a Peano continuum $J$ such that:
\begin{enumerate}
    \item The set of all cut points in $J$ that belong to circles is dense in that circle.
    \item If two points in $J$ do not belong to a common circle, they are separated by a  circle and, for every $s\in S$, by a point of order $s$.
    \item Any two distinct circles are disjoint.
    \item Every branch point has order in  $S$.
    \item Every point on a circle has order at most 2.
\end{enumerate}
\end{introdefinition}

\begin{figure}\centering
    \includegraphics[width=.8\textwidth]{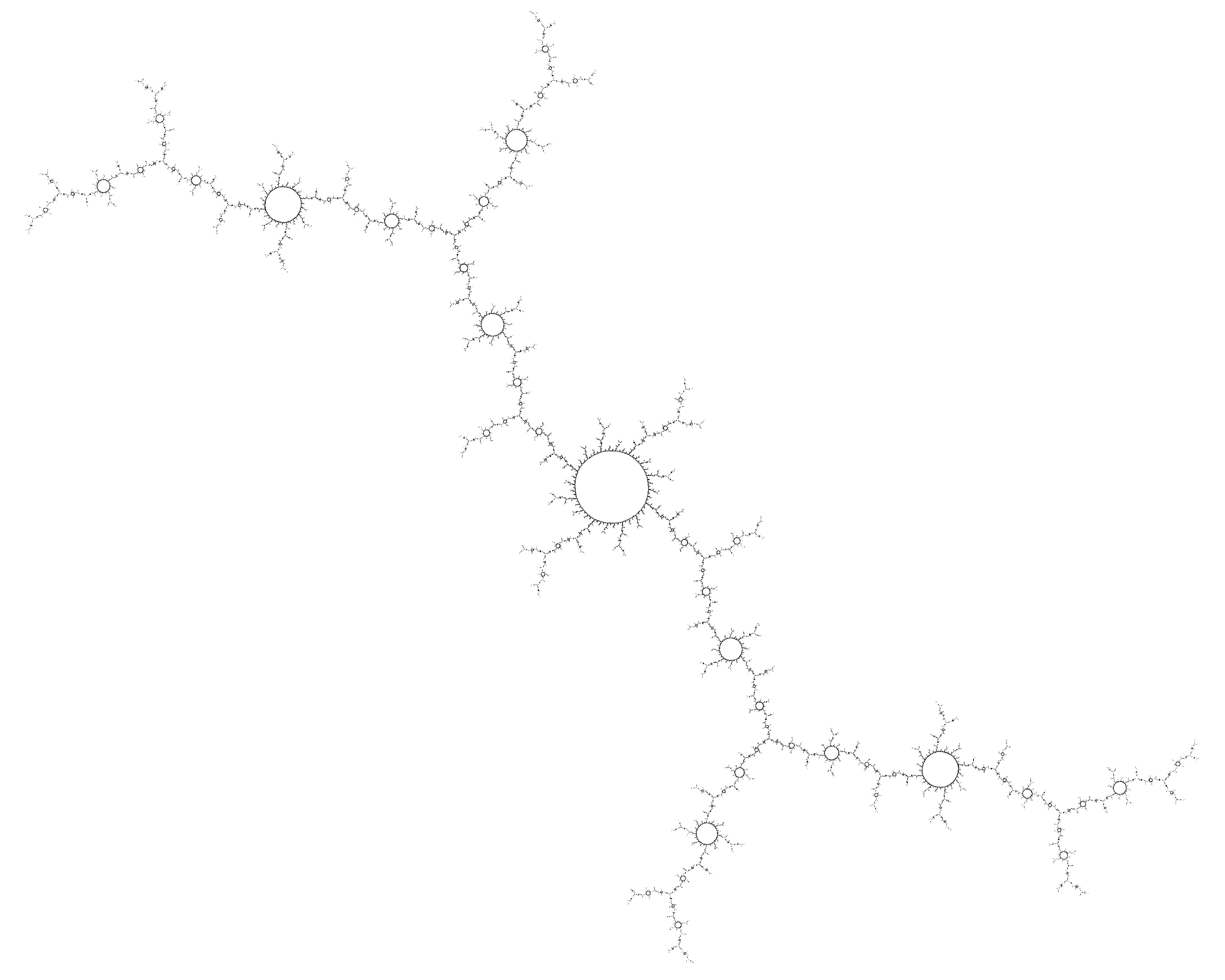}
    \caption{The Kokopelli Julia set which is a UFO with order set $\{3\}$ ($c\simeq0,-1566+1,0322i$).}
    \label{fig:kokopelli}
\end{figure}

\begin{figure}\centering
    \includegraphics[width=.75\textwidth]{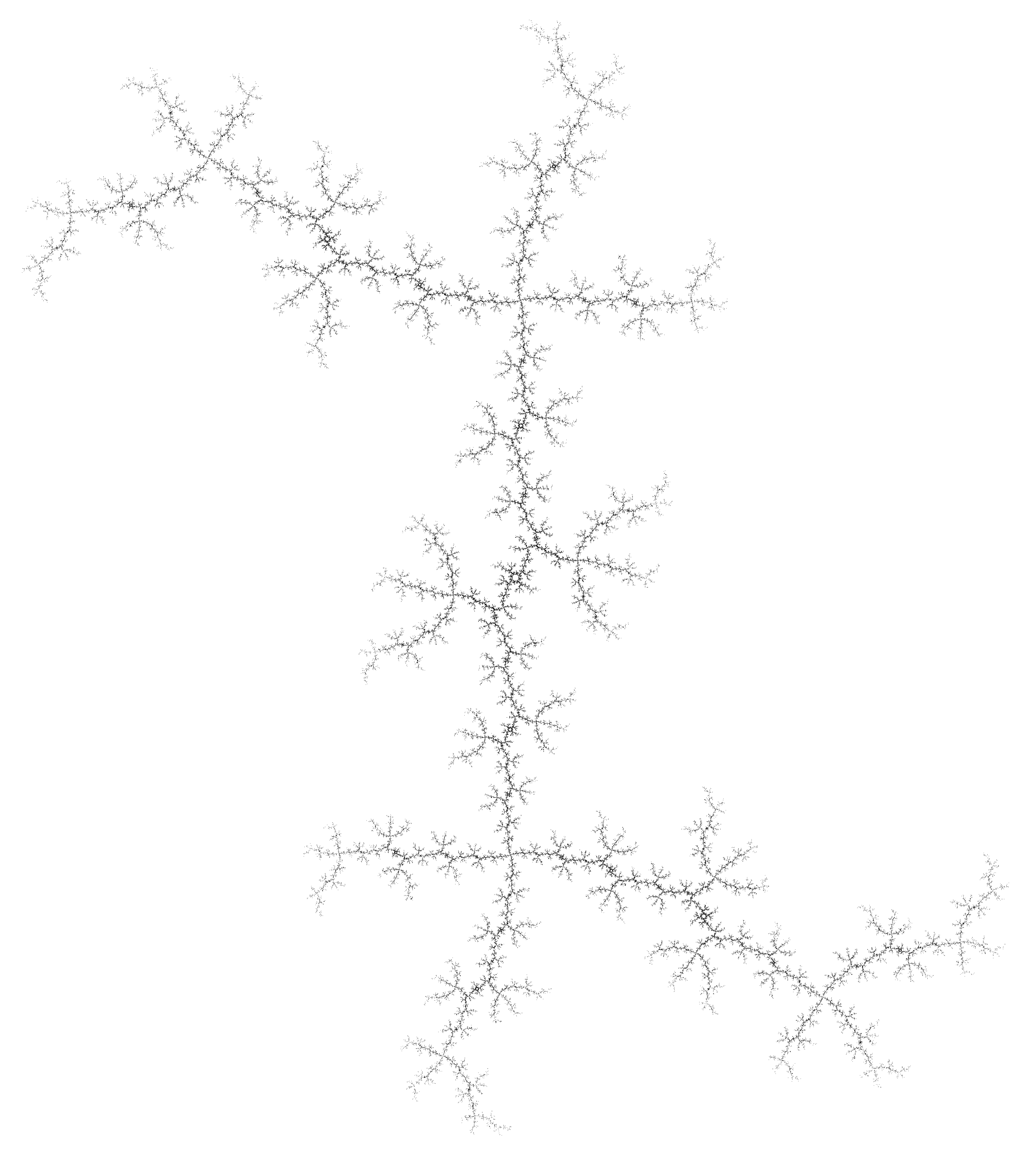}
    \caption{A Julia set that is a $\{3,4\}$-UFO ($c\simeq0,3590+0,5776i$).}
    \label{fig:UFO:3:4}
\end{figure}

\begin{figure}\centering
    \includegraphics[width=\textwidth]{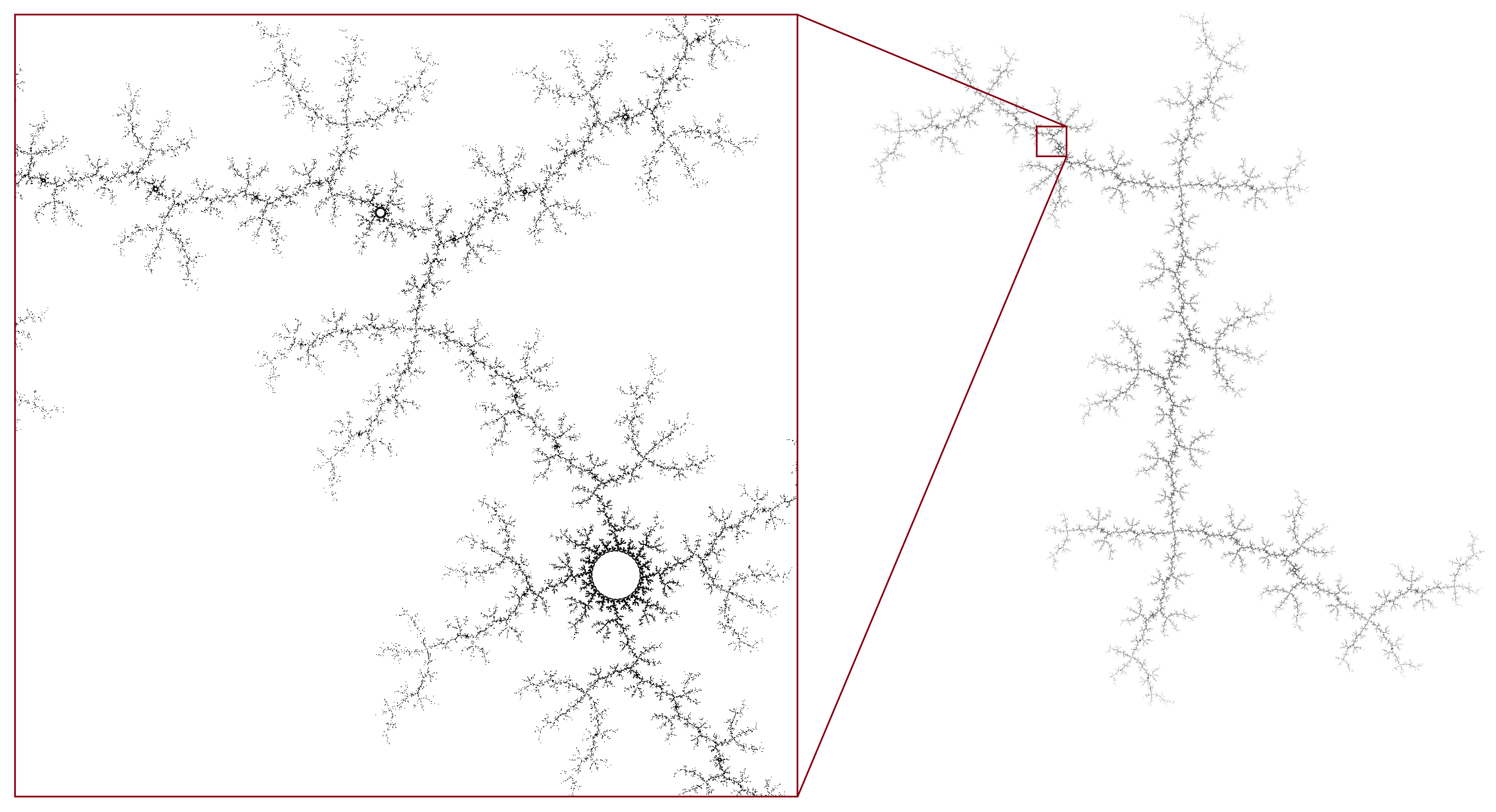}
    \caption{A zoom on a detail of the Julia set of \cref{fig:UFO:3:4}.}
    \label{fig:UFO:3:4:zoom}
\end{figure}

The Airplane (\cref{fig:airplane}) and the Kokopelli Julia sets  (\cref{fig:kokopelli}) are $S$-UFOs for $S=\emptyset$ and $S=\{3\}$, respectively. For examples of UFOs with two distinct orders of branch points see \cref{fig:UFO:3:4} and \cref{fig:UFO:3:4:zoom}.

In this definition, the set $S$ completely characterizes the space. 

\begin{introtheorem}[\cref{thm:uniqueness:UFOs}]
Let $S\subset\N_{\geq3}$. Any two $S$-UFOs are homeomorphic.
\end{introtheorem}

The main interest behind the introduction of this class of spaces is to recover all Julia sets of irreducible parameters.

\begin{introtheorem}[\cref{cor:irreducibles:are:rabbits:or:UFOs}]
If $c\in\CM$ is irreducible then $J_c$ is either a rabbit or a UFO.
\end{introtheorem}

It is then natural to ask if all UFOs can be realized as hyperbolic Julia sets. It is quite hard to find parameters in the Mandelbrot set corresponding to UFOs with many kinds of branch points. Empirically, this observation stems from the fact that as the number of distinct branch points increases, the size of the circles decreases, making it challenging to distinguish UFOs from dendrites. So, even if it is hard to believe that UFOs exist, we prove their existence\footnote{If you think we are joking, the USA ``department of war'' takes that seriously:  \url{https://www.war.gov/UFO/}.}.

\begin{introtheorem}[\cref{thm:UFOs:exist}]
\label[theorem]{introthm:I_want_to_believe}
For any finite $S\subset \N_{\geq3}$, there is $c\in\CM$ such that $J_c$ is an $S$-UFO.
\end{introtheorem}

To prove this existence result, we (essentially) start with parameters $c_i$ such that $J_{c_i}$ is an $s_i$-rabbit where $S=\{s_i\}$ and look for a suitable primitive parameter in the wake of $c_1\tune\dots\tune c_n$. More concretely, we append a 0 at the end of the period of the kneading sequence of $c_1\tune\dots\tune c_n$, prove that this corresponds (via Bruin-Schleicher methods \cite{admissibility}) to a periodic Hubbard tree with the desired list of orders of branch points and conclude by proving that this tree comes from some $c\in\CM$. See \cref{sec:irreducible} for details and explanations on these tools.

After \cref{introthm:I_want_to_believe} and the characterization of rabbits, we know exactly the homeomorphism types of all Julia sets of irreducible parameters.  In order to identify the homeomorphism groups of UFOs, let us recall the situation for rabbits \cite[\S1]{HomeoABC}. Homeomorphism groups of rabbits have been identified with groups acting on biregular trees with some prescribed local actions. Indeed, assume that $J$ an $s$-rabbit. The associated tree has two kinds of vertices: those representing the circles of $J$ and those representing its cut points. There is an edge between a cut point and a circle if the cut point belongs to circle. The set of all cut points on circles is countable and dense. So circles are vertices of infinite order and the other vertices all have order $s$. With this faithful action of $\Homeo(J)$, its elements correspond to the automorphisms of the tree such that the local actions at infinite order vertices preserve the separation relation of points on the circle. More precisely, let $\Delta$ be the set dyadic points of the circle $S^1$ (points in $\Z[1/2]\Z$). Let us denote by $\Aut(\Delta)$ the group of bijections of $\Delta$ that preserve the separation relation (i.e., the ones that extends continuously to $S^1$ \cite[Appendix A]{HomeoABC}). This way, $\Homeo(J)$ is the universal Burger-Mozes group $\U(\Sym(s),\Aut(\Delta))$ (as extended to biregular trees by Smith \cite{biregular}), where $\Sym(s)$ denotes the symmetric group on $s$ elements.  

\begin{figure}\centering
    \includegraphics[width=\textwidth]{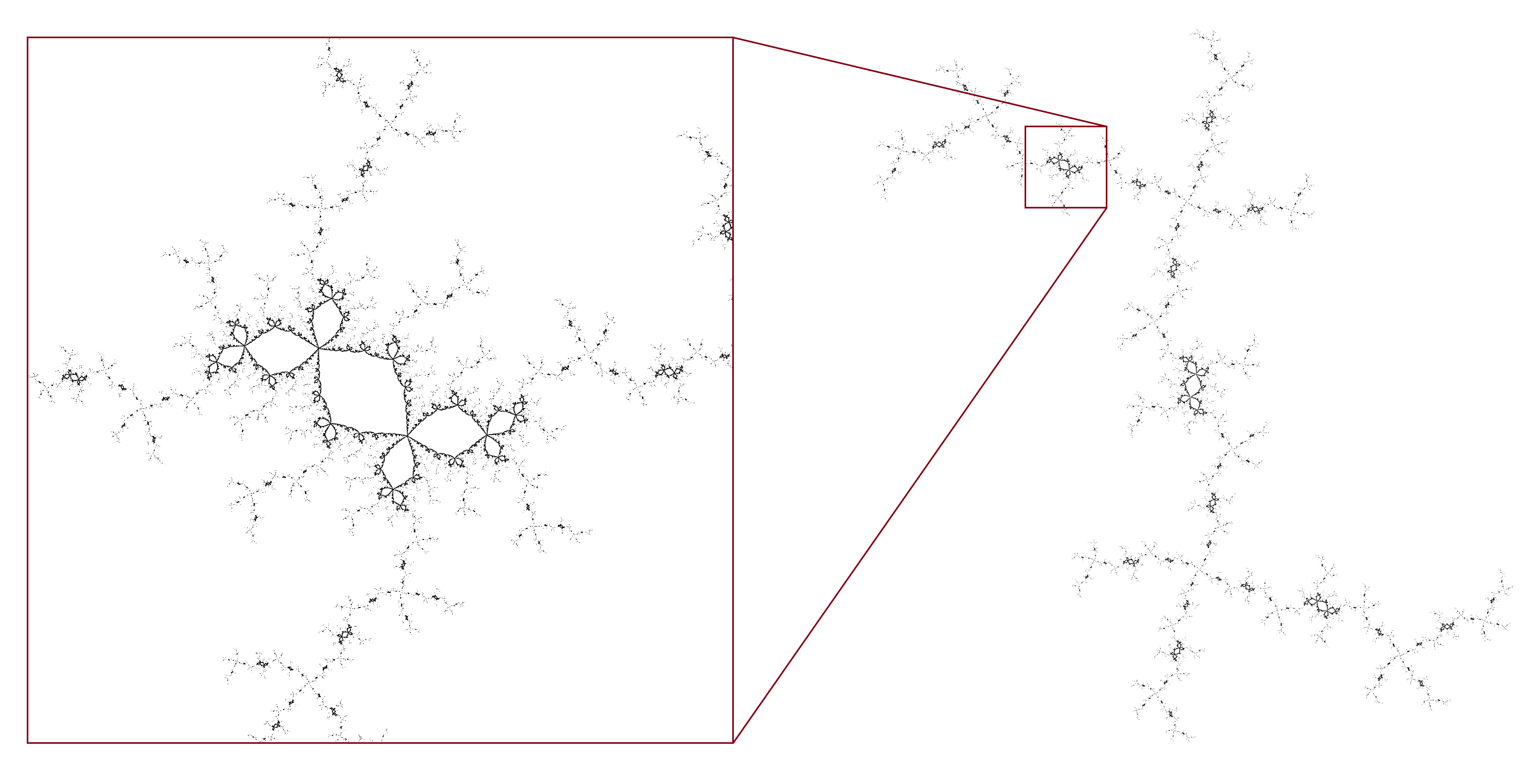}
    \caption{A $\{4\}$-UFO tuned by the Douady rabbit ($c\simeq0,3619+0,6447i$).}
    \label{fig:UFO4:by:R3}
\end{figure}

\begin{figure}\centering
    \includegraphics[width=\textwidth]{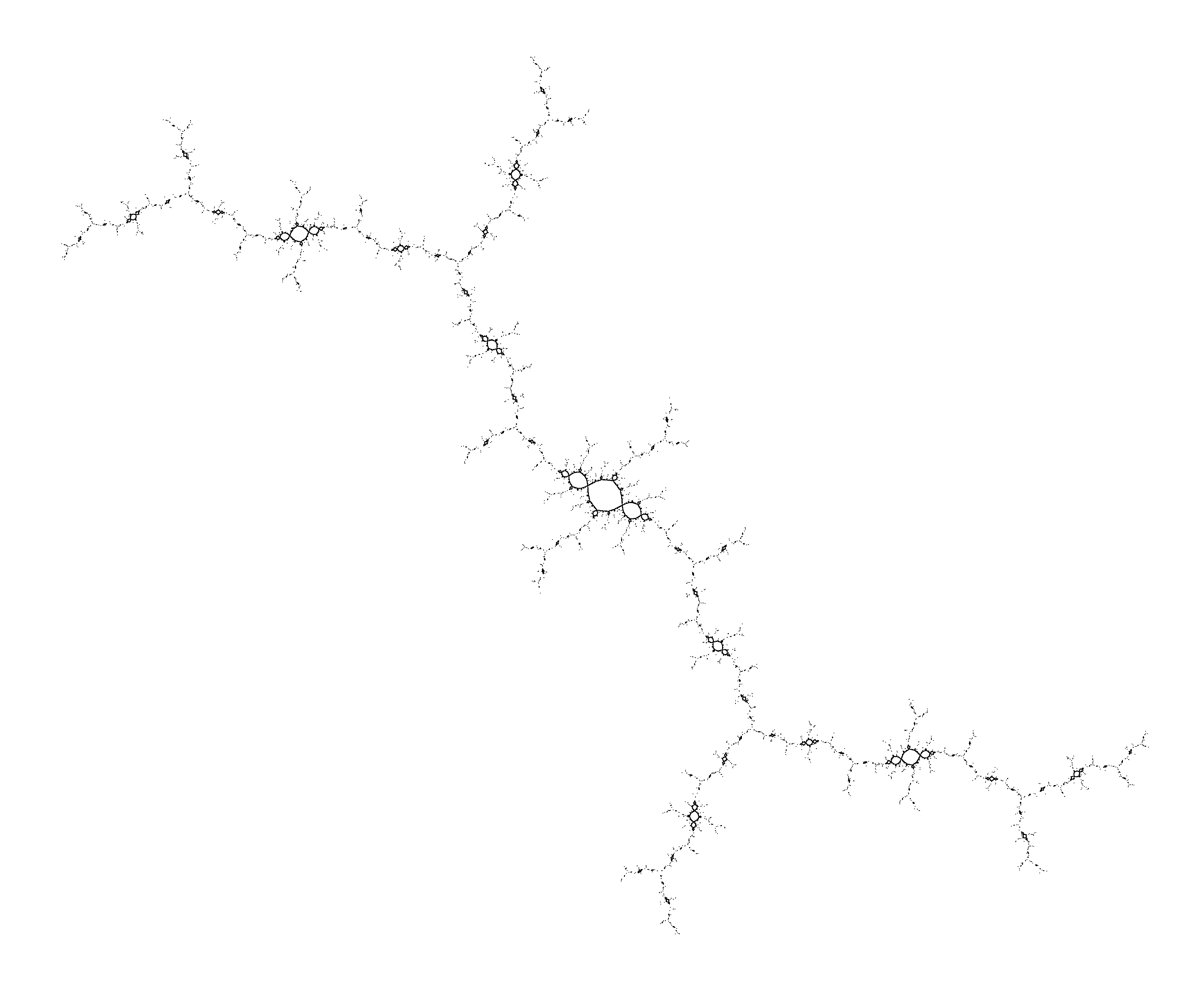}
    \caption{Kokopelli tuned by the Basilica ($c\simeq-0,1630+1,0373i$).}
    \label{fig:K:by:B}
\end{figure}

For UFOs, the circles are arranged so that they form a dendrite, that is a uniquely arcwise-connected Peano continuum. For an $S$-UFO, this dendrite is the Wa\.zewski dendrite $D_{S\cup\{\infty\}}$, which is the dendrite  characterized by the properties that  branch points have orders in $S\cup\{\infty\}$ and that, for each $s\in S\cup\{\infty\}$, the collection of points of order $s$ meets any open arc. See \cref{sec:UFOs}, \cite[\S 2.G]{DendriteGroups} and references therein for more details.

Analogously to universal groups, kaleidoscopic groups have been defined for Wa\.zewski dendrites when there is a unique order of branch points in \cite{Kaleidoscopic}. We extend the definition to any finite set of orders. For $S\subset\N_{\geq3}\cup\{\infty\}$ and all $s\in S$, assume that we are given a permutation group $\Gamma_s$ on a set of size $s$ and that $\mathbf{\Gamma}$ denotes the collection $(\Gamma_s)_{s\in S}$. The \emph{kaleidoscopic group} $\K(\mathbf{\Gamma})$ is the group of homeomorphisms of the Wa\.zewski dendrite $D_S$ such that local actions at points of order $s$ are in $\Gamma_s$, for all $s\in S$. We refer to \cref{sec:kaleidoscopic:groups} for a rigorous definition. We endow any group of homeomorphisms of a compact metrizable space with the compact-open topology.

\begin{introtheorem}[\cref{thm:homeo:UFO:identification}]
\label[theorem]{introthm:homeo_UFO}
Let $S=\{s_1,\dots,s_k\}$ be a finite subset of $\N_{\geq3}$ and let $J$ be an $S$-UFO.
The homeomorphism group of $J$ is topologically isomorphic to the kaleidoscopic group 
$$\K(\Sym(s_1),\dots,\Sym(s_k),\Aut(\Delta)).$$
\end{introtheorem}

This shows that the homeomorphism group of a UFO is a non-Archimedean topological group, i.e., a closed subgroup of the group of permutations of $\N$, and this gives us useful tools to understand the group. For example, from this identification and general results about kaleidoscopic groups (see \cref{sec:kaleidoscopic:groups}) we get the following.

\begin{introcorollary}[\cref{prop:kaleidoscopic:oligomorph,,prop:simple_kaleidoscopic_groups}]
The homeomorphism group of any UFO is an oligomorphic simple group.
\end{introcorollary}

More precisely, oligomorphy means here that the action of the homeomorphism group on the countable set of branch points of the UFO is oligomorphic: for any $n\geq1$, the action on the set of $n$-tuples of branch points has finitely many orbits.

\subsection{Minimalist decomposition}

The unique irreducible decomposition $c=c_1\tune\dots\tune c_n$ of a parameter $c\in\CM$ is a not a topological invariant of its Julia set. For example, for any parameter $c$, the Julia sets $J_c$ and $J_{\overline{c}}$ are homeomorphic, since the dynamics are conjugated. There are also more subtle homeomorphic Julia sets: if $J_{c_1}$ is a basilica (a 2-rabbit) and $J_{c_2}$ is an airplane then $J_{c_1\tune c_2}$ is an airplane as well (see \cref{fig:B:by:A}). In fact, for all primitive parameters $c$ on the real axis, $J_c$ is an airplane (this follows from the fact the Hubbard tree is a closed interval of the real axis, see \cref{sec:irreducible}.). This is just an example of a more general phenomenon.

\begin{introproposition}[\cref{prop:redundancy}]
\label[proposition]{introprop:redudancy}
Let $a,b\in\CM$ be irreducible parameters such that $b$ is primitive. Let $S_a,S_b$ be the respective sets of orders of branch points in $J_a$ and $J_b$. If $S_a\subseteq S_b$ then $J_{a\tune b}$ is homeomorphic to $J_b$.
\end{introproposition}

To deal with this phenomenon and define a canonical topological decomposition, we introduce the notion of \emph{equivalent} parameters and \emph{minimalist decompositions}. 

\begin{introdefinition}[\cref{def:equivalent:parameters}]
For $c,c'\in\CM$, we write $c\cong c'$ and we say that they are \emph{equivalent} parameters if there exists a homeomorphism $\varphi\colon J_c\to J_{c'}$.
\end{introdefinition}

Let us emphasize that this equivalence relation is purely topological. It does not mean that the associated dynamical systems are topologically conjugated.

\begin{introdefinition}[\cref{def:minimalism}]
Let $c=c_n\tune\dots\tune c_1$ be the irreducible decomposition of $c\in\CM^*$. We define the \emph{minimalist decomposition} of $c$ to be $c=m_k\tune\dots\tune m_1$ where $m_l=c_{k_{l+1}-1}\tune\dots \tune c_{k_l}$ with $k_1=1$ and $k_l=\max\{i> k_{l-1}\mid c_{i-1}\tune\dots\tune c_{k_l}\cong c_{k_l}\}$.
\end{introdefinition}

The idea behind this definition is to gather the parameters for which tuning does not modify the topology of the Julia set. In particular, for each $l$, $m_l\cong c_{k_l}$ and, since $c_{k_l}$ is irreducible, $J_{m_l}$ is a rabbit or a UFO.
In \cref{sec:homeomorphisms:of:tuned:julia:sets}, we prove that \cref{introprop:redudancy} is the unique source of non-modification of the topology by tuning. We can then show that the minimalist decomposition is a full topological invariant. 

\begin{introtheorem}[\cref{thm:equivalent:non:rewritable,,thm:tuning_minimalist_decompositions}]
\label[theorem]{thm:intro_uniqueness_irredudant_decomposition}
Let $c=m_n \tune \dots \tune m_1$ and $c'=m'_{n'} \tune \dots \tune m'_1$ be minimalist decompositions. Then $c \cong c'$ if and only if $n=n'$ and for all $l$, $m_l \cong m'_l$.
\end{introtheorem}

This means that the set of homeomorphism types of hyperbolic Julia sets is a free monoid freely generated by the homeomorphism types of rabbits and UFOs with the operation of tuning.

To prove the converse direction, i.e., to prove that tuning and taking the homeomorphism types commute, we develop an abstract topological model for tuning, following Ha\"issinsky's ideas from \cite{Haissinsky}, in \cref{sec:abstract_topological_model}. Moreover, this topological model will be a key tool to understand where circles and branch points come from in a tuned Julia set.

The retrieval of the minimalist decomposition from the topology of the Julia set is possible thanks to the combinatorics of circles and branch points of the Julia set. They are organized in layers that allow us to recover the factors. For example, there is a structure of \emph{pretree} on the collection of circles of the Julia set. Pretrees have been introduced by Bowditch to describe combinatorially treelike objects (see \cref{sec:pretree:circles} and \cite{Bowditch} for the precise definition). The pretree we introduce generalizes the trees and dendrites of circles used for rabbits and airplanes in \cite{HomeoABC}. The crucial point of pretrees is the existence of a (strict) betweenness relation which allows us to define the interval between two points. Following Bowditch, for a pretree $P$ we define an equivalence relation on $P$ by setting $x\sim y$ if the interval between $x$ and $y$ is finite. For example, this equivalence relation has a unique equivalence class for a rabbit and, on the contrary, each class is a singleton for a UFO. 

Bowditch proved that $P/\sim$ is again a pretree and one can iterate the process, similarly to a Cantor-Bendixson analysis. This process eventually stabilizes (possibly after transfinite induction). The number of steps before stabilization is called the rank of $P$. If $P_c$ is the pretree of circles of the hyperbolic Julia set $J_c$, then the rank has clear meaning in the Mandelbrot set: this is the number of bifurcations (passage from a component to a satellite component) from  the primitive component corresponding to $c_n\tune\dots \tune c_l$ (in the irreducible decomposition) where $l$ is the minimal index such that $c_l$ is primitive (See \cref{prop:rank:pretree:circles}).

We also employ a betweenness relation on the set of branch points.
This relation, together with the data of orders of branch points, allows us to define the layers which correspond to the copies of the Julia set $J_{m_i\tune\dots\tune m_1}$ in $J_c$. See for example \cref{fig:UFO4:by:R3} where there are 2 layers.

\begin{figure}\centering
    \includegraphics[width=\textwidth]{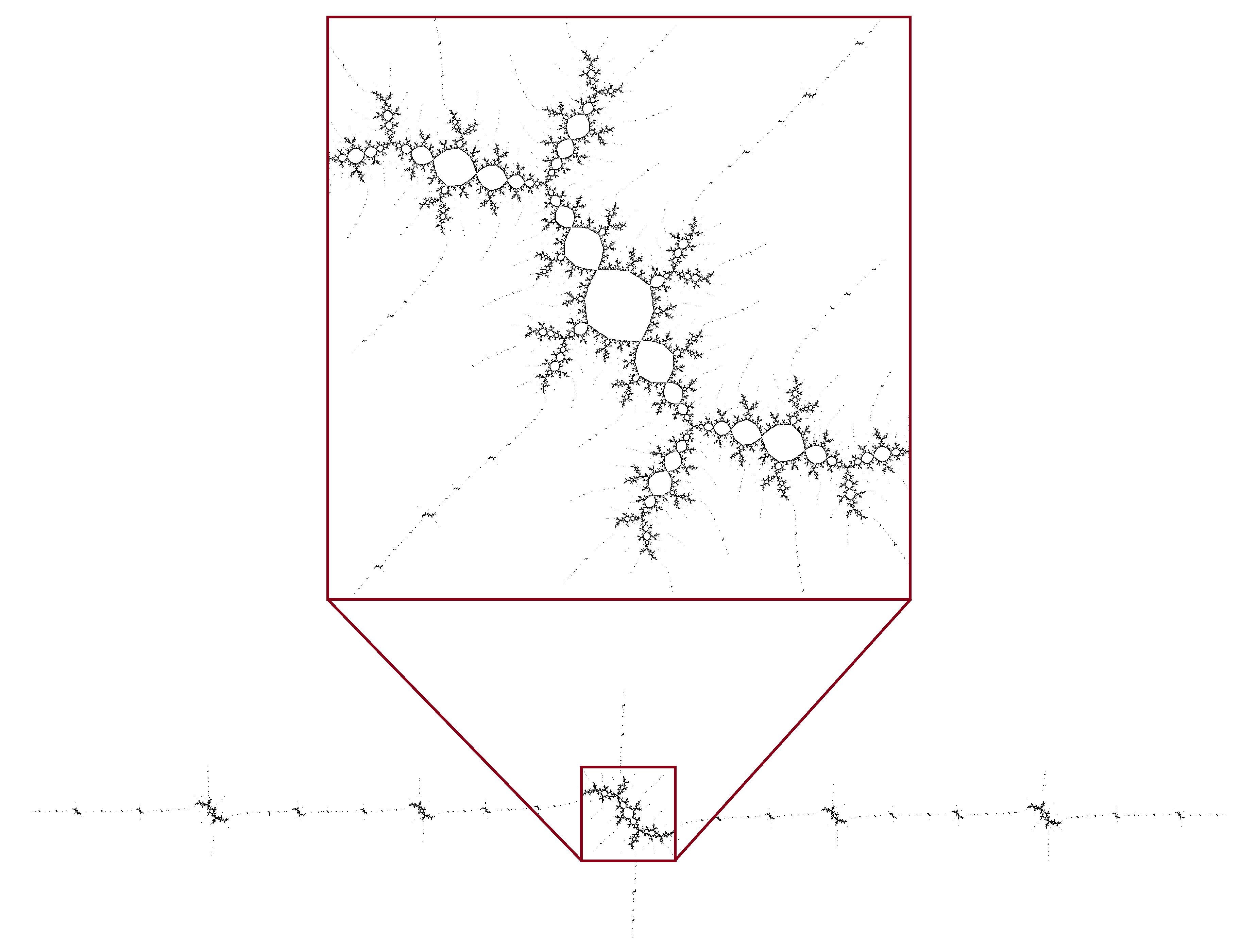}
    \caption{The Airplane tuned by the Douady rabbit tuned by the Basilica ($z\simeq-1,7578+0,0159i$).}
    \label{fig:A:by:R3:by:B}
\end{figure}

\subsection{Homeomorphism groups}

The minimalist decomposition is also reflected at the level of the homeomorphism groups. For a minimalist decomposition $c=m_n\tune(m_{n-1}\tune\dots\tune m_1)$, the techniques used in the proof of \cref{thm:intro_uniqueness_irredudant_decomposition} allowing us to characterize topologically the copies of $J_{m_{n-1}\tune\dots\tune m_1}$. In particular, any homeomorphism of $J_c$ permutes these copies.

As written above, a tuned Julia set $J_{c'\tune c}$ is obtained by replacing circles of $J_{c'}$ by copies of $J_{c}$. How copies of $J_{c}$ are glued to the rest of the Julia set does matter. To see that, let us recall that there is a Carathéodory loop $e\colon S^1\to J_{c}$ that semi-conjugates multiplication by $2$ mod $1$ on $S^1\simeq \mathbb{R}/\mathbb{Z}$ and $f_{c}$ on $J_{c}$. The image of $0$ is the fixed point called $\beta\in J_{c}$ and its preimages under $f_{c}$ are exactly the image under $e$ of dyadic points on $S^1$. We call them the \emph{dyadic end-points} and we denote by $\DyadEnds(J_c)$ their collection, which is a countable dense subset of $J_{c}$. We denote by $\Homeo_2(J_{c})$ the global stabilizer in $\Homeo(J_{c})$ of the set of dyadic endpoints. 

Let us recall that, since $m_n$ is a minimalist factor, $J_{m_n}$ is either an $s$-rabbit or an $S$-UFO. In the latter case, the group $\Homeo(J_{m_n})$ has been identified in \cref{introthm:homeo_UFO} as a kaleidoscopic group $$\K(\Sym(s_1),\dots,\Sym(s_k),\Aut(\Delta))$$ where $S=\{s_1,\dots, s_n\}$ and, in the former case, this a universal group $$\U(\Sym(s),\Aut(\Delta)).$$

In these descriptions, the groups $\Sym(s_i)$ and $\Sym(s)$ correspond to the action around branch points of $J_{m_n}$ and $\Aut(\Delta)$ to the action on circles of $J_{m_n}$ stabilizing the set of cut points on a given circle. In particular $\Aut(\Delta)$ is topologically isomorphic to $\Homeo_2(S^1)$.

More abstractly, the universal and kaleidoscopic construction can be seen as a multifunctor from a finite power category of permutation groups acting on countable sets to the category of permutation groups of a countable set (the set of vertices or branch points of the corresponding tree or dendrite). In particular, this multifunctor can be iterated and this is exactly what happens for hyperbolic Julia sets. Indeed, in the description of the homeomorphism group of $J_c$, the permutation $\Aut(\Delta)$ will be replaced by a subgroup of another kaleidoscopic or universal group.

In the following theorem, the isomorphism is an isomorphism between topological groups.

\begin{introtheorem}[\cref{thm:identifications_groups}]
\label[theorem]{thm:identification_groups_intro}
Let $c=m_n \tune \dots \tune m_1$ be the minimalist decomposition of $c\in \CM$ with $n\geq2$. Let $c'=m_{n-1}\tune\dots\tune m_1$. 

If $J_{m_n}$ is an $s$-rabbit then 
$$\Homeo(J_c)\simeq \U(\Sym(s),\Homeo_2(J_{c'})).$$

If $J_{m_n}$ is a UFO with order set $\{s_1,\dots,s_k\}$
then 
$$\Homeo(J_c)\simeq \K(\Sym(s_1),\dots,\Sym(s_k),\Homeo_2(J_{c'})).$$
\end{introtheorem}

From this identification, we can obtain a few easy corollaries.

\begin{introcorollary}[\cref{cor:non-archimedean:polish,,cor:oligomorphic}]
For any $c\in\CM$, the topological group $\Homeo(J_c)$ is a non-Archimedean Polish group. Moreover it is oligomorphic if and only if each $m_i$ is primitive in the minimalist decomposition.
\end{introcorollary}

From \cref{thm:identification_groups_intro}, we can determine the simplicity of the group of homeomorphisms of a hyperbolic quadratic Julia set.

\begin{introtheorem}[\cref{cor:simplicity}]
Let $c\in\CM$ with minimalist decomposition $m_k \tune\dots\tune m_1$. Then $\Homeo(J_c)$ is simple if and only if $J_{m_k}$ is not a basilica. If it is not simple, its commutator subgroup is an index-2 simple subgroup.
\end{introtheorem}

In \cref{thm:identification_groups_intro}, the subgroup $\Homeo_2(J_c)$ plays a key role. Actually, this is merely a specific example of an interesting class of subgroups of universal or kaleidoscopic groups.

Let $\mathbf{\Gamma}=(\Gamma_1,\dots,\Gamma_k)$ be a list of closed permutation groups acting on the finite or countably infinite sets $[s_i]=\{n\in\N_{\geq1}\mid n\leq s_i\}$ and set $S=\{s_1,\dots,s_k\}$.  Let $X$ be either the regular or biregular tree (in this case $k\in\{1,2\}$) or the Wa\.zewski dendrite where the set of orders of branch points is $S$. Set $D$ to be any countable dense subset of $\Ends(X)$ (the set of non-cut points of $X$) and denote by $\U(\mathbf{\Gamma})_D$ or $\K(\mathbf{\Gamma})_D$ the global stabilizer of $D$ in the universal group $\U(\mathbf{\Gamma})$ or kaleidoscopic group $\K(\mathbf{\Gamma})$. This is a dense subgroup and, since it is not the entire group, it is not closed, in particular not Polish for the relative topology. This also shows that these subgroups are not local, in the sense that it is not  defined by conditions involving only finitely many branch points at a time. Moreover, it is generic in the sense that any countable subgroup of $\U(\mathbf{\Gamma})$ or $\K(\mathbf{\Gamma})$ is contained in a conjugate of $\U(\mathbf{\Gamma})_D$ or $\K(\mathbf{\Gamma})_D$. This is similar to the genericity of $\Aut(\Q,<)$ in $\Homeo^+(\RR)$ or the one of the stabilizer of a countable dense subset in the homeomorphism group of a Cantor set.

With the pointwise convergence topology on $D$, they have a better behavior.

\begin{introtheorem}[\cref{thm:UD:simple,,prop:UD:closed:in:SymD,,lem:KD:closed,,lem:KD:closed}]
If $\mathbf{\Gamma}$ is a collection of closed permutation groups, then the groups $\U(\mathbf{\Gamma})_D$ and $\K(\mathbf{\Gamma})_D$ are closed permutation groups of $D$.

The group $\K(\mathbf{\Gamma})_D$ is simple and, if the groups $\Gamma_i$ are $2$-transitive permutation groups, then the group $\U(\mathbf{\Gamma})_D$ is simple.
\end{introtheorem}

\subsection*{Global structure of the paper}

\cref{sec:universal:groups,sec:kaleidoscopic:groups,sec:UFOs} introduce topological and group theoretical tools that we will need later and that are independent of complex dynamics. From \cref{sec:irreducible}, we use complex dynamics in degree $2$ and in particular rely on tuning, which is explained in \cref{app:douady_tuning_theorem}. We recommend the reader to have a look at \cref{app:douady_tuning_theorem} before diving into these sections.

\subsection*{Acknowledgements}

We would like to thank François Le Maître for noting \cref{cor:il:maestro}.
We are grateful to Jim Belk and Yves Stalder for useful conversations.
We also thank Peter Haïssinsky for his explanations about tuning and his feedback on a preliminary version of this text, in particular for the proof of \cref{lem:Haissinsky}.

The first author is supported by the ``Beach'' project ANR-24-CE40-3137.
The second author is supported by the ``GoFR'' project ANR-22-CE40-0004.

\subsection*{AI disclosure}

No generative AI was used to obtain statements or proofs of this paper.
No part of the text was generated by AI.
Some AI was used to produce examples of Hubbard trees with a large number of vertices (not present in this text).

\newpage

\hypersetup{linkcolor=black}{
\tableofcontents
}

\newpage
\hypersetup{linkcolor=MidnightBlue}

\section{Universal groups}
\label{sec:universal:groups}

In this section we recall the construction of universal groups with locally prescribed actions acting on biregular trees (introduced in \cite{biregular} by Smith and generalizing Burger and Mozes' construction from \cite{BM00}) and we study the stabilizers of countable dense subsets of the boundary of the tree. All of this will be essential when tuning rabbits.

\subsection{Legal colorings of biregular trees}

If $T$ is a tree, we denote by $\partial T$ its boundary at infinity.

\begin{definition}
\label{def:biregular:tree}
Any tree has a unique natural bipartition $\{A,B\}$ of vertices in which any two vertices lie in the same part of the partition if and only if their distance is even.
An \emph{$\bm{(n,m)}$-biregular tree} $T_{n,m}$ is a tree where every vertex of $A$ has order $n$ and every vertex of $B$ has order $m$, where $n, m \in \N \cup \{\infty\}$.
\end{definition}

\begin{definition}
\label{def.half.edges}
Given a graph $X$, a \emph{half-edge} of $X$ is an ordered pair of adjacent vertices.
If $X$ is a graph, we denote by $H(X)$ the set of half-edges of $X$.
Given a vertex $v$ of a graph, we denote by $\mathrm{out}(v)$ the set of half-edges that originate from $v$ and by $\mathrm{in}(v)$ the set of half-edges that terminate at $v$.

A \emph{half-tree} is a connected component of the complement of an open edge.
\end{definition}

For $k\in\N\cup\{\infty\}$, we let $[k]$ denote $\{n\in\N_{\geq1}\mid n\leq k\}$ and $\Sym(k)$ denote the group of permutations of $[k]$.

\begin{definition}[\cite{biregular}]
\label{def:legal:coloring}
A \emph{legal coloring} of $T_{n,m}$ is a coloring $\kappa$ of its half-edges, i.e., a map
\[ \kappa \colon H(T_{n,m}) \to [n]\cup[m], \]

that enjoys the following properties:
\begin{enumerate}
    \item for all $v \in A$, $\kappa$ maps $\mathrm{out}(v)$ bijectively to $[n]$;
    \item for all $v \in B$, $\kappa$ maps $\mathrm{out}(v)$ bijectively to $[m]$;
    \item for all $v \in V(T_{n,m})$, $\kappa$ is constant on $\mathrm{in}(v)$.
\end{enumerate}
\end{definition}

Together with \cref{lem:exist:kaleidoscopic:colorings}, the following lemma will be useful in \cref{thm:identifications_groups} to produce the legal colorings that we will need.

\begin{lemma}
\label{lem:exist:legal:colorings}
Let $N\leq\Sym(n)$ and $M\leq\Sym(m)$ be transitive subgroups.
For all $v\in V(T_{n,m})$, let $c_v$ be a bijection $\mathrm{out}(v)\to [d]$, where $d$ is the order of $v$.
Then there exists a legal coloring $\kappa\colon H(T_{n,m})\to [n]\cup[m]$ such that, for all $v\in V(T_{n,m})$,
\[v\in A \implies \kappa|_{\mathrm{out}(v)}\circ c_v^{-1} \in N \text{ and } v\in B \implies \kappa|_{\mathrm{out}(v)}\circ c_v^{-1} \in M.\]
\end{lemma}

\begin{proof}
This proof follows the general outline of that of Lemma 1.21 of \cite{HomeoABC}.

Let us fix an arbitrary vertex $v_0$.
We define $\kappa|_{\mathrm{out}(v)}$ as $c_v$, so that $\kappa|_{\mathrm{out}(v)}\circ c_v^{-1}$ is the identity, which belongs to $N$ or $M$ (depending on which set of the bipartition $v$ belongs to).
Let $c$ be an arbitrary color in $[d]$, where $d$ is the order of vertices adjacent to $v_0$.
For each vertex $v$ adjacent to $v_0$, we set $\kappa(v,v_0)=c$.
Since $\kappa(v,v_0)$ has been fixed and $N$ and $M$ are transitive, there exists $g\in N$ or $g\in M$ such that $g\left(c_v(v,v_0)\right)=\kappa(v,v_0)$.
We then set $\kappa(v,-)$ as $g\circ c_v(v,-)$, which is a bijection.
This produces a partial coloring on the half-edges originating from the radius-$1$ closed ball around $v_0$.

Proceeding by induction, for $i\geq1$ let $B_i$ be the closed ball of radius $i$ around $v_0$ and let us assume that $\kappa$ is defined on the half-edges originating from vertices of $B_i$ and satisfies the following assumptions:
\begin{enumerate}
    \item $\forall v \in B_i$, $\kappa|_{\mathrm{out}(v)}\circ c_v^{-1}\in N$ or $M$;
    \item $\forall v \in B_i,\ \kappa|_{\mathrm{in}(v)}$ is constant.
\end{enumerate}
The previous paragraph produces the base case for $i=1$.
Let us show that, assuming that $\kappa$ is defined on half-edges originating from vertices in $B_i$, we can extend it on the half-edges originating from vertices in $B_{i+1}$ so that it satisfies the previous two assumptions.
Since $i\geq1$, for all $v \in B_{i+1}$ there exist $u\in B_i$ adjacent to $v$ and $w\in B_{i-1}$ adjacent to $u$.
We set $\kappa(v,u)\coloneqq \kappa(w,u)$, so that it satisfies condition 2.
Since $\kappa(v,u)$ has been fixed and $N$ and $M$ are transitive, there exists $g\in N$ or $g\in M$ such that $g\left(c_v(v,u)\right)=\kappa(v,u)$.
We then set $\kappa(v,-)$ as $g\circ c_v(v,-)$, so that it satisfies condition 1.
Doing this for all $i \in \N$, we define $\kappa$ on all half-edges, producing a legal coloring that satisfies $\kappa|_{\mathrm{out}(v)}\circ c_v^{-1} \in N\cup M$, as needed.
\end{proof}

\subsection{Universal groups on biregular trees}

A graph automorphism $g$ permutes the half-edges around each vertex.
In particular, for each vertex $v$, we consider the bijection $g|_{\mathrm{out}(v)} \colon \mathrm{out}(v) \to \mathrm{out}(g(v))$.

\begin{definition}
\label{def.universal.group}
Fix a legal coloring $\kappa$ of $T_{n,m}$.
The \emph{local action} of $g$ at $v$ is the color permutation induced by $g$ around $v$, i.e.,
\[ \sigma_v(g) \coloneqq \kappa|_{\mathrm{out}(g(v))} \circ g|_{\mathrm{out}(v)} \circ \kappa|_{\mathrm{out}(v)}^{-1}(v)\in\Sym(k), \]
where $k$ is the order of $v$.
Given a tuple $\mathbf{\Gamma}=(\Gamma_1,\Gamma_2)$ with $\Gamma_1\leq \Sym(n)$ and $\Gamma_2\leq\Sym(m)$, the associated \emph{universal group} with prescribed local actions $\U_\kappa(\mathbf{\Gamma})$ is the group of those automorphisms $g$ of $T_{n,m}$ that preserve the bipartition and such that, for all $v \in V(T_{n,m})$,
\[\sigma_v(g) \in
\begin{cases}
    \Gamma_1 & \text{if $v \in A$},\\
    \Gamma_2 & \text{if $v \in B$},
\end{cases}\]
i.e., the permutation of colors induced by $g$ at the vertex $v$ belongs to $\Gamma_1$ or $\Gamma_2$, depending on whether $v$ belongs to $A$ or $B$.
We endow $\U_\kappa(\mathbf{\Gamma})$ with the pointwise convergence topology for the action on the set of vertices.
\end{definition}

The chosen coloring does not influence the group, since there is a unique legal coloring of $T_{n,m}$ up to the action of $\Aut(T_{n,m})$ and permutations of colors.
We will thus fix a legal coloring $\kappa$ and simply write $\U(\mathbf{\Gamma})$.

\begin{remark}
\label{rmk:regular:trees}
When $m=2$, the tree $T_{n,2}$ is the barycentric subdivision of the $n$-regular tree $T_n$.
Then $\U(\Gamma,\Sym(2)\curvearrowright[2])$ is the same as Burger-Mozes' group $\U(\Gamma)$ acting on the regular tree $T_n$ and $\U(\Gamma,1\curvearrowright[2])$ is $\U(\Gamma)^+$ (where $G^+$ the subgroup generated by edge stabilizers of a group $G$ acting on a tree, notation from \cite{Tits}).
\end{remark}

\subsection{Stabilizers of countable dense subsets of the boundary}

Let us fix the pair $\mathbf{\Gamma}=(\Gamma_1,\Gamma_2)$ of permutation groups $\Gamma_1\leq\Sym(n)$ and $\Gamma_2\leq\Sym(m)$.
We are interested in the subgroup $\U(\mathbf{\Gamma})_D$ of elements that fix setwise a countable dense subset $D$ of $\partial T_{n,m}$.

Let us recall the following tool from \cite{HomeoABC}, which allows us to patch together partially defined tree automorphisms to create elements of $\Aut(T_{n,m})$, of $\U(\mathbf{\Gamma})$.
We denote by $[F]$ the convex hull of a subset $F$ of $V(T_{n,m})$.

\begin{definition}[Definition 4.2 of \cite{HomeoABC}]
\label{def:partial:homomorphism}
Given subsets $F$ and $F'$ of $V(T_{n,m})$, a \emph{partial tree homomorphism} $F \to F'$ is a bijection that is a restriction of a tree isomorphism $[F] \to [F']$.
\end{definition}

Note that any partial tree homomorphism $F \to F'$ is the restriction of a unique tree isomorphism $[F] \to [F']$.

The following proposition will be used to prove transitivity properties for the action on the set of countable dense subsets at infinity.

\begin{proposition}
\label{prop:patchwork:elements}
Assume that $\Gamma_1$ and $\Gamma_2$ are $2$-transitive.
Let $v$ and $w$ be vertices in the same set of the bipartition of $T_{n,m}$.
Let $(v,v')$ and $(w,w')$ be half-edges and let $X$ and $Y$ be the half-trees obtained from removing $(v,v')$ (resp. $(w,w')$) that contain $v$ (resp. $w$).
Suppose that $D_X$ and $D_Y$ are countable dense subsets of $\partial T_{n,m} \cap \overline{X}$ and $\partial T_{n,m} \cap \overline{Y}$, respectively.
Let $\sigma$ be in $\Gamma_1$ or $\Gamma_2$, depending on which set of the bipartition includes $v$, such that $\sigma\circ\kappa(v,v')=\kappa(w,w')$.
Then there exists a tree isomorphism $h \colon X \to Y$ such that $h(D_X) = D_Y$, with local actions in $\Gamma_1$ and $\Gamma_2$ and with $\sigma_v(h)=\sigma$.
\end{proposition}

\begin{proof}
Let us enumerate the set $D_X = \{x_i \mid i \in \N\}$.
Let $v_1$ be the second vertex of the path $[v,x_1)$ and let $w_1$ be the unique vertex adjacent to $w$ such that $\kappa(w,w_1)=\sigma\circ\kappa(v,v_1)$.
Note that $w_1\neq w'$.
By density of $Y$, there is $y_1\in Y$ such that $\{w,w_1\}$ is the first edge of the path $[w,y_1)$.
Let us enumerate $D_Y = \{y_j \mid j \in \N\}$, with $y_1$ as above.
We now build $h$ by inductively defining it on larger and larger subsets using a back and forth argument.

Let us consider the endpoints $x_1$ and $y_1$.
We start by letting $h_1$ map the infinite path $[v,x_1)$ to the infinite path $[w,y_1)$ (in particular, $h_1(v)=w$).
This defines an automorphism $h_1$ between the vertices of the convex hulls $X_1 \coloneqq [v,x_1] \to Y_1 \coloneqq [w,y_1]$.
For each vertex $u$ of $[v,x_1)$, fix a local action $\sigma_u$ that belongs to $\Gamma_1$ or $\Gamma_2$ (depending on which set of the bipartition $u$ belongs to) such that $\sigma_u \circ \kappa|_{\mathrm{out}(u)}$ agrees with $\kappa|_{\mathrm{out}(h_1(u))} \circ h_1$ on the half-edges contained in $[v,x_1]$.
Such a $\sigma_u$ exists for each $u$ because $\Gamma_1$ and $\Gamma_2$ are assumed to be $2$-transitive.
For $u=v_1$, we choose $\sigma$, which satisfies $\sigma_u\circ\kappa(v,v_1)=\kappa\circ h_1(v,v_1)$ thanks to our choice of $y_1$ in the previous paragraph.

Now assume that $h_k$ has been defined between the convex hulls
$$X_k \coloneqq [v,x_1,\dots,x_k,x_{i_1},\dots,x_{i_k}] \to Y_k \coloneqq [w,y_1,\dots,y_k,y_{j_1},\dots,y_{j_k}],$$
where $y_{j_i} = h_k(x_i)$ and $x_{i_j} = h_k^{-1}(y_j)$.
Assume also that $h_k$ is such that $\sigma_u \circ \kappa|_{\mathrm{out}(u)}$ agrees with $\kappa|_{\mathrm{out}(h_k(u))} \circ h_k$ on the half-edges contained in $X_k$.
Let us consider the endpoint $x_{k+1} \in D_X$.
If it belongs to $X_k$, we do nothing and we let $h_k^* \coloneqq h_k$.
Otherwise, let $u_{k+1}$ be the unique vertex of $[X_k,x_{k+1}]$ that is adjacent to the set $[X_k,x_{k+1}] \setminus X_k$.
Let $HT_{k+1}$ be the half-tree at $u_{k+1}$ that includes such set.
If $c$ is the color of the half-tree at $u_{k+1}$ corresponding to $HT_{k+1}$, consider the unique half-tree $HK_{k+1}^*$ at the vertex $h_k(u_{k+1})$ of $Y_k$ that is colored by $\sigma_{u_{k+1}}(c)$.
Since $D_Y$ is dense in $\partial T_{n,m}$, there exists some $y_{j_{k+1}} \in D_Y \setminus Y_k$ that belongs to $\partial HT_{k+1}^*$ (the set of vertices at distance $1$ from $HT_{k+1}^*$.
Extend $h_k$ to $h_k^*$ between the infinite paths $[X_k,x_{k+1}] \setminus X_k$ and $[Y_k,y_{j_{k+1}}] \setminus Y_k$ as before:
by the $2$-transitivity of $\Gamma_1$ and $\Gamma_2$, on each vertex $u$ we require that $\sigma_u \circ \kappa|_{\mathrm{out}(u)}$ agrees with $\kappa|_{\mathrm{out}(h_k^*(u))} \circ h_k^*$ on the half-edges contained in $[X_k,x_{k+1}] \setminus X_k$.
Now let us consider $y_{k+1} \in D_Y$.
If it belongs to $[Y_k,y_{j_{k+1}}]$, we do nothing and we let $h_{k+1} \coloneqq h_k^*$.
Otherwise, we use the same strategy to find $x_{i_{k+1}} \in D_X \setminus [X_k,x_{k+1}]$ and we extend $h_k^*$ to $h_{k+1}$ in an adjacency-preserving way with local actions in $\Gamma_1$ or $\Gamma_2$, as done before.
If we let $X_{k+1} \coloneqq [X_k,x_{k+1},x_{i_{k+1}}]$ and $Y_{k+1} \coloneqq [Y_k,y_{k+1},y_{j_{k+1}}]$, we have an adjacency-preserving bijection
$h_{k+1} \colon X_{k+1} \to Y_{k+1}$ with local actions in $\Gamma_1$ and $\Gamma_2$.

For any vertex $u$, let $h(u)$ be defined as $h_k(u)$ for any $k \in \N$ such that $u \in X_k$.
This defines a map $h$ on all vertices of $X$ because, for any $u \in X$, since $D_X$ is dense in $\partial T_{n,m} \cap \overline{X}$ there exists $x_i \in D_X$ such that $[v,x_i] \ni u$.
The map $h$ is a bijection because surjectivity follows from the symmetric argument using the density of $D_Y$ and $h$ is injective by construction.
It is a tree automorphism and its local actions belong to $\Gamma_1$ and $\Gamma_2$, so $h$ belongs to $\U(\mathbf{\Gamma})$.
By construction, the action of $h$ on $\partial T_{n,m} \cap \overline{X}$ restricts to a bijection $D_X \to D_Y$, as needed.
\end{proof}

The following Lemma is a generalization of similar results about the universal groups on regular trees $\U(\Gamma)$, see \cite[Lemma 3.1.1]{BM00}.

\begin{proposition}
\label{prop:end-point:transitivity}
If both $n$ and $m$ are at least $3$, then the three following statements are equivalent.
\begin{enumerate}[label=(\Alph*)]
    \item $\Gamma_1$ and $\Gamma_2$ are $2$-transitive permutation groups.
    \item The group $\U(\mathbf{\Gamma})$ acts transitively on the set of triples $(p,q,D)$, where $D$ is a countable dense subset of $\partial T_{n,m}$ and $p,q$ are distinct points of $D$.
    \item The group $\U(\mathbf{\Gamma})$ acts transitively on the set of triples $(p,q,D)$, where $D$ is a countable dense subset of $\partial T_{n,m}$ and $p,q$ are distinct points of $\partial T_{n,m}\setminus D$.
    \item The group $\U(\mathbf{\Gamma})$ acts transitively on $\partial T_{n,m}$.
\end{enumerate}

If $n\geq3$ and $m=2$, then the same is true if we replace condition (A) with
\begin{enumerate}[label=(\Alph*')]
    \item $\Gamma_1$ is a $2$-transitive permutation group.
\end{enumerate}
\end{proposition}

\begin{proof}
Assume first that $n\geq3$ and $m=2$, so $\U(\mathbf{\Gamma})$ acts on the $n$-regular tree as noted in \cref{rmk:regular:trees}.
The equivalence with (B) and (C) is shown essentially as we do below for the biregular case, so we omit the proof.
The rest of the statement follows from \cite[Lemma 3.1.1]{BM00}.
Indeed, if $\Gamma_2 = \Sym(2)$ then $\U(\mathbb{\Gamma})$ is $\U(\Gamma_1)$ and if $\Gamma_2$ is the trivial subgroup of $\Sym(2)$ then $\U(\mathbf{\Gamma})$ is $\U(\Gamma_1)^+$ by \cref{rmk:regular:trees}.
Note that local finiteness is not required for the relevant part of Lemma 3.1.1.

Let us now assume that $n,m\geq3$.

\vspace{\abovedisplayskip}%
\noindent%
\emph{(A) implies (B) and (C).}
Let $D_1$ and $D_2$ be countable dense subsets of $\partial T_{n,m}$.
Consider two pairs of points $p_1,p_2$ and $q_1,q_2$ of $\partial T_{n,m}$ and assume that:
either $p_1,p_2\in D_1$ and $q_1,q_2\in D_2$, or $p_1,p_2\notin D_1$ and $q_1,q_2\notin D_2$.
Let $F$ and $F'$ be the bi-infinite paths $(p_1,p_2)$ and $(q_1,q_2)$, respectively.
Let $f$ be an arbitrary partial tree isomorphism $F \to F'$.
For every vertex $u$ of $(p_1,p_2)$, fix an element $\sigma_u$ of $\Gamma_1$ or $\Gamma_2$ (depending on which set of the bipartition $u$ belongs to) such that $\sigma_u \circ \kappa|_{\mathrm{out}(u)}$ agrees with $\kappa|_{\mathrm{out}(f(u))} \circ f$ on the half-edges contained in $(p_1,p_2)$.
Such a $\sigma_u$ exists for each $u$ because $\Gamma_1$ and $\Gamma_2$ are assumed to be $2$-transitive.
By \cref{prop:patchwork:elements}, for each $u$ in $(p_1,p_2)$ there exists a tree automorphism $h_X \colon X \to Y$ such that $h_X(D_1 \cap \overline{X}) = D_2 \cap \overline{Y}$ and with local actions in $\Gamma_1$ and $\Gamma_2$ that are $\sigma_u$ for all $u$ in $(p-1,p_2)$.
Now, by Lemma 4.4 and Remark 4.5 of \cite{HomeoABC}, we have an element $h$ of $\U(\mathbf{\Gamma})$ that maps $D_1$ bijectively to $D_2$ and $p_i$ to $q_i$ for $i=1,2$, as needed.

\vspace{\abovedisplayskip}%
\noindent%
\emph{(B) is equivalent to (C).}
Adding or removing a pair of distinct points to a dense countable preserves these properties, so (B) and (C) are equivalent.

\vspace{\abovedisplayskip}%
\noindent%
\emph{(B) implies (D).}
This is clear.

\vspace{\abovedisplayskip}%
\noindent%
\emph{(D) implies (A).}
Let $v_1$ be a vertex in the first set of the bipartition (otherwise, the following holds by switching the roles of $n$ and $m$).
To each alternating sequence $s = n_1,m_1,n_2,m_2,\dots$ of colors ($n_i \in [n]$ and $m_i \in [m]$ for all $i \in \N$) such that $a_i \neq a_{i+1}$ and $b_i \neq b_{i+1}$ we associate the unique endpoint $p$ such that the infinite path $[v,p) = (v_1, u_1, v_2, u_2, \ldots)$ has $\kappa(v_i,u_i)=a_i$ and $\kappa(u_i,v_{i+1})=b_i$ (by \cref{def:legal:coloring}, it follows that $\kappa(v_{i+1},u_i)=a_i$ and $\kappa(u_{i+1},v_{i+1})=b_i$).
This correspondence is a bijection.
Let us denote it by $E_{v_1} \colon \mathcal{S} \to \partial T_{n,m},\ S \mapsto p$, where $\mathcal{S}$ denotes the set of sequences with the aforementioned property.
We say that an alternating sequence in $\mathcal{S}$ is \emph{admissible}.

Let $a_1 \neq a_2$ and $b_1 \neq b_2$ in $[n]$ (the proof is the same if they are instead in $[m]$).
Assuming that $\U(\mathbf{\Gamma})$ acts transitively on $\partial T_{n,m}$, we want to show that there exists $g \in \U(\mathbf{\Gamma})$ such that some local action $\sigma$ of $g$ maps $a_1$ to $b_1$ and $a_2$ to $b_2$.
Fix a vertex $v = v_1$ in the first set of the bipartition and let $a_3 \in [n] \setminus \{a_1,a_2\}$.
Consider an alternating admissible sequence of colors $S=(n_1,m_1,n_2,m_2,\ldots)$ such that $n_i = a_j,\ \forall i \equiv j\ \text{mod}\ 3$ for $j=1,2,3$ (i.e., the colors of $S$ in $[n]$ follow the pattern $a_1 a_2 a_3 a_1 a_2 a_3 \ldots$), with no requirement on the $m_i$'s.
Also consider the alternating admissible sequence of colors $S'=(n_1,m_1,n_2,m_2,\dots)$ such that $n_i = b_j \forall,\ i \equiv j\ \text{mod}\ 2$ for $j=1,2$ (i.e., the colors of $S$ in $[n]$ follow the pattern $b_1 b_2 b_1 b_2 \ldots$).
Let $p = E_v(S)$ and $q = E_v(S')$ and let $[v,q) = (v=v_1, u_1, v_2, u_2, \ldots)$.
Since $\U(\mathbf{\Gamma})$ acts transitively on $\partial T_{n,m}$, there exists $g \in \U(\mathbf{\Gamma})$ mapping $p$ to $q$.
There exists a $w \in (v,p)$ such that $g(w) \in [v,q)$, say $g(w)=v_i$.
Up to taking a farther vertex $w$ in the path to $p$, we can assume that $\kappa(w,v)=a_1$ and $\kappa(w,p)=a_2$, where $\kappa(x,y)$ denotes the color of the half-edge $(x,x')$ that is between $x$ and $y$.
Now, if $i$ is even then $\sigma_w(g)$ maps $\kappa(w,p)=a_2$ to $\kappa(v_i,q)=b_2$ and $\kappa(w,v)=a_1$ to $\kappa(v_i,v)=b_1$, as need.
On the other hand, if $i$ is odd then let $w'$ be the $6$-th vertex in the path $[w,p)$.
Then $\sigma_{w'}(g)$ maps $\kappa(w',p)=a_2$ to $\kappa(v_i,q)=b_1$ and $\kappa(w',v)=a_1$ to $\kappa(v_i,v)=b_2$, as needed.
\end{proof}

\begin{remark}
\label{rmk:transitivity:is:important}
\cref{prop:end-point:transitivity} shows that the transitivity of $\U(\mathbf{\Gamma})$ on $\partial T_{n,m}$ is equivalent to the $2$-transitivity of the local action groups (only of $\Gamma_1$ when $m=2$).
If we replace $\U(\mathbf{\Gamma})$ by $\U(\mathbf{\Gamma})_D$, (D) no longer implies (A), i.e.,  the transitivity of $\U(\mathbf{\Gamma})_D$ does not imply the $2$-transitivity of $\Gamma_1$ and $\Gamma_2$.
Let us show this with an example on regular trees, for the sake of simplicity.

Let $D$ be the set of those endpoints of $T_n$ that end with an alternating sequence of colors $a$, then $b$, then $a$, then $b$ and so on.
This is a countable dense subset of $\partial T_n$.
Then $\U(1)$ preserves $D$ and acts simply transitively on it.
Indeed, let $p, q \in D$ and let $u$ and $v$ be vertices of $T_n$ such that the infinite paths $[u,p)$ and $[v,q)$ have edges of alternating colors $a$ and $b$. Then there is a (unique) element in $\U(1)$, which also belongs to $\U(\mathbf{\Gamma})$, mapping $u$ to $v$.
\end{remark}

As an immediate consequence, we obtain the fact that the stabilizer of a countable dense subset $D$ of $\partial T_{n,m}$ does not actually depend on the choice of $D$, when the local actions are $2$-transitive:

\begin{corollary}
If the groups $\Gamma_1$ and $\Gamma_2$ of the pair $\mathbf{\Gamma}$ are $2$-transitive, then $\U(\mathbf{\Gamma})_{D_1}$ and $\U(\mathbf{\Gamma})_{D_2}$ are conjugate in $\U(\mathbf{\Gamma})$ for all countable dense subsets $D_1$ and $D_2$ of $\partial T_{n,m}$.
\end{corollary}

Moreover, \cref{prop:end-point:transitivity} allows us to show some genericity of $\U(\mathbf{\Gamma})_D$: any group element and actually any countable subgroup lies in a conjugated copy of $\U(\mathbf{\Gamma})_D$.

\begin{corollary}
\label{cor:il:maestro}
Let $\Gamma_1$ and $\Gamma_2$ be $2$-transitive permutation groups of $[n]$ and $[m]$, respectively.
Let $D$ be a dense subset of $\partial T_{n,m}$ and $\Gamma$ be a countable subgroup of $\U(\mathbf{\Gamma})$.
Then $\Gamma$ is conjugated to a subgroup of $\U(\mathbf{\Gamma})_D$. 
\end{corollary}

\begin{proof}
It suffices to observe that if $D'$ is $\bigcup_{\gamma\in\Gamma}\gamma D$ then $D'$ is a $\Gamma$-invariant countable dense subset of $\partial T_{n,m}$.
\end{proof}

\subsection{Topologies on \texorpdfstring{$\U(\mathbf{\Gamma})_D$}{U(Gamma)D}}
\label{sub:UD:topologies}

Throughout this subsection, let us fix the groups $\Gamma_1\leq\Sym(n)$ and $\Gamma_2\leq\Sym(m)$ and an arbitrary countable dense subset $D$ of $\partial T_{n,m}$.

Let us see that $\U(\mathbf{\Gamma})_D$ is not Polish with the relative topology (\cref{prop:UD:bad:topology}).

\begin{proposition}
\label{prop:UD:dense}
If $\Gamma_1$ and $\Gamma_2$ are $2$-transitive, then $\U(\mathbf{\Gamma})_D$ is dense in $\U(\mathbf{\Gamma})$.
\end{proposition}

\begin{proof}
$\U(\mathbf{\Gamma})$ is a Polish group, so in particular it is separable.
Thus there exists a countable dense subgroup $H$ of $\U(\mathbf{\Gamma})$.
By \cref{cor:il:maestro}, $H$ is included in some conjugate of $\U(\mathbf{\Gamma})_D$, so $\U(\mathbf{\Gamma})_D$ itself is dense in $\U(\mathbf{\Gamma})$.
\end{proof}

Since $\U(\mathbf{\Gamma})$ is equipped with the pointwise convergence topology on the set of vertices $V(T_{n,m})$, we have the following immediate consequence.

\begin{corollary}
\label{cor:UD:transitive:vertices:edges}
Assume that $\Gamma_1$ and $\Gamma_2$ are $2$-transitive and consider any finite subtree $F$ of $T_{n,m}$ and any $\phi \in \U(\mathbf{\Gamma})$.
Then there exists $\psi \in \U(\mathbf{\Gamma})_D$ such that $\psi|_F = \phi |_F$.
\end{corollary}

\begin{proposition}
\label{prop:UD:bad:topology}
Assume that $\Gamma_1$ and $\Gamma_2$ are $2$-transitive.
Then $\U(\mathbf{\Gamma})_D$ is not Polish when equipped with the topology inherited from $\U(\mathbf{\Gamma})$.
\end{proposition}

\begin{proof}
By \cref{prop:UD:dense}, the closure of $\U(\mathbf{\Gamma})_D$ in $\U(\mathbf{\Gamma})$ is $\U(\mathbf{\Gamma})$ itself.
Since $\Gamma_1$ and $\Gamma_2$ are $2$-transitive, $\U(\mathbf{\Gamma})$ acts transitively on $\partial T_{n,m}$ by \cref{prop:end-point:transitivity}, so there exist elements of $\U(\mathbf{\Gamma})$ that do not belong to $\U(\mathbf{\Gamma})_D$.
Thus $\U(\mathbf{\Gamma})_D \neq \U(\mathbf{\Gamma}) = \overline{\U(\mathbf{\Gamma})_D}$, so $\U(\mathbf{\Gamma})_D$ is not closed in $\U(\mathbf{\Gamma})$.
It is known that a subgroup of a Polish group is itself Polish (with the relative topology) if and only if it is a closed subgroup (for example by \cite[Excercise 9.6]{TheBible}), thus $\U(\mathbf{\Gamma})_D$ is not a Polish group when equipped with the topology inherited from $\U(\mathbf{\Gamma})$.
\end{proof}

Since $\U(\mathbf{\Gamma})_D$ acts by permutations on the countable dense subset $D$ of $\partial T_{n,m}$, it is natural to consider the pointwise convergence topology with this action.
Let us show that this is a Polish topology for the group $\U(\mathbf{\Gamma})_D$.

\begin{proposition}
\label{prop:UD:closed:in:SymD}
If $\Gamma_1$ and $\Gamma_2$ are closed, then $\U(\mathbf{\Gamma})_D$ embeds as a closed subgroup of $\Sym(D)$.
\end{proposition}

\begin{proof}
Throughout this proof, we are often going to tacitly use the simple fact that, since $D$ is dense in $\partial T_{n,m}$, for any finite subset $F$ of $V(T_{n,m})$ there exists a finite subset $E$ of $D$ such that the convex hull $[E]$ includes $F$.

Let $\iota \colon \U(\mathbf{\Gamma})_D \to \Sym(D)$ be the embedding given by the action of $\U(\mathbf{\Gamma})_D$ on the subset $D$ of the set of endpoints of $T_{n,m}$.
Assume that a sequence $\left(\iota(g_n)\right)_{n \in \N}$ of images via $\iota$ of elements of $\U(\mathbf{\Gamma})_D$ converges to some $\tau \in \Sym(D)$.
We need to show that there exists $g \in \U(\mathbf{\Gamma})_D$ such that $\iota(g) = \tau$.
We will first build $g$ from the converging sequence $\left(\iota(g_n)\right)$ as a permutation of $V(T_{n,m})$ and we will later prove that it is a tree automorphism with local actions in $\Gamma_1$ and $\Gamma_2$ (thus it belongs to $\U(\mathbf{\Gamma})$) and then that $\iota(g)=\tau$ (thus it belongs to $\U(\mathbf{\Gamma})_D$).

For any finite subset $E$ of $D$ with at least $3$ elements, let us define $g$ on the set of vertices of $[E]$.
Since the sequence $\left(\iota(g_n)\right)_{n \in \N}$ converges to $\tau$ in $\Sym(D)$, there exists $N \in \N$ such that $\iota(g_n)$ and $\iota(g_m)$ agree on $E$ for all $n,m \geq N$.
Since $E$ has at least three elements, this implies that $g_n$ and $g_m$ must agree on the convex hull $[E]$.
Then, for all $v \in [E]$, let us set $g(v) \coloneqq g_n(v)$ for any $n \geq N$.
This is a good definition because $g(v)$ does not depend on the choice of $E$.
Indeed, for any vertex $v$ in $[E_1] \cap [E_2]$, with $E_1$ and $E_2$ finite subsets of $D$ with at least $3$ elements each, there exists $N \in \N$ such that $g_n$ and $g_m$ agree on $[E_1 \cup E_2] \cap V(T_{n,m})$ for all $n,m \geq N$.
We have thus defined $g \in \Sym\left(V(T_{n,m})\right)$.

Let us now see that $g$ belongs to $\U(\mathbf{\Gamma})$.
Since $g(v)$ is defined as $g_n(v)$ for $n$ large enough, with $g_n \in \U(\mathbf{\Gamma})_D$, the permutation $g$ of $V(T_{n,m})$ preserves the bipartition of $V(T_{n,m})$.
Moreover, $g$ is a tree automorphism of $T_{n,m}$ for essentially the same reason:
for every edge $\{u,v\}$ of $T_{n,m}$, there exists a finite subset $E$ of $D$ such that $\{u,v\} \subset [E]$, so $g$ is defined on the pair $(u,v)$ as tree automorphisms $g_n \in \U(\mathbf{\Gamma})_D$ for large enough $n$.
Now let us show that $g$ belongs to $\U(\mathbf{\Gamma})$, i.e.,$g$ has local action in $\Gamma_1$ and $\Gamma_2$ at any vertex $v$ (depending on which set of the bipartition $v$ belongs to).
Let us enumerate the vertices that are adjacent to $v$ as $u_1, u_2, \dots$ and consider an increasing sequence $(E_i)_{i\in\N}$ of finite subsets of $D$ such that $\{v,u_1,\dots,u_i\} \subset [E_i]$ for all $i\in\N$.
Since $g(v,u_i) = g_{n_i}(v,u_i)$ for some large enough $n_i$, the local action $\sigma_v(g)$ of $g$ at $v$ is the limit of the sequence of elements $\sigma_v(g_{n_i})$ of $\Gamma_1$ or $\Gamma_2$.
This sequence converges in the permutation group of colors because it eventually stabilizes on each color.
Since we are assuming that the groups $\Gamma_1$ and $\Gamma_2$ are closed permutation groups, the limit $\sigma_v(g)$ also belongs to $\Gamma_1$ or $\Gamma_2$, as needed.

Let us finally see that $\iota(g)=\tau$.
For any $p \in D$, consider any finite subset $E$ of $D$ with at least $3$ elements and such that $p \in E$.
Then $[E]$ includes some infinite path $P$ leading to $p$ from some vertex $v_0 \in [E]$.
Hence, for $n$ large enough, $g$ agrees with $g_n$ on the path $P$, so in particular $\iota(g)(p) = \iota(g_n)(p) = \tau(p)$.
Ultimately, this means that $\iota(g)=\tau$ on all of $D$, as needed.
\end{proof}

A closed subgroup of a Polish group is always Polish, so we have the following corollary of \cref{prop:UD:closed:in:SymD}.

\begin{corollary}
$\U(\mathbf{\Gamma})_D$ is a Polish group when equipped with the pointwise convergence topology for its action on $D$.
\end{corollary}

\begin{remark}
The Polish topology on $\U(\mathbf{\Gamma})_D$ inherited from $\Sym(D)$ that we just described is stronger than the topology inherited from $\Sym\left(V(T_{n,m})\right)$ that we described in the first part of this section.
Indeed, any finite set $F$ of vertices is included in the convex hull $[E]$ of finitely many endpoints in $D$ in such a way that the pointwise stabilizer of $[E]$ includes the pointwise stabilizer of $F$ (it suffices to include in $E$, for each vertex $v$ in $F$, three endpoints in $D$ such that the three paths between them intersect at $v$).
\end{remark}

\subsection{Simplicity and Tits' independence property (P)}
\label{sub:UD:simple}

Recall that a group action $G \curvearrowright X$ is \emph{free} when
$$\forall g,h \in G, \forall x \in X, g(x)=h(x) \implies g=h.$$

In some less general form, the first direction of the following Proposition and the subsequent Corollary were already proved and used in \cite{HomeoABC}, inside the proof of Theorem 3.9.

\begin{proposition}
\label{prop:free:local:action}
The group $\Gamma_1$ (respectively, $\Gamma_2$) acts freely if and only if, for each $g \in \U(\mathbf{\Gamma})$, for all vertices $u$ and $v$ of the first (respectively, second) set of the bipartition of $V(T_{n,m})$, the local actions $\sigma_u(g)$ and $\sigma_v(g)$ are all the same element of $\Gamma_1$.
\end{proposition}

\begin{proof}
The statement and the proof are symmetrical with respect to switching $\Gamma_1$ and $\Gamma_2$, so let us work with the first entry $\Gamma_1$ and the first set of the bipartition.

Assume that $\Gamma_1$ acts freely and let $g \in \U(\mathbf{\Gamma})$.
It suffices to show that, for all $u$ and $v$ at distance $2$ and in the first set of the bipartition, $\sigma_u(g)=\sigma_v(g)$.
Let $w$ be the vertex at distance $1$ from both $u$ and $v$ and consider the half-edges $(u,w)$ and $(v,w)$.
They must have the same color $c$ by \cref{def:legal:coloring}.
For the same reasons, the images $\left(g(u),g(w)\right)$ and $\left(g(v),g(w)\right)$ must have the same color $\tilde{c}$.
Thus, $\sigma_u(g)$ and $\sigma_v(g)$ both map $c$ to $\tilde{c}$.
Since we are assuming that the action of $\Gamma_1$ is free, this implies that $\sigma_u(g) = \sigma_v(g)$, as needed.

Now assume that the action of $\Gamma_1$ is not free.
Then there exists some $\tau \in \Gamma_1$ such that $\tau(c)=c$ and $\tau(c_1) = c_2 \neq c_1$ (with $c,c_1,c_2$ distinct colors for the vertices of first set of the bipartition).
Consider three distinct vertices $u$, $v$ and $w$, where $d(u,w)=d(v,w)=1$ and $w$ lies in the second set of the bipartition (so $u$ and $v$ lie in the first), such that $\kappa(u,w)=\kappa(v,w)=c$.
Let $\tilde{u}_1$ and $\tilde{u}_2$ be vertices at distance $1$ from $u$ such that $\kappa(u,\tilde{u}_1)=c_1$ and $\kappa(u,\tilde{u}_2)=c_2$ and let $\tilde{v}$ be a vertex at distance $1$ from $v$ such that $\kappa(v,\tilde{v})=c_1$.
Consider the partial tree isomorphism $\{u,w,v,\tilde{u}_1,\tilde{v}\} \to \{u,w,v,\tilde{u}_2,\tilde{v}\}$ fixing $u$, $v$, $w$ and $\tilde{v}$ and mapping $\tilde{u}_1$ to $\tilde{u}_2$.
By Lemma 4.4 and Remark 4.5 of \cite{HomeoABC} together with \cref{prop:patchwork:elements}, there exist some $g \in \U(\mathbf{\Gamma})$ that extends $F$ and with local actions $\sigma_u(g)=\tau$ and $\sigma_v(g)=1_{\Gamma_1}$, as needed.
\end{proof}

\begin{corollary}
\label{cor:commutator:subgroup}
Suppose that $\Gamma_1 \leq \Sym(n)$ is abelian and acts freely on $[n]$ and that $\Gamma_2 \leq \Sym(m)$ is transitive and generated by its point stabilizers.
Then the commutator subgroup of $\U(\mathbf{\Gamma})$ is simple, has index $n$ and coincides with $\U(1,\Gamma_2)$.
\end{corollary}

\begin{proof}
Since $\Gamma_1$ acts freely, by \cref{prop:free:local:action} every element of $\U(\mathbf{\Gamma})$ has the same local action on the first set of the bipartition of $V(T_{n,m})$.
We can thus define the map $f$ that sends each element of $\U(\mathbf{\Gamma})$ to its local action on vertices of the first set of the bipartition.
This is a surjective group homomorphism $f \colon \U(\mathbf{\Gamma}) \to \Gamma_1$.

Note that $\Ker(f) = \U(1 \curvearrowright [n],\Gamma_2)$.
This is a simple group by \cite[Theorem 23]{biregular}, since $1$ is generated by its point stabilizers and by hypothesis $\Gamma_2$ is generated by its point stabilizers and transitive, thus non-trivial.
We now want to show that $\Ker(f)$ is precisely the commutator subgroup of $\U(\mathbf{\Gamma})$.

Since the codomain of $f$ is abelian (by hypothesis on $\Gamma_1$), the commutator subgroup of $\U(\mathbf{\Gamma})$ is contained in $\Ker(f)$.
Then the commutator subgroup of $\U(\mathbf{\Gamma})$ is a normal subgroup of the simple group $\Ker(f)$ and it is not trivial.
This implies that $\Ker(f)$ coincides with the commutator subgroup of $\U(\mathbf{\Gamma})$, as needed.
\end{proof}

We now turn our attention to the simplicity of stabilizers of countable dense subsets of endpoints.
We will prove and use Jacques Tits' property (P), see \cite{Tits}.

\begin{proposition}
\label{prop:UD_property_(P)}
If $\Gamma_1$ and $\Gamma_2$ are $2$-transitive, the group $\U(\mathbf{\Gamma})_D$ acts on the tree $T_{n,m}$ with Tits' independence property (P).
\end{proposition}

\begin{proof}
Let $F$ be the set of vertices of a path (finite or infinite).
Let $\pi_F$ denote the projection on $F$ and, for every vertex $v$, let $T_v$ denote the subtree $\pi_F^{-1}(v)$.
Let $(\U(\mathbf{\Gamma})_D)_F^{(v)}$ denote the group of automorphisms of $T_v$ induced by the pointwise stabilizer of $F$ under $\U(\mathbf{\Gamma})_D$.
We need to show that the group homomorphism from the pointwise stabilizer of $F$ under $\U(\mathbf{\Gamma})_D$ to $\prod_{v \in F} (\U(\mathbf{\Gamma})_D)_F^{(v)}$ mapping $g$ to $(g|_{T_v})_{v\in F}$ is surjective.

Given $\left(g_v\right)_{v \in F} \in \prod_{v \in F} (\U(\mathbf{\Gamma})_D)_F^{(v)}$, we can build an automorphism $g$ of $T_{n,m}$ that restricts to $g_v$ on each $\pi_F^{-1}(v)$ using Lemma 4.4 of \cite{HomeoABC}:
$f \colon F \to F$ is the identity and each $h_A$ is a restriction of $g_v$, where $A$ is one of the components of the complement of $v$ that does not intersect $F$.

The local action of $g$ at any vertex $w \in V(T_{n,m})$ belongs to $\Gamma_1$ or $\Gamma_2$ because each $g_v$ is the restriction of an element of $\U(\mathbf{\Gamma})$:
for $w \in V(T_{n,m}) \setminus F$ this is because $\sigma_w(g)=\sigma_w(g_v)$ for some $v \in F$, and for $w \in F$ it is because $\sigma_w(g) = \sigma_w(g'_w)$, where $g'_w$ is any automorphism of $T_{n,m}$ that acts as $g_w$ on $\pi_F^{-1}(v)$ and fixes $F$ pointwise.
For the very same reason, $D$ must be a $g$-invariant subset of $\partial T_{n,m}$.

Note that in general, if $D$ is a subset of $\partial T_{n,m}$, then the map $h$ produced by Lemma 4.4 of \cite{HomeoABC} belongs to the setwise stabilizer of $D$ if and only if the partial tree homomorphism $f$ maps $D \cap \overline{F}$ bijectively to $D \cap \overline F'$ and, for all component $A$ of $T_{n,m}\setminus F$, $h_A$ maps $D \cap \overline{A}$ bijectively to $D \cap \overline{h_A(A)}$.
We then have $g \in \U(\mathbf{\Gamma})_D$ as needed.
\end{proof}

\begin{proposition}
\label{prop:UD:edge:stabilizers}
Assume that $\Gamma_1$ and $\Gamma_2$ are $2$-transitive and that $n,m\geq3$.
Then $\U(\mathbf{\Gamma})_D$ is generated by its edge stabilizers.
\end{proposition}

\begin{proof}
Given $g \in \U(\mathbf{\Gamma})_D$, consider any edge $e$ of $T_{n,m}$ and its image $g(e)$.
Consider the unique path joining $e$ with $g(e)$, say that the vertices are $v_0,\dots,v_k$, with $v_0 \in e$ and $v_k \in g(e)$.
Let us show, by induction on the length $k$ of the path, that there exists $h \in \U(\mathbf{\Gamma})_D^+$ such that $hg(e)=e$.
This will imply that $g \in h^{-1}\U(\mathbf{\Gamma})_D^+ = \U(\mathbf{\Gamma})_D^+$ and thus concludes the proof.

If $k=0$ then $g(e)=e$ and there is nothing to prove.
If $k>0$, since $n,m\geq3$ the vertex $v_k$ is incident to some edge $\tilde{e}$ that is distinct from $g(e)$ and $\{v_{k-1},v_k\}$.
The actions of $\Gamma_1$ and $\Gamma_2$ are $2$-transitive, so there exists some $\sigma$ that fixes $\kappa(\tilde{e})$ and maps $\kappa\left(g(e)\right)$ to $\kappa\left(\{v_{k-1},v_k\}\right)$.
Then there exists an element $h_1$ of $\U(\mathbf{\Gamma})_D$ that stabilizes $\tilde{e}$ (in particular $h_1\in\U(\mathbf{\Gamma})_D^+$) and maps $g(e)$ to $\{v_{k-1},v_k\}$ (such element exists, for example, by \cref{cor:UD:transitive:vertices:edges}).
Now, the element $h_1g$ maps $e$ to the edge $\{v_{k-1},v_k\}$ at distance $k-1$ from $e$, so by the inductive hypothesis there exists $h_2 \in \U(\mathbf{\Gamma})_D^+$ such that $h_2h_1g$ fixes $e$.
\end{proof}

We are finally ready to apply Théorème 4.5 of \cite{Tits}.

\begin{theorem}
\label{thm:UD:simple}
If $\Gamma_1$ and $\Gamma_2$ are $2$-transitive permutation groups and $n,m\geq3$, then the group $\U(\mathbf{\Gamma})_D$ is simple.
\end{theorem}

\begin{proof}
Thanks to \cref{prop:UD:edge:stabilizers}, we know that $\U(\mathbf{\Gamma})_D = \U(\mathbf{\Gamma})_D^+$, where $\U(\mathbf{\Gamma})_D^+$ denotes the subgroup $\U(\mathbf{\Gamma})_D^+$ of $\U_(\mathbf{\Gamma})D$ generated by the edge stabilizers.
In particular, $\U(\mathbf{\Gamma})_D^+$ is not trivial, so it suffices to verify the hypotheses of Théorème 4.5 of \cite{Tits} to conclude that $\U(\mathbf{\Gamma})_D$ is simple.
Such hypotheses follow from the other results previously collected:
by \cref{prop:UD_property_(P)}, the group $\U(\mathbf{\Gamma})_D$ has property (P);
by \cref{prop:end-point:transitivity}, it fixes no endpoint;
\cref{cor:UD:transitive:vertices:edges} easily implies that $\U(\mathbf{\Gamma})_D$ cannot fix (setwise) any proper subtree.
\end{proof}

\begin{corollary}
\label{cor:UD:2:simple}
If $\Gamma$ is a $2$-transitive permutation group and $n \geq 3$, then $\U(\Gamma,\Sym(2))_D$ has simple index-$2$ subgroup $\U(\Gamma,1\curvearrowright[2])_D$, which is isomorphic to $\U(\Gamma)^+_D$.
\end{corollary}

\begin{proof}
Since $\Sym(2)$ acts freely on $[2]$, we can use \cref{prop:free:local:action} to define the surjective group homomorphism $f \colon \U(\Gamma,\Sym(2))_D \to \Sym(2)$ mapping each element of $\U(\Gamma,\Sym(2))_D$ to its local actions on the vertices of order $2$.
The kernel is $\U(\Gamma,1)_D$ (where $1$ denotes the trivial subgroup of $\Sym(2)$), which is an index-$2$ subgroup of $\U(\Gamma,\Sym(2))_D$.
Let us show that $\U(\Gamma,1)_D$ is simple.

Consider $\U(\Gamma)$ and recall that, since $\Gamma$ is $2$-transitive, $\U(\Gamma)^+$ has index $2$ in $\U(\Gamma)$ by \cite[Proposition 3.2.1]{BM00}.
Using this fact, let us see that the following identifications hold:
$$\U(\Gamma,1) \simeq \U(\Gamma)^+ \simeq \U(\Gamma,\Gamma).$$
The first one descends from \cref{rmk:regular:trees}:
the copy of $\U(\Gamma,1)$ in $\U(\Gamma)$ contains the index-$2$ subgroup $\U(\Gamma)^+$ of $\U(\Gamma)$ (because stabilizing an oriented edge of $T_n$ corresponds to fixing two edges of $T_{n,2}$ incident on the same vertex of order $2$), but it is not the entire $\U(\Gamma)$.
The second one holds for similar reasons undertaking the identification of $T_n$ with $T_{n,n}$:
the copy of $\U(\Gamma,\Gamma)$ in $\U(\Gamma)$ once again contains $\U(\Gamma)^+$ (because oriented edge stabilizers preserve the bipartition of the vertices) but is not $\U(\Gamma)$.
These identifications of groups arise from identifications of the trees $T_{n,1}$, $T_n$ and $T_{n,n}$ which preserve the endpoints, so they pass to the stabilizers of $D$ and we have
$$\U(\Gamma,1)_D \simeq \U(\Gamma)_D^+ \simeq \U(\Gamma,\Gamma)_D.$$
Now, $n \geq 3$ and $\Gamma$ is $2$-transitive, so $\U(\Gamma,\Gamma)_D$ is simple by \cref{thm:UD:simple}.
\end{proof}

\section{Kaleidoscopic groups}
\label{sec:kaleidoscopic:groups}

In this section, we extend the construction of kaleidoscopic groups, introduced in \cite{Kaleidoscopic}, to Wa\.zewski dendrites with more than one kind of branch points and study the stabilizers of countable dense subsets of endpoints. These tools will be essential when tuning UFOs.

\subsection{Wa\.zewski dendrites}

A \emph{dendrite} is a Peano continuum where every two points $x,y$ are joined by a unique arc, denoted by $[x,y]$ (equivalently, it contains no simple closed curve).
Each point of any dendrite is of one of the three following types:
\begin{itemize}
    \item a \emph{branch point} if it has order at least $3$;
    \item a \emph{regular point} if it has order $2$;
    \item an \emph{end-point} if it has order $1$.
\end{itemize}

The set of branch points of a dendrite $X$ will be denoted by $\Br(X)$ and, for all $n \in \N_{\geq3}$, we let $\Br_n(X)$ denote the set of branch points of order $n$.
Moreover, we denote by $\hat{p}$ the set of connected components of the complement of a branch point $p$, which are called \emph{branches}.
Finally, for all $p \in \Br(X)$ and $x \in X$, let $B_p(x)$ denote the unique element of $\hat{p}$ that contains $x$.

Given a non-empty subset $S$ of $\N_{\geq3}$, the \emph{Waz\.ewski dendrite} with order set $S$ is a dendrite $D_S$ satisfying the two following properties.
\begin{enumerate}
    \item Every branch point has order belonging to $S$.
    \item For all $s \in S$, every arc contains a point of order $s$.
\end{enumerate}
It is known that $D_S$ is unique up to homeomorphism. More about these dendrites and their homeomorphism groups may be found in \cite{DendriteGroups}. We emphasize that the groups of homeomorphisms of $D_S$ with the compact-open topology and the group of all bijections of $\Br(D_S)$ that preserve the betweenness relation with the pointwise convergence topology are isomorphic as Polish groups. The map that associates to an element of $\Homeo(D_S)$ its restriction to $\Br(D_S)$ gives the isomorphism \cite[Proposition 2.4]{DendriteGroups}.

\subsection{Kaleidoscopic colorings}\label{sec:kaleidoscopic_colorings}

Kaleidoscopic colorings and groups have been defined in \cite{Kaleidoscopic} in the specific case where $S$ is a singleton, i.e., all branch points have the same order. In our study of Julia sets and their homeomorphism groups, we will need dendrites with branch points of multiple orders and here we generalize kaleidoscopic colorings and groups in this more general setting (as suggested in \cite[Remark 3.10]{Kaleidoscopic}).

A \emph{coloring} of $D_S$ is a map
\[ \kappa \colon \bigsqcup_{p\in\Br(D_S)} \hat{p} \to \bigcup_{s \in S} [s] \]
such that, $\forall p \in \Br(D_S)$ and $\forall s \in S$, if the order of $p$ is $s$ then $\kappa$ restricts to a bijection $\hat{p} \to [s]$. In particular, a coloring of $\Br(D_S)$ can be thought as an element of $(\bigcup_{s\in S}[s])^{\Br(D_S)}$. If $\bigcup_{s\in S}[s]$ is endowed with the discrete topology and $(\bigcup_{s\in S}[s])^{\Br(D_S)}$ with the product topology then the latter is a Polish space and one checks that the subspace of colorings is a $G_\delta$ subspace, thus Polish as well.

A coloring $\kappa$ is \emph{kaleidoscopic} if $\forall x, y \in D_S$, $\forall s\in S$, $\forall a\neq b \in [s]$, there exists $z \in (x,y) \cap \Br_s(D_S)$ such that $\kappa(B_{z}(x))=a$, $\kappa(B_{z}(y))=b$.

Let us observe that $\Homeo(D_S)$ acts on the space of colorings by precomposition and this action is continuous. Moreover the subspace of kaleidoscopic colorings is invariant.

\begin{proposition}
\label{prop:kaleidoscopic:colorings}
Let $S \subseteq \N_{\geq3}$.
\begin{enumerate}
    \item The subset of kaleidoscopic colorings of $D_S$ is a dense $G_\delta$-set of the space of all colorings
    \item Let $\kappa,\kappa'$ be kaleidoscopic colorings and let $(e_1,e_2)$ and $(f_1,f_2)$ be pairs of distinct endpoints of $D_S$. Let $x\in[e_1,e_2]$ and $y\in [f_1,f_2]$ be branch points of the same order and let $X_i$ and (resp. $Y_i$) be the branch at $x$ (resp. $y$) that includes $e_i$, for $i=1,2$. Assume that $\kappa(X_1)=\kappa'(Y_1)$ and $\kappa(X_2)=\kappa'(Y_2)$. Then there is $g\in \Homeo(D_S)$ such that $\kappa'=g\circ\kappa$, $g(x)=y$ and $g(e_i)=f_i$ for $i=1,2$.
\end{enumerate} 
\end{proposition}

This proposition implies that the space of kaleidoscopic colorings is a comeager orbit in the space of all colorings.

\begin{proof}
The proposition gathers Proposition 3.3 (existence) and Theorem 3.4 (uniqueness up to homeomorphism) in \cite{Kaleidoscopic} where $S$ is a singleton. The proofs can be repeated mutatis mutandis where $S$ is not a singleton.
\end{proof}

The following Lemma will be useful in \cref{thm:identifications_groups} alongside \cref{lem:exist:legal:colorings}.
\begin{lemma}\label{lem:exist:kaleidoscopic:colorings}
Let $D_S$ be a Wa\.zweski dendrite with order set $S \subseteq \N\cup\{\infty\}$.
For all $s\in S$, let $\Gamma_s\leq\Sym(s)$ be closed and $2$-transitive subgroups.
For all $b\in\Br(D_S)$, if $s$ is the order of $b$, let $\varphi_b$ be a bijection $\hat{b}\to[s]$.
Then there exists a kaleidoscopic coloring such that, for all $b\in\Br(D_S)$,
\[ b\in\Br_s(D_S) \implies \kappa|_{\hat{b}}\circ\varphi_b^{-1}\in\Gamma_s. \]
\end{lemma}

\begin{proof}
Let $\mathbb{X}$ be the space of all those colorings (not necessarily kaleidoscopic) satisfying the condition
\[ \forall s\in S, \forall b\in\Br_s(D_S), \exists g\in\Gamma_s \text{ such that } \kappa|_{\hat{b}}=g\circ\varphi_b. \]
Note that $\mathbb{X}$ is non-empty (for example, setting $\kappa|_{\hat{b}}=\varphi_b$ produces an element of $\mathbb{X}$).
Since each $\Gamma_s$ is closed, the condition $\kappa|_{\hat{b}}\circ \varphi_b^{-1}\in\Gamma_s$ is closed, so $\mathbb{X}$ is a closed subspace of the space of all colorings.

For all $p\neq q$ in $\Br(D_S)$, all $s\in S$ and all $a\neq b$ in $[s]$, let $\mathbb{K}_{p,q}^{a,b}$ be the space of elements $\kappa$ of $\mathbb{X}$ satisfying the kaleidoscopic condition for the points $p$ and $q$ and the colors $a$ and $b$, i.e.,
\[ \exists z\in(p,q)\cap\Br_s(D_S) \text{ such that } \kappa\left(B_z(p)\right)=a \text{ and } \kappa\left(B_z(q)\right)=b. \]
Note that $\mathbb{K}_{p,q}^{a,b}$ is open in $\mathbb{X}$, since the condition of fixing finitely many images of $\kappa$ is open.
We claim that $\mathbb{K}_{p,q}^{a,b}$ is dense in $\mathbb{X}$.
Since $\mathbb{X}$ is a non-empty Baire space, this will imply that the intersection of the dense open spaces $\mathbb{K}_{p,q}^{a,b}$ over all $p$, $q$, $a$ and $b$ is non-empty, as needed.

To prove that $\mathbb{K}_{p,q}^{a,b}$ is dense in $\mathbb{X}$, recall that basic neighborhoods of $\mathbb{X}$ are given by setting finitely many values of $\kappa$ as some element of $\mathbb{X}$.
Thus, assume that $\overline{\kappa}\in\mathbb{X}$ and $B_1,\dots,B_m\in\bigcup_{b\in\Br(D_S)}\hat{b}$ and let us show that there exists $\kappa\in\mathbb{K}_{p,q}^{a,b}$ such that $\kappa(B_i)=\overline{\kappa}(B_i)$.
Since branch points of order $s$ are arcwise dense, there exists $z\in\Br_s(D_S)\cap(p,q)$ such that $\{B_1,\dots,B_m\}\cap\hat{z}=\emptyset$.
The group $\Gamma_s$ is $2$-transitive, so there exists $g\in\Gamma_s$ such that $g\left(\varphi_z\left(B_z(p)\right)\right)=a$ and $g\left(\varphi_z\left(B_z(q)\right)\right)=b$.
Let us set $\kappa|_{\hat{z}}\coloneqq g\circ\varphi_z$ so that $\kappa\left(B_z(p)\right)=a$ and $\kappa\left(B_z(q)\right)=b$.
Note that the condition for belonging to $\mathbb{X}$ is thus satisfied by $\kappa$ for the point $z\in\Br(D_S)$.
For all $B\notin\hat{z}$, we set $\kappa(B)=\overline{\kappa}(B)$.
Then, since $\overline{\kappa}\in\mathbb{X}$, the condition for belonging to $\mathbb{X}$ is satisfied by $\kappa$ for all $b\in\Br(D_S)\setminus\{z\}$ too.
Then $\kappa$ is an element of $\mathbb{K}_{p,q}^{a,b}\cap\mathbb{X}$, as needed.
\end{proof}

\subsection{Kaleidoscopic groups}

Thanks to \cref{prop:kaleidoscopic:colorings}, from here on we will assume that $D_S$ is equipped with a kaleidoscopic coloring $\kappa$.

Fix $p \in \Br_s(D_S)$ (i.e., $p$ has order $s$), and consider $\phi \in \Homeo(D_S)$.
We define the \emph{local action} of $\phi$ at $p$ as
\[ \sigma_p(\phi) \coloneqq \kappa \circ \phi \circ \left(\kappa|_{\hat{p}}\right)^{-1} \in \Sym(s). \]
\begin{definition}

Assume that, for all $s \in S$, one is given permutation groups $\Gamma_s \leq \Sym(s)$.
Let us denote by $\mathbf{\Gamma}$  such a collection $\{\Gamma_s \mid s \in S\}$.
We define
\[ \K(\mathbf{\Gamma}) \coloneqq \left\{ \phi \in \Homeo(D_S) \mid \forall s \in S,\ \forall p \in \Br_s(D_S),\ \sigma_p(\phi) \in \Gamma_s \right\}. \]
\end{definition}

Observe that if each $\Gamma_s$ is $\Sym(s)$ then $\K(\mathbf{\Gamma})$ is merely $\Homeo(D_S)$.

In the following proposition, we endow each $\Sym(s)$ with the pointwise convergence topology and $\Homeo(D_S)$ with the Polish topology described above.

\begin{proposition}\label{prop:punta:innominata}
The kaleidoscopic group $\K(\mathbf{\Gamma})$ is closed in $\Homeo(D_S)$ if and only if, for all $s\in S$, $\Gamma_s$ is closed in $\Sym(s)$.
\end{proposition}

\begin{proof}
The proof of \cite[Proposition 5.3]{Kaleidoscopic} can be repeated verbatim where $\Phi_x\colon\Homeo(D_S)\to\Sym(s)$ for $x\in\Br_s(D_S)$.
\end{proof}

Let us recall that a permutation group $G\leq \Sym(B)$ of a set $B$ is \emph{oligomorphic} if all diagonal actions $G\curvearrowright B^n$ have finitely many orbits for all $n\in \N$. In case $B$ is finite, this is automatically satisfied.

\begin{proposition}
\label{prop:kaleidoscopic:oligomorph}
The group $\K(\mathbf{\Gamma})\leq \Sym(\Br(D_S))$ is oligomorphic if and only if $S$ is finite and every $\Gamma_s\leq \Sym(s)$ is oligomorphic.
\end{proposition}

\begin{proof}
First observe that oligomorphy implies that $S$ is finite, since $\Homeo(D_S)$ acts oligomorphically on branch points if and only if $S$ is finite \cite[Corollary 6.8.]{DendriteGroups}. Under the assumption that $S$ is finite, the equivalence is proved as in \cite[Theorem 5.9]{Kaleidoscopic}, essentially relying on the second point of \cref{prop:kaleidoscopic:colorings}.
\end{proof}

\begin{proposition}
\label{prop:simple_kaleidoscopic_groups}
For any $\mathbf{\Gamma}$, the kaleidoscopic group $\K(\mathbf{\Gamma})$ is simple.
\end{proposition}

\begin{proof}
The proof is essentially the same as the one of \cite[Theorem 6.3]{Kaleidoscopic}. The group $\K(\mathbf{\Gamma})$ acts transitively on branch points of a given order by the second point of \cref{prop:kaleidoscopic:colorings} and since these points are arcwise dense, the action is dendro-minimal (there is no strict invariant subdendrite). In particular any normal subgroup $N$ is dendro-minimal as well. Since the proof of \cite[Proposition 6.2]{Kaleidoscopic} extends readily to our situation, any element of $\K(\mathbf{\Gamma})$ is the product of three elements $g_i\in \K(\mathbf{\Gamma})$ fixing pointwise some branch. Hence, to prove the theorem, it suffices to show that every normal subgroup contains every element fixing pointwise a branch. This is proved exactly as in the proof of \cite[Proposition 6.2]{Kaleidoscopic}.
\end{proof}

\subsection{Stabilizers of countable dense subsets of endpoints}

The following proposition reminds of the similar statement for universal groups (\cref{prop:end-point:transitivity}), but let us emphasize that no assumption at all is required on the collection of groups $\mathbf{\Gamma}$.

\begin{proposition}
\label{prop:KD:generic}
For any collection $\mathbf{\Gamma}$, the group $\K(\mathbf{\Gamma})$ acts transitively on the spaces of triples $(p,q,D)$ where $D$ is a countable dense subset of $\Ends(D_S)$ and $p$ and $q$ are distinct points of $D$.
\end{proposition}

\begin{proof}
It suffices to prove the result where each $\Gamma_s$ is the trivial group.
So, let us consider $\K(\mathbf{1})$.

Let $A,B$ be two countable dense subsets of $\Ends(D_S)$. Let us enumerate them: $A=\{a_i\}$ and $B=\{b_i\}$. Using a back and forth technique, we construct sequences $A_i, B_i,\gamma_i$ for $i\in\N$ such that

\begin{enumerate}
    \item $A_i$ (resp. $B_i$) is a finite center-closed subset of $D_S$ such that $a_1,\dots,a_i\in A_i$ (resp. $b_1,\dots, b_i\in B_i$).
    \item For any $i\in\N$, $A_i\subseteq A_{i+1}$ and $B_i\subseteq B_{i+1}$ and the restriction of $\gamma_{i+1}$ to $A_i$ coincides with $\gamma_i$.
    \item The map $\gamma_i\colon A_i\to B_i$ is a bijection that preserves betweenness and orders of points.
    \item For any branch point $x\in A_i$ and $y\neq x$ in $A_i$, $\kappa(B_x(y))=\kappa(B_{\gamma_i(x)}(\gamma_i(y))$.
\end{enumerate}

Assume such sequences have been constructed. For any branch point $x$ of $D_S$, we define $\gamma(x)$ to be $\gamma_i(x)$ for $i$ large enough such that $x\in A_i$ (which eventually happens since any branch point can be realized as the center of three points in $A$ be density). The map $\gamma\colon \Br(D_S)\to\Br(D_S)$ that we just defined is injective since the $\gamma_i$'s are so. It is surjective since any branch point eventually belongs to $B_i$ for $i$ large enough. Moreover it preserves betweenness and thus by \cite[Proposition 2.4]{Kaleidoscopic} it is the restriction of some homeomorphisms, which we also denote $\gamma$ of $D_S$. By definition of the topology on $D_S$ (the collection of branches is a subbasis of the topology), $\gamma$ has to coincide with $\gamma_i$ on $A_i$. In particular, $\gamma$ maps bijectively $A$ to $B$.
The fourth condition implies that $\gamma\in\K(\mathbf{1})$ as desired.

Now let us construct such sequences. Let $A_1=\{a_1,a_2\}$, $B_1=\{b_1,b_2\}$ and $\gamma_1(a_j)=b_j$ for $j=1,2$. Assume $A_i, B_i,\gamma_i$ have been constructed with the above properties. 

If $a_{i+1}\in A_i$, we set $A_i'=A_i, B_i'=B_i$ and $\gamma_i'=\gamma_i$. If $a_{i+1}\notin A_i$, let $a$ the projection of $a_{i+1}$ to $[A_i]$, the minimal subdendrite that contains $A_i$. If $a$ is already a point of $A_i$ (necessarily a branch point), then the branch at $a$ containing $a_{i+1}$ does not contain any point of $A_i$. So let choose a point $b\in B$ in the branch at $\gamma_i(a)$ with color $\kappa(B_a(a_{i_1}))$, which exists by density. Define $A'_i=A_i\cup\{a,a_{i+1}\}$, $B_i'=B_i\cup\{\gamma_i(a),b\}$ and $\gamma_i'$ extending $\gamma_i$ with $\gamma_i'(a_{i+1})=b$. 

If $a\notin A_i$ then there are $x,y\in A_i$ such that $a\in(x,y)$ and $(x,y)\cap A_i=\emptyset$. By the kaleidoscopic condition choose $b\in(\gamma_i(x),\gamma_i(y))$ with the same order as $a$ and such that $\kappa(B_a(x))=\kappa(B_b(\gamma_i(x))$ and $\kappa(B_a(y))=\kappa(B_b(\gamma_i(y))$. Choose $b'\in B$ that belongs to the branch with color $\kappa(B_a(a_{i+1}))$ at $b$. Let $A_i'=A_i\cup\{a,a_{i+1}\}$, $B_i'=B_i\cup\{b,b'\}$ and define $\gamma_i'$ by extending $\gamma_i$ such that $\gamma_i'(a)=b$ and $\gamma_i'(a_{i+1})=b'$. 

Arguing similarly depending on whether $b_{i+1}$ belongs to $B'_i$ or not, we construct $A_{i+1},B_{i+1}$ and $\gamma_{i+1}$ from $A'_i,B_i',\gamma'_i$ with the same method and one checks that all conditions are satisfied.
\end{proof}

As a consequence, all (setwise) stabilizers $\K(\mathbf{\Gamma})_D$ of a countable dense subset $D\subset \Ends(D_S)$ form a unique conjugacy class of subgroups of $\K(\mathbf{\Gamma})$.
Moreover, with the same short argument as in \ref{cor:il:maestro}, we get the following corollary leading to the density of $\K(\mathbf{\Gamma})_D$.

\begin{corollary}
    For any countable subgroup $G$ of $\K(\mathbf{\Gamma})$, there is a countable dense $D$ such that $G\leq\K(\mathbf{\Gamma})_D.$
\end{corollary}

Let us then fix an arbitrary countable dense subset $D\subset\Ends(D_S)$. Since $\K(\mathbf{\Gamma})_D$ is not closed ($\K(\mathbf{\Gamma})$ acts transitively on $\Ends(D_S)$), it is not Polish with the relative topology from $\Homeo(D_S)$. Since the action $\K(\mathbf{\Gamma})_D\curvearrowright D$ is faithful (an element acting trivially on $D$ acts trivially on $D_S$ by density), $\K(\mathbf{\Gamma})_D$ embeds as a subgroup of $\Sym(D)$.

\begin{lemma}
\label{lem:KD:closed}
If each $\Gamma_s$ in $\mathbf{\Gamma}$ is closed in $\Sym(s)$, then the subgroup $\K(\mathbf{\Gamma})_D$ is closed in $\Sym(D)$.
\end{lemma}

\begin{proof}
The following proof is not very different from that of the fact that $\K(\mathbf{\Gamma})$ is closed in $\Homeo(D_S)$ and it relies on the fact that all the ingredients that we need are determined by the images of finitely many points in $D$.

Assume that a sequence $g_n$ in $\K(\mathbf{\Gamma})_D$ converges to some $\varphi\in\Sym(D)$.
Let us first extend $\varphi$ to an element of $\Homeo(D_S)_D$.
Since $D$ is dense in $\Ends(D_S)$, for each branch point $b$ there exist three points of $D$ with center $b$, so their images under a homeomorphism of $D_S$ determine the image of $b$.
More generally, the image of any finite subset $B$ of $\Br(D_S)$ is determined by the image of a finite subset $X_B$ of $D$.
For every finite subset $B$ of $\Br(D_S)$ there exists $N_B\in\mathbb{N}$ so that, for all $n\geq N_B$, the $g_n$'s all agree with $\varphi$ on $X_B$.
We define $\Sym(\Br(D_S))$ by setting it as $g_n|_B$ for some (and thus all) $n\geq N_B$, over an inclusion-increasing sequence of finite sets $B$ whose union is $\Br(D_S)$.
Since each $g_n$ preserves the betweenness relation, it is easy to check that $g$ does too, so $g$ belongs to $\Homeo(D_S)$ by \cite[Proposition 2.4]{Kaleidoscopic}.
Also note that $g|_D=\varphi$, so $g\in\Homeo(D_S)_D$.

Finally, let $b\in\Br(D_S)$.
Since $D$ is dense in $\Ends(D_S)$, for all finite subsets $X$ of $\hat{b}$ there exists a finite subset $Y_X$ of $D$ that intersects all elements of $X$.
Therefore the image of $Y$ under $g$ determines the image of $X$.
It follows that the local action $\sigma_b(g)$ is the limit of the local actions $\sigma_b(g_n)$.
Since the local action groups are closed by hypothesis, we conclude that $g\in\K(\mathbf{\Gamma})_D$, as needed.

\end{proof}

\begin{theorem}
\label{prop:KD:simple}
Every $\K(\mathbf{\Gamma})_D$ is simple.
\end{theorem}

\begin{proof}
The group $\K(\mathbf{1})_D$ acts transitively on $\Br_s(D_S)$ for any $s\in S$. In particular, it is dendro-minimal. The proof of \cite[Proposition 6.2]{Kaleidoscopic} works as well for $\K(\mathbf{\Gamma})_D$ and thus any of its elements is the product of three elements of $\K(\mathbf{\Gamma})_D$ fixing pointwise a branch. The rest of the proof of \cite[Theorem 6.3]{Kaleidoscopic} can be reproduced verbatimely.
\end{proof}

\section{Ufology}
\label{sec:UFOs}

\subsection{Definition of UFOs}
\begin{definition}\label{def:UFO}
Let $S$ be a finite subset of $\N_{\geq3}$.
A \emph{UFO with order set $S$}, or an $S$-UFO for short, is a Peano continuum $X$ satisfying the following conditions.
\begin{enumerate}[label=\alph*.]
    \item Distinct circles are disjoint.
    \item Identifying points on a common circle, we get a quotient topological space that is a Wa\.zewski dendrite with order set $S\cup\{\infty\}$.
    \item Points of $X$ that lie on some circle, and only them, are mapped to points of infinite order by the quotient map. 
    \item Cut points of $X$ on a circle are dense and have order $2$.
\end{enumerate}
\end{definition}

\begin{remark}
Intuitively, an $S$-UFO is obtained from the Waz\.ewski dendrite $D_{S\cup\{\infty\}}$ by blowing up all points of infinite orders and attaching branches to dyadic points in the corresponding circle.
\end{remark}

\begin{example}
It follows from \cite[Proposition 2.5]{HomeoABC} that the airplane Julia set (\cref{fig:airplane}) is a UFO with empty order set.
\end{example}

\begin{example}
The Kokopelli Julia set (\cref{fig:kokopelli}) is the Julia set associated to the center $c$ of the hyperbolic component whose root has external argument $3/15$ ($c\simeq 0.157+i1.032$). Arguments from the rest of the paper show that it is a UFO: its Hubbard Bonsai is reduced to a point (see \cref{sec:irreducibility_Hubbard_bonsai}), so it is irreducible and since it is not a star, it is, moreover, primitive (see \cref{sec:primitivity_Hubbard_bonsai}). So, by \cref{thm:UFOs}, the Kokopelli Julia set is a UFO and since its Hubbard tree has a unique branch point, which has order 3, the Kokopelli Julia set is a UFO with order set $\{3\}$.
\end{example}

\begin{remark}\label{rmk:UFO:coloring}
Given a UFO $X$ with order set $S$, let $\pi_X$ be the quotient map for the relation ``to belong to a common circle'' and let $D=D_{S\cup\{\infty\}}$ be the quotient, which is a Wa\.zewski dendrite.
By condition d of \cref{def:UFO}, for each circle $C$ of $X$ the set $\Delta_C$ of cut points lying on $C$ is a countable dense subset of $C$.
The separation relation of $C$ restricted to the countable set $\Delta_C$ is a dense separation relation.
Let $\Delta$ denote an arbitrary countable dense subset of $S^1$ and equip $\Delta$ with the separation relation induced from $S^1$.
Recall that all such sets are isomorphic (see \cite[Appendix A]{HomeoABC}).
For each $C$, set an isomorphism between $\Delta_C$ and $\Delta$.
By condition d of \cref{def:UFO}, each connected component of $X\setminus C$ corresponds to a unique point of $\Delta_C$.
In this way, $\pi_X$ induces a bijection $c_X\colon \hat{b}\to\Delta$.
Note that a permutation $\tau$ of $\hat{b}$ corresponds to a homeomorphism of the circle $\pi_X^{-1}(b)$ if and only if
\[c_X\circ\tau\circ c_X|_{\hat{b}}^{-1}\in\Aut(\Delta),\]
since each element of $\Aut(\Delta)$ extends uniquely continuously to a homeomorphism of the circle $S^1$.
\end{remark}

\subsection{Topological characterization of UFOs}

The abstract characterization of the airplane \cite[Definition B]{HomeoABC} can be extended to UFO's. Let us recall that if $X$ is a topological space and $Y\subset X$ then two points are separated by $Y$ if they lie in different connected components of $X\setminus Y$.

\begin{theorem}
\label{thm:UFOs}
Let $X$ be a Peano continuum and $S$ a finite subset of $\N_{\geq3}$.
The space $X$ is an $S$-UFO if and only if the following conditions hold.
\begin{enumerate}
    \item The set of all cut points in $X$ that belong to circles is dense in that circle.
    \item If two points in $X$ do not belong to a common circle, they are separated by a circle and, for every $s\in S$, by a point of order $s$.
    \item Distinct circles are disjoint.
    \item Every branch point has order in  $S$.
    \item Every point on a circle has order at most $2$.
\end{enumerate}
\end{theorem}

\begin{proof}
Assume that $X$ is a Peano continuum that satisfies the five points 1 to 5 of the statement.
Let us prove that then it must satisfy the four points a, b, c and d of \cref{def:UFO}.

Let $\sim$ denote the relation on $X$ of being equal or belonging to a common circle.
It is always reflexive and symmetric.
It is transitive by condition 3, which proves point a of \cref{def:UFO}.
We will thus denote by $Q$ the quotient space $K/\sim$ and by $\pi$ the quotient map $X \to Q$.

Let us start by proving that $\sim$ is a closed relation.
If $(x_n,y_n)$ is a sequence in $X\times X$ converging to $(x,y) \in X\times X$ such that $x \not\sim y$, then by condition 2 there exists $p \in X$ separating $x$ and $y$.
The components $C_x$ and $C_y$ of $X\setminus \{p\}$ that contain $x$ and $y$, respectively, are open because $X$ is locally connected, so $x_n$ and $y_n$ must eventually lie in $C_x$ and $C_y$, respectively.
This means that $x_n$ and $y_n$ are eventually separated by $p$, so eventually $x_n \not\sim y_n$, as needed.

Now, since $\sim$ is closed and $X$ is a compact connected locally connected metrizable space, the quotient space $Q$ has these properties as well (see for example \cite{GenTop}: Theorem 4.2.13 for metrizability and Exercise 6.3.3(d) for local connectedness).
This means that $X$ is a Peano continuum.

Note that, by condition 3, any two arcs in $X$ between the same two points meet the same circles (for more detail, see \cite[Lemma 2.2]{HomeoABC}).
By condition 2, one sees that any non-trivial arc $[x,y]$ in $Q$ is the closure of the image via the quotient map $\pi$ of the set of circles in $X$ separating the preimages of $x$ and $y$.
Together, these two facts yield that any two points of $Q$ are joined by a unique arc, so $Q$ is a dendrite.

Points of $Q$ are either images via $\pi$ of a circle of $X$ or of a single point of $X$ that does not lie on a circle.
By condition 1, the image of any circle of $X$ is a branch point of $Q$ of infinite order.
On the other hand, if $x$ is the image of a point $p\in X$ that does not lie on a circle, then the connected components of $X\setminus \{p\}$ are open and saturated with respect to $\sim$, thus $x$ has the same order of $p$.
This shows point c of \cref{def:UFO} and implies, together with conditions 2 and 4, that $Q$ is a Wa\.zewski dendrite $D_{S\cup\{\infty\}}$, proving point b of \cref{def:UFO}. Finally, point d of \cref{def:UFO} follows directly from conditions 1 and 5. 

Conversely, assume that Conditions a, b, c and d of \cref{def:UFO} are satisfied. It is clear that Condition 3 follows from Condition a. Let $x\in X$ be a branch point. It does not lie on a circle by Condition d and thus $\pi_X(x)$ and $x$ have the same order as above. This, together with Conditions b and c, proves Condition 4. Condition d shows Conditions 1 and 5. Finally, take two points that do not belong to a common circle. Their images in the quotient dendrite, which is a Wa\.zewski dendrite, are separated by points of all orders in $S\cup\{\infty\}$ which implies Condition 2.
\end{proof}

Conditions 1 and 2 of \cref{thm:UFOs} together with \cite[Proposition 1.9]{HomeoABC} readily imply the following fact.

\begin{corollary}
\label{cor:UFO:subbasis}
If $X$ is a UFO, the collection of all connected components of $X$ minus finitely many cut points that lie on circles is a subbasis for the topology of $X$.
\end{corollary}

\subsection{Uniqueness of UFOs}
\label{sub:UFO:uniqueness}

What follows is a generalization of the arguments used in \cite[Section 2]{HomeoABC} to show the uniqueness (up to homeomorphisms) of the airplane.

For each infinite-order branch point $b$, let $\varphi_b\colon\hat{b}\to \Delta$ be the restriction of the coloring $c_X$ to $\hat{b}$ from \cref{rmk:UFO:coloring}. By \cref{lem:exist:kaleidoscopic:colorings}, there exists a kaleidoscopic coloring $\kappa_X$ of $D$ such that $\kappa_X\circ c_X|_{\hat{b}}^{-1}\in\Aut(\Delta)$ for each infinite-order branch point $b$.
For each UFO $X$ with order set $S$, we will equip $D$ with such kaleidoscopic coloring $\kappa_X$.

\begin{proposition}\label{prop:homeo:dendrite:induces:homeo:UFOs}
Let $X$ and $Y$ be UFOs with the same order set $S$ and let $D=D_{S\cup\{\infty\}}$.
Let $\varphi$ be a homeomorphism of $D$ such that $\kappa_Y\circ\varphi\circ\kappa_X|_{\hat{b}}^{-1}\in\Aut(\Delta)$ for each infinite-order branch point $b$.
Then there exists a homeomorphism $\psi \colon X \to Y$ such that $\varphi\circ\pi_X = \pi_Y\circ\psi$.
\end{proposition}

\begin{proof}
Let $\pi_X$ and $\pi_Y$ be the quotient maps from $X$ and $Y$, respectively, to $D$.
They are injective on points of $X$ and $Y$ that do not lie on circles, so we can define a continuous bijection $\psi$ on points of $X$ that do not lie on a circle as $\pi_Y^{-1} \circ \varphi \circ \pi_X$.
We now want to extend $\psi$ to a bijection $X \to Y$.

For every infinite-order branch point $b$ of $D$, we have
\[c_Y\circ\varphi\circ c_X|_{\hat{b}}^{-1}=\left(c_Y\circ\kappa_Y|_{\hat{b}}^{-1}\right)\circ\left(\kappa_Y\circ\varphi\circ\kappa_X|_{\hat{b}}^{-1}\right)\circ\left(\kappa_X\circ c_X|_{\hat{b}}^{-1}\right)^{-1},\]
which belongs to $\Aut(\Delta)$.
Then $\varphi|_{\hat{b}}$ induces a homeomorphism between the circles $\pi_X^{-1}(b)\to\pi_Y^{-1}(\varphi(b))$, by which we extend $\psi$.
We now have a bijection $\psi \colon X \to Y$ such that $\varphi\circ\pi_X = \pi_Y\circ\psi$ and we now need to show that it is a homeomorphism.
Since $X$ and $Y$ are compact and Hausdorff, it suffices to show that $\psi$ is continuous.
Thanks to \cref{cor:UFO:subbasis}, this follows by observing that $\psi$ maps between the components of the complements of finitely many cut points that belong to circles in $X$ and in $Y$.
\end{proof}

\begin{theorem}\label{thm:uniqueness:UFOs}
Two UFOs are homeomorphic if and only if they have the same order sets.
\end{theorem}

\begin{proof}
Since the order of points is a topological invariant, if two UFOs are homeomorphic then they must have the same order set.
Let us assume that $X$ and $Y$ are UFOs with the same order set $S$ and let $D_X, D_Y$ be the respective quotient dendrites, which are Wa\.zewski dendrites with order set $S\cup\{\infty\}$ and with kaleidoscopic coloring $\kappa_X, \kappa_Y$. Since the groups of homeomorphisms of such Wa\.zewski dendrites act transitively on kaleidoscopic colorings (second point of \cref{prop:kaleidoscopic:colorings}), there is a homeomorphism $\varphi\colon D_X\to D_Y$ such that $(\kappa_Y)|_{\hat{\varphi(b)}}\circ\varphi=(\kappa_X)|_{\hat{b}}$ for all $b\in\Br(D_X)$. In particular, the hypotheses of \cref{prop:homeo:dendrite:induces:homeo:UFOs} are satisfied and there is a homeomorphism between $X$ and $Y$.
\end{proof}

\subsection{Homeomorphism groups of UFOs}
\label{sub:UFO:homeos:group}

Let us first prove a fact that will help us show that the abstract group isomorphism that we will build is also an isomorphism of Polish groups. Let us recall that the topology on $\Homeo(X)$, where $X$ is a compact metrizable space, is the uniform convergence topology and that the topology on a universal or kaleidoscopic group is the pointwise convergence topology on the space of branch points of the corresponding tree or dendrite. These topologies are both Polish. 

\begin{proposition}\label{prop:unique:polish:topology}
Let $S\subset \N_{\geq3}\cup\{\infty\}$ and assume that $\Gamma_s$ is a closed permutation group of $[s]$ for all $s\in S$.
Then $\K(\mathbf{\Gamma})$ has a unique Polish topology.

Assume further that $S=\{s_1,s_2\}$, that $\infty\in S$ and that $\Gamma_{s_1}$ and $\Gamma_{s_2}$ are $2$-transitive.
Then $\U(\Gamma_{s_1},\Gamma_{s_2})$ has a unique Polish topology.
\end{proposition}

\begin{proof}
Equip dendrites and trees (in the case of trees, the set of vertices) with the observer's topology.
Then both universal and kaleidoscopic groups act continuously on dendrites and trees, respectively.
By \cref{prop:punta:innominata} or \cite[Theorem 1 (iii)]{biregular}, they are closed groups because the local actions are closed.
The conclusion follows from \cite{Kallman-1986} once we have proved that, for all open set $U$ that is not a singleton, there exist non-trivial elements of $\K(\mathbf{\Gamma})$ or $\U(\Gamma_{s_1},\Gamma_{s_2})$ that are supported on $U$.
For dendrites, open sets always contain a branch, so \cref{prop:KD:generic} does the job.
For trees, since we are assuming that $\infty\in S$, open sets always contain a half-tree, so we conclude by \cref{prop:patchwork:elements}.
\end{proof}

\begin{theorem}
\label{thm:homeo:UFO:identification}
Let $S=\{s_1,\dots,s_k\}$ be a finite subset of $\N_{\geq3}$.
The homeomorphism group of an $S$-UFO is topologically isomorphic to the kaleidoscopic group 
$$\K(\Sym(s_1),\dots,\Sym(s_k),\Aut(\Delta)).$$
\end{theorem}

\begin{proof}
Let $X$ be an $S$-UFO.
Every homeomorphism of $X$ permutes its circles and branch points preserving their betweenness relation, so by \cite[Proposition 2.4]{Kaleidoscopic} $\Homeo(X)$ acts on $D=D_{S\cup\{\infty\}}$ by homeomorphisms.
A homeomorphism $\varphi$ of $X$ restrict to a homeomorphism on each circle of $X$, so $c\circ\tau\circ c|_{\hat{b}^{-1}}\in\Aut(\Delta)$ for all infinite-order branch points $b$ by \cref{rmk:UFO:coloring}.
Since $\kappa\circ c|_{\hat{b}}^{-1}\in\Aut(\Delta)$, we have
\[\kappa\circ\varphi\circ\kappa|_{\hat{b}}^{-1}=\left(c\circ\kappa|_{\hat{b}}^{-1}\right)^{-1}\circ\left(c\circ\varphi\circ c|_{\hat{b}}^{-1}\right)\circ\left(c\circ\kappa|_{\hat{b}}^{-1}\right)\in\Aut(\Delta),\]
so $\Homeo(X)$ acts on $D_{S\cup\{\infty\}}$ via elements of $\K\left(\Sym(s_1),\dots,\Sym(s_k),\Aut(\Delta)\right)$.
This action is faithful because circles and branch points densely populate the dendrite. It is surjective by applying \cref{prop:homeo:dendrite:induces:homeo:UFOs} to the case where $X=Y$. Finally, \cref{prop:unique:polish:topology} shows that this isomorphism is, moreover, a homeomorphism.
\end{proof}

\section{Irreducible and primitive parameters}
\label{sec:irreducible}

Recall that a parameter $c\in\M$ is hyperbolic if $f_c$ has an attracting cycle, i.e., if there are $x_0,x_1,\dots, x_{p-1}\in \C$ such that $f_c(x_i)=x_{i+1}$ mod $p$
and the multiplier $\lambda_c=(f_c^p)'(x_0)$ has modulus less than $1$.
See \cite{Douady-Hubbard-English}, which is an English version of \cite{Douady-Hubbard-I,Douady-Hubbard-II}.

From this section on, we consider hyperbolic quadratic Julia sets. Recall the relevant notions given in \cref{sub:hyperbolic:Julia:sets}.

\subsection{Molecules of the Mandelbrot set and primitivity}

Let us recall that a hyperbolic component is \emph{primitive} if its root belongs to the closure of a unique component. An equivalent characterization is the fact that the root of the Fatou component (i.e., the component of the interior of $K_c$) in $K_c$ that contains $c$ is a periodic point with multiplier $1$.

\begin{remark}
Primitivity and irreducibility are two distinct notions, none implying the other.
For instance, rabbits correspond to parameters that are irreducible but not primitive and, if $c$ is the airplane parameter (i.e., the real solution to $c^3+2c+c+1=0$, circa $-1,7548$), then $c\tune c$ is primitive but not irreducible.
\end{remark}

Two distinct hyperbolic components have at most one point in the intersection of their closure. Let us consider the equivalence relation $C\sim C'$ if there are $C=C_0,\dots,C_n=C'$ hyperbolic components such that $\overline{C_i}\cap\overline{C_j}\neq\emptyset \iff |j-i|=1$.

\begin{definition}
A \emph{molecule} in the Mandelbrot set is the union of the hyperbolic components in one equivalence class.
The \emph{main molecule} is the one containing the main cardioid, i.e., the component with center 0.
\end{definition}

\begin{definition}
Let $C$ and $C_0$ be hyperbolic components of $\M$. The component $C$
is an \emph{immediate satellite component} of $C_0$ if the root of $C$ belongs to $\overline{C_0}$. 

More generally, we say that $C$ is a \emph{satellite component} of $C_0$ if there are hyperbolic components $C_1,\dots, C_n$ such that $C_n=C$ and $C_{i+1}$ is an immediate satellite of $C_i$ for $i=0,\dots, n-1$.
\end{definition}

If $C$ is not primitive then there is a unique $C_0$ such that $C$ is an immediate satellite of $C_0$.
This fact and the characterization of primitivity by the fact that the multiplier of the root of the Fatou component of a center $c$ is $1$ follow from \cite[Theorem C.1, Corollary D.4]{Lei}. So, a hyperbolic component is a \emph{satellite component} if it is not a primitive one.

\begin{remark}\label{rem:primitivity}
If $c$ is the center of a primitive hyperbolic component, then any two distinct Fatou components of $K_c$ have disjoint closures. That is, distinct circles in $J_c$ are disjoint.

Indeed, if we assume that a point $p$ lies in two distinct Fatou components, then some iterate of $f_c$ maps $p$ to the root $r\in J_c$ of the Fatou component that contains $0$ and maps the two distinct Fatou components to distinct Fatou components.
But the first paragraph of the proof of \cite[Lemma 3.1]{Lei} explains how $r$ belongs to the boundary of a unique Fatou component, so we have a contradiction.
\end{remark}

\begin{remark}
Each molecule contains exactly one primitive component $C_0$ and any component in this molecule is a satellite of $C_0$.
This follows from the ``downward linear'' theorem of Lavaurs \cite{lavau1989} (see also \cite[Corollary 20.1]{Douady-Hubbard-English} for a more easily accessible reference for this fact).
\end{remark}

\subsection{Hubbard trees}
\label{sub:Hubbard:trees}

Let $K$ be a filled hyperbolic quadratic Julia set. Its interior is a union of disjoint topological disks (the bounded Fatou components). If one fixes a homeomorphism $\mathbf{D}\to U$ for each component $U$, the image of 0 is called the center \emph{center} of $U$ and an arc in $K$ is called  \emph{legal} if a non-empty intersection with any component is the union of the images of at most 2 rays originated from 0 in $\mathbf{D}$.
See Chapter 2, Section 6 of \cite{Douady-Hubbard-English} under the terms \textit{allowable arcs}.

Let $c\in\CM$. Since $c$ is a center, $0$ is a periodic point with some period $n\in\N$. We denote by $x_0=x_n=0,x_1,\dots,x_{n-1}$ the iterates of $0$ under $f_c$. Let $H_c$ be the union of the legal arcs $[x_i,x_j]$. This is a topological tree, see for example \cite[Proposition 2.7]{Douady-Hubbard-English}. The map $f_c$ lets $H_c$ invariant, let us denote by $F_c$ its restriction to $H_c$. The \emph{Hubbard tree} associated to $f_c$ is the pair $(H_c,F_c)$ with the isotopy class of the embedding $H_c\to \C$. While a Hubbard tree is merely an isotopy class, when we consider $H_c$, we always consider the representative given by the union of legal arcs described above and thus $H_c$ is realized as a closed subset of the filled Julia set $K_c$. 

Let us observe that the isotopy class of such embedding can be simply encoded in the cyclic orders on branches around each branch point. Some other authors use oriented angles at branch points.

\begin{definition}%
[Chapter 4 of \cite{Douady-Hubbard-English}]
\label{def:abstract_Hubbard_tree}
An \emph{abstract Hubbard tree} is a finite topological tree $H$ with a preperiodic sequence of points $x_0,x_1,x_2,\dots,x_n$ and an isotopy class of embeddings $H\to\C$, with the following properties:
\begin{enumerate}
    \item any leaf of $H$ is some $x_i$,
    \item the point $x_0$ has order at most $2$,
    \item there is a continuous map $F\colon H\to H$ such that, for all $i<n$, $F(x_i)=x_{i+1}$ and the restriction of $F$ to each connected component of $H\setminus\{x_0\}$ is injective and preserves the cyclic order around branch points.
\end{enumerate}
An abstract Hubbard tree is said to be \emph{periodic} if $x_0=x_n$.
\end{definition}

The points $x_0, \dots, x_n$ of an abstract Hubbard tree are referred to as \emph{marked points}.
The \emph{vertices} of an abstract Hubbard tree are its branch points and its marked points.
Note that vertices are called \textit{remarkable points} in \cite{Douady-Hubbard-English}.

Some examples of Hubbard trees are depicted in \cref{fig:douady_kokopelli,,fig:3-4_3-5,,fig:tuning:trees:a:k:1,,fig:tuning:trees:a:k:5}.
See also \cite[p.252]{Milnor-1989} for the list of all primitive Hubbard trees where $0$ is periodic with period at most $5$.

For $c\in\CM$, the Hubbard tree $(H_c,F_c)$ is an abstract Hubbard tree. Conversely, Pierre Lavaurs proved the converse in his Ph.D. thesis \cite{lavau1989}. This has been generalized to higher degree polynomials and post-critically finite (but not necessarily periodic) Julia sets in \cite{Poirier-hubbard-trees}.

\begin{theorem}[{\cite[Théorème 8.3.6]{lavau1989}}]\label{thm:lavaurs}
Let $(H,F)$ be a periodic abstract Hubbard tree. Then there exists $c\in\C$ such that $(H,F)=(H_c,F_c)$. 
\end{theorem}

The point $c$ exists and is unique if we limit our choice to periodic parameters $c\in\CM$, by
\cite[Chapter 6]{Douady-Hubbard-English}
This uniqueness means that we can completely recover the dynamics of $f_c$ from the Hubbard tree. The following two lemmas go in the same direction, showing that we can recover the order of branch points in $J_c$ from the order of periodic branch points in $H_c$.

For a point $z\in\C$, let us recall that the \textbf{grand orbit} of $z$ is the union of all the images and preimages of $z$ under iterates of $f_c$.

\begin{lemma}\label{lem:order_branch_points}
Let $p$ be a branch point of $J_c$. Then there exists $k\in\N$ such that $f_c^k(p)$ is a periodic branch point of $H_c$ with the same order in $H_c$ as $p$ in $J_c$.
\end{lemma}

\begin{proof}
This follows from \cite[Section 3]{Lei_PhD_thesis}. Indeed,  let
\[B =\{z\in J_c,\ \exists \theta, \theta' \in \Arg(z),\ \textrm{such that}\ 0<\theta<1/2<\theta'<1 \},\]
where $\Arg(z)$ is the set of external arguments of $z$ (see for
\cite[Chapter 3]{Douady-Hubbard-English}.
By \cite[Remark 3.1]{Lei_PhD_thesis}, any biaccessible point, i.e., any cut point of $J_c$, is eventually mapped to $B$ under iterations of $f_c$. Finally, by \cite[\S(3.6)]{Lei_PhD_thesis}, $B$ is the intersection of the legal arc between the fixed point $\beta$ (the fixed point with external argument 0) and its preimages $-\beta$. This legal arc $[-\beta,\beta]$ contains the  other fixed point $\alpha$ and 0 ($0\in[\alpha,\beta]$ and $\alpha\in[-\beta,0]$). Since $f_c([-\beta,\alpha])=[\alpha,\beta]$ and $[\alpha,0]\subset H_c$, it suffices to prove that any point in $[0,\beta)$ is eventually mapped to a point in $H_c$. Let us order $[0,\beta)$ by $x<y\iff x\in[0,y]$. Let $z$ be the supremum of the grand orbit of $0$ in $[0,\beta]$. This point $z$ is a $f_c$-fixed point and thus $z=\beta$. Since $\beta$ is not a branch point,  for any branch point $p\in J_c$, there is $k'\in \N$ such that $f^{k'}_c(p)$ belongs to some interval $[0,\gamma]$ where $\gamma$ lies in the grand orbit of $0$. So there is $k\geq k'$ such that $f^k_c(p)\in H_c$.

Assume that the order of $f^k_c(p)$ in $H_c$ is smaller than the order of $p$ in $J_c$. Since $f_c^k$ is a local homeomorphism at $p$ (the orbit of $p$ does not contain the critical point), there is a branch at $f^k_c(p)$ in $J_c$ that contains no point of $H_c$. This branch contains disks, which are all eventually mapped to the critical disk. Let $d$ be the  center of such disks with the property that $l$ is the minimal possible such that $f^l_c(d)=0$. In particular, by construction, $f^i_c$ is a homeomorphism on its image on a neighborhood of $f^k_c(p)$ and $[f^k_c(p), d]$ for all $i\leq l$. So the order of $f^{k+l}_c(p)$ in $H_c$ is larger than the one of $f^k_c(p)$. So eventually repeating the argument, we find a branch point in the intersection of the orbit of $p$ and $H_c$ with the same order as $p$. Since there are finitely many branch points in $H_c$, this point is preperiodic and this proves the result.
\end{proof}

\begin{lemma}

Let $c\in\CM$. If $p$ is a periodic branch point of $H_c$, then its orders in $J_c$ and $H_c$ are the same.
\end{lemma}

Let us stress that the statement of this lemma is not true for pre-periodic branch points.

\begin{proof}
Observe that the order of a point not on the critical orbit in $H_c$ is non-decreasing along its orbit. So, for a periodic point, the order in $H_c$ is constant along the orbit. By \cref{lem:order_branch_points}, it coincides with the order in $J_c$.
\end{proof}

Combining the two lemmas, we readily get the following.

\begin{proposition}\label{prop:orders_branch_points}
For $c\in\CM$, the list of orders of branch points in $J_c$ coincides with the list of orders of periodic branch points of $H_c$.
\end{proposition}

\subsection{Irreducibility and Hubbard trees}\label{sec:irreducibility_Hubbard_bonsai}

The following proposition explains how non-trivial tuning (i.e., tuning of two centers none of them being $0$)  can be recovered from the Hubbard tree. It goes backwards from the construction of the Hubbard tree of $c_1\tune c_2$ from the Hubbard trees of $c_1$ and $c_2$ explained in \cref{sub:tuning_Hubbard_trees} and relies on Lavaurs's realization theorem (\cref{thm:lavaurs}).

\begin{proposition}
\label{prop:irreducible:Hubbard:trees}
Let $c\in\CM$ with period $p\geq1$.
Let $n>1$ strictly dividing $p$.
Assume that the convex hull $T$ of $\{x_0,x_n,x_{2n},\dots, x_{p-n}\}$ in $H(f_c)$ is such that its successive images $T,F(T),\dots,F^{n-1}(T)$ are disjoint and that the projection of $H(f_c)\setminus{F^i(T)}$ on $F^i(T)$ is one or two points.
Then there exist $c_1,c_2\in \CM^*$ such that $c=c_1\tune c_2$.
\end{proposition}

\begin{proof}
First note that $T$ is an abstract periodic Hubbard tree, so by \cref{thm:lavaurs} there exists $c_2\in\CM$ such that $T$ is the Hubbard tree of $f_{c_2}$. Since $T$ has more than one vertex, $c_2\neq0$.

Now, in $H(f_c)$ replace each $F^i(T)$ by an edge and a point $\omega_i$ in the middle of the edge if the previous projection has two points and otherwise at the end of the edge that is not attached to the rest of $H(f_c)$. Define $T'$ to be this new tree and $F'$ being a continuous map $T'\to T'$ such that $F'(\omega_i)=\omega_{i+1}$ and being a homeomorphism in restriction to each component of $T\setminus\{\omega_0\}$. The pair $(T',F')$ is an abstract Hubbard tree and thus corresponds to a unique $c_1\in\CM$ by \cref{thm:lavaurs}.
Since $T$ has at least one distinct image, $c_1\neq0$.

We observe that $H(f_c)$ is isomorphic (as an abstract Hubbard tree) to the Hubbard tree of $f_{c_1\tune c_2}$ and by injectivity of the map $c\mapsto H(f_c)$ on $\CM$, we conclude that $c=c_1\tune c_2$.
\end{proof}

\begin{definition}
Let $c\in\CM$ and let $O$ be the grand orbit of the fixed point $\alpha$. The \emph{Hubbard bonsai} $B_c$ is the convex hull of the marked points in the Hubbard tree $H_c$ that are contained in the connected component of $x_0$ in $H_c\setminus O$.
\end{definition}

We refer to the images of the Hubbard bonsai $B_c$ under the iterates of $f_c$ as the \emph{copies} of the Hubbard bonsai. Let $n$ be the number of such copies.

\begin{lemma}\label{lem:Hubbard_bonsais_are_Hubbard_trees}
Two copies of the Hubbard bonsai are either equal or disjoint and each of them is a Hubbard tree for $f_c^n$. Moreover, the number $n$ divides the period $p$ and the Hubbard bonsai is the convex hull of $\{x_0, x_n,\dots, x_{p-n}\}$.
\end{lemma}

\begin{proof}
Let us write $B_i=f_c^i(B_c)$ for $i\in\N$. Let $k=\min\{i\in\N, B_i\cap B_c\neq\emptyset\}$. Since $f_c$ preserves connectedness and the grand orbit $O_\alpha$ of $\alpha$ is backward invariant, if $x$ and $y$ lie in the same connected component of $H_c\setminus O_\alpha$ then the same is true for their images $f_c(x)$ and $f_c(y)$. So $B_k\subseteq B_c$ and, for all $i\in \N$, we have $B_{k+i}\subseteq B_i$. Since $f_c$ is a bijection when restricted to marked points, none of these inclusions can be strict. So $B_k=B_c$ and $f_c^n$ maps $B_i$ surjectively to itself. In particular, $k$ is exactly the number $n$ of copies of the Hubbard bonsai. Since $f_c^p(B_c)=B_c$, we deduce that $n|p$. In particular, $x_0,x_n, x_{2n},\dots, x_{p-n}\in B_c$ and the images of these points under $f_c^i$ lie in $B_i$ for $i<n$. We deduce that $B_c$ is exactly the legal convex hull of $\{x_0,x_n, x_{2n},\dots, x_{p-n}\}.$

To conclude that $B_c$ is a Hubbard tree, it suffices to observe that $(B_c, f_c^n)$ satisfies all the condition of an abstract Hubbard tree and thus is a Hubbard tree itself by \cref{thm:lavaurs}.
\end{proof}

\begin{proposition}\label{prop:irreducibility_Hubbard_bonsai}
The parameter $c\in\CM$ is irreducible if and only if the Hubbard bonsai $B_c$ is a point.
\end{proposition}

\begin{proof}
Assume that $c=c_1\tune c_2$ where $c_1,c_2\in \CM^*$. Then, by the construction of the Hubbard tree of $c_1\tune c_2$ detailed in \cref{sub:tuning_Hubbard_trees} and since $c_1\neq 0$, there is no attracting fixed point in $K_{c_1}$ and thus the fixed point $\alpha(c_1)$ (the $f_{c_1}$-fixed point that is not the one with external argument $0$) and all its grand orbit do not lie in Fatou components. Moreover if $\alpha(c_1)$ lied on a circle and  were not a branch point, there would be an invariant circle and thus an invariant Fatou component, i.e., an attracting fixed point. This is not the case as noted above and thus $\alpha(c_1)$ and all its grand orbit lie in $\NRC(J_{c_1})$, the collection of points that do not belong to a circle or are cut points.  By, \cref{cor:equivariant_embedding_Julia_set}, the image of this grand orbit embeds $(f_{c_1},f_c)$-equivariantly in $J_c$. In particular, $\alpha(c_1)$ is mapped to $\alpha(c)$.

In particular, each copy of $H_{c_2}$ in $H_{c_1\tune c_2}$ does not meet the grand orbit of $\alpha(c)$ and thus the copy of $H_{c_2}$ that contains $0$ embeds in $B_c$. Since $c_2\neq 0$, $H_{c_2}$ is not reduced to a point, so neither is $B_c$.

For the other direction, choose $c\in \CM$ and assume that $B_c$ is not reduced to a point. By \cref{lem:Hubbard_bonsais_are_Hubbard_trees}, all the copies of the Hubbard bonsai are disjoint and $(B_c,f^n_c)$ is a periodic Hubbard tree. So it is the Hubbard tree of some $c_2\in\CM$ and $c_2\neq0$ since $B_C\neq\{0\}$.

Let $B_0,\dots, B_{n-1}$ be the copies of the Hubbard bonsai in $H_c$. For $i=0,\dots, n-1$, let us call $\order(B_i)$, the order of $B_i$, the number of iterate preimages of $\alpha=\alpha(c)$ in the boundary of the connected component of the complement of the grand orbit of $\alpha$ that contains $B_i$. If $B_i$ does not contain $x_0$, neither does the corresponding connected component of the complement of the grand orbit of $\alpha$ that contains $B_i$ and thus $f_c$ induces a tree embedding in restriction to the closure of this connected component. In particular, for all $i=1,\dots, {n-1}$ we have $\order(B_i)\leq\order (B_{i+1})$. Moreover, since any point in $\C$ has at most $2$ preimages under $f_c$, $\order(B_0)\leq2\order(B_1)$. We claim that some $B_i$ has order 1, which implies that $\order(B_1)=1$ and $\order(B_i)\leq2$ for all $i>1$. To get a contradiction, assume that all $B_i$ have order at least $2$. Fix some $B_i$. There is an iterate preimage $\alpha_1$ in the boundary of the component that contains it. Since all leaves of $H_c$ are marked points, $\alpha_1$ is not a leaf and there is another marked point and thus a copy of the Hubbard bonsai $B_{i_1}$ in some other branch around $\alpha_1$. By assumption, there is $\alpha_2$ iterate preimage of $\alpha$ such that $B_{i_1}$ lies between $\alpha_1$ and $\alpha_2$. Repeating the argument, we construct sequences $B_{i_k}$, $\alpha_k$ (for $k\in\N$) such that $\alpha_k$ separates $B_{i_k}$ from $B_{i_{k+1}}$ and $B_{i_k}$ is between $\alpha_k$ and $\alpha_{k+1}$. This is a contradiction with the fact that there are only finitely many copies of the Hubbard bonsai.

This proves that the projections of $H_c\setminus B_i$ on each copy $B_i$ of the Hubbard bonsai consists of at most two points. By \cref{lem:Hubbard_bonsais_are_Hubbard_trees}, we know that $B_c$ is the legal convex hull of $\{x_0,x_n,\dots,x_{p-n}\}$ and all conditions of \cref{prop:irreducible:Hubbard:trees} which proves that $c$ is not irreducible.
\end{proof}

\begin{remark}
Let us emphasize that the Hubbard tree reflects the irreducible decomposition of the parameter. Indeed, if $c=c_1\tune\dots\tune c_k$ is the irreducible decomposition of $c\in\CM^*$ then it follows from the proof of \cref{prop:irreducibility_Hubbard_bonsai} that $B_c$ is the Hubbard tree of $c_2\tune\dots\tune c_k$. Repeating the construction, we can recover $H_{c_3\tune\dots\tune c_k}$, $H_{c_4\tune\dots\tune c_k}$, $\ldots$ up to $H_{c_k}$. Now, in $H_{c_{k-1}\tune c_k}$, squishing each copy of $H_{c_k}$ (i.e., the Hubbard bonsai of  $c_{k-1}\tune c_k$) to a new marked point, we recover $H_{c_{k-1}}$. Thus, by induction, we can recover all Hubbard trees $H_{c_i}$ thanks to this iterated bonsai construction.
\end{remark}

\subsection{Primitivity and Hubbard trees}\label{sec:primitivity_Hubbard_bonsai}

Consider an abstract Hubbard tree $(H,F)$ whose marked points are $x_0, x_1=F(x_0),\dots,x_i=F^i(x_0),\dots,x_n=F^n(x_0)$.
Assume that $n=mk$.
If $m\geq3$, an \emph{$m$-star} is $(S,F^k)$ where $S$ is the convex hull by marked points $\{x_0,x_k,x_{2k},\dots,x_{(m-1)k},x_{mk}=x_0\}$ such that there exists a branch point $p$ of order $m$ that is not a marked point so that $x_{ik}$ is adjacent to $p$ for all $i=0,\dots,m-1$.
If $m=2$, a \emph{$2$-star} consists solely of an arc of $H$ joining $x_0$ and $x_k$ that does not contain vertices of $H$.

\begin{lemma}\label{lem:rabbits_and_stars}
For all $c\in\CM$, the Julia set $J_c$ is an $m$-rabbit if and only if $(H_c,f_c)$ is itself an $m$-star if and only if $c$ the center of a satellite of the main cardioid.
\end{lemma}

\begin{proof}
Assume that $c\in \CM$ and $J_c$ is an $m$-rabbit for $m\geq2$. Let $C_0$ and $C_c$ be the circles that are the boundaries of the Fatou components containing $0$ and $c$, respectively. There is a finite chain of circles $C_0,C_1,\dots,C_k$ such that $C_i\cap C_j\neq\emptyset\iff |i-j|\leq1$, $C_i\cap C_{i+1}$ is a singleton and $C_k=C_c$.
Since the fixed point $\alpha$ lies in the legal arc between $0$ and $c$ and is not in a Fatou component, it must be a point in some intersection $C_i\cap C_{i+1}$. The images of $C_i$ must contain the fixed point $\alpha$ and, since some $f_c^n$ maps $C_i$ to $C_0$, we have that $i=0$, i.e., $\alpha$ is the point of intersection of $C_0$ and $C_1$. The orbit of $0$ under $f_c$ is then exactly the set of centers of circles containing $\alpha$ and it follows that $H_c$ is an $m$-star.

Since all possible $m$-stars are realized by centers of satellites of the main cardioid (corresponding to rotation numbers $p/m$ where $p$ and  $m$ are coprime and Julia sets of these centers are $m$-rabbits), the result follows from injectivity of the map $c\in\CM\mapsto (H_c,f_c)$. 
\end{proof}

\begin{lemma}\label{lem:disjoint_stars}
If $H_c$ contains a star $S$, then all the iterated images of $S$ under $f_c$ are either equal or have at most one common point.
\end{lemma}

\begin{proof}
Let $S$ be a star of $H_c$. Since $0$ cannot lie in the interior of any $f^n_c(S)$, the map $f_c$ induces a tree embedding on $f_c^n(S)$. Assume that $f_c^n(S),f_c^m(S)$ have a common point that is not a leaf. The condition on the order of interior points and the fact that the interior of a star does not contain a marked point imply that we must have $f_c^n(S)=f_c^m(S)$
\end{proof}

\begin{lemma}\label{lem:no_alpha_in_stars}
If $H_c$ has a star $S$ that contains a point of the grand orbit of $\alpha$, then $H_c=S$.
\end{lemma}

\begin{proof}
By hypothesis, there is $n\in\N$ such that $f_c^n(S)$ contains $\alpha$. Together with \cref{lem:disjoint_stars}, this implies that $f_c^n(S)$ is $f_c$-invariant, which implies that actually $S$ itself is invariant and thus $H_c=S$.
\end{proof}

\begin{proposition}\label{prop:no-star-condition}
A parameter $c$ is primitive if and only if $(H_c,F_c)$ has no stars.
\end{proposition}

\begin{proof}
It is explained in \cite[\S18.2]{Douady-Hubbard-English} how the Hubbard tree of a satellite component is built (see also \cref{sub:tuning_Hubbard_trees} for the construction in general).
That construction shows that $H_c$ contains a star as soon as $c$ is not primitive.

On the other hand, Assume that  $H_c$ contains a star $S$ and is not itself a star. By \cref{lem:no_alpha_in_stars}, the star $S$ does not contain any point in the grand orbit of $\alpha$ and thus the Hubbard bonsai is not reduced to a point, which by \cref{prop:irreducibility_Hubbard_bonsai} implies that $c$ has some non-trivial decomposition $c=c_1\tune c'_1$ and that $S$ lies in the Hubbard tree $H_{c'_1}$. Then we can repeat the argument for $c'_1$ and so on, finding $c_2,c_3,\dots$ and $c'_2,c'_3\dots$ such that $c'_{i-1}=c_i\tune c'_i$ and such that each $H_{c'_i}$ includes the star $S$. But, since this process must eventually terminate (for example because each $H_{c'_i}$ is a non-trivial proper subtree of $H_{c_{i-1}}$), there exists $k$ such that $H_{c'_k}=S$. By \cref{lem:rabbits_and_stars}, this implies that $c'_k$ is the center of a satellite component. Since tuning centers of satellite components results in the center of a satellite component, $c=(c_1\tune\dots\tune c_k)\tune c'_k$ is not primitive.
\end{proof}

\subsection{Irreducible and primitive Julia sets are UFOs}

Our goal here is to prove the following result.

\begin{theorem}\label{thm:primitive_irreducible_implies_UFO}
If $c\in\CM$ is primitive and irreducible, 
then $J_c$ is a UFO.
\end{theorem}

\begin{lemma}\label{lem:fatou_components_arcwise_dense}
Let $K$ be a hyperbolic quadratic filled Julia set. Then the union of the closures of all Fatou components of $K$ is arcwise dense (i.e., every non-trivial arc meets the closure of a Fatou component).
\end{lemma}

\begin{proof}
Let $\theta_-,\theta_+$ be the two external rays landing at the root $r$ of the Fatou component $U$ containing the critical value. The union $L$ of these two rays with $\{r\}$ splits $K$ in two connected components and any arc from one to the other goes through $r$ and thus meets $\overline{U}$. Assume that two points $x,y$ are not separated by an element in the grand orbit of $L$. This implies that $x,y$ lie in the same impression of the puzzle built from $L$ (see \cref{sec:abstract_topological_model}), which is a disk since the two rays land at a point on a disk. If $x,y$ are separated by an element in the grand orbit of $L$, then they are separated by a point in the grand orbit of $r$ and the result follows.
\end{proof}

\begin{corollary}\label{cor:centers_between_centers}
Suppose that $c\in\CM$ is primitive.
Then, for all two distinct centers $c_1, c_2$ of components of $J_c$, there exists $c_3$ a center in $(c_1, c_2)$.
\end{corollary}

\begin{proof}
Let $[c_1, c_2]$ be the legal arc between these centers. 
Let $D_1$ and $D_2$ be the closed disks containing $c_1$ and $c_2$, respectively. Then
\[(D_1 \cup D_2) \cap [c_1, c_2] \neq [c_1, c_2],\]
otherwise $D_1$ and $D_2$ would have non-empty intersection 
($D_i \cap [c_1, c_2]$ are closed intervals containing $c_i$), contradicting \cref{rem:primitivity}.
Since Fatou components are arcwise dense by \cref{lem:fatou_components_arcwise_dense}, $\exists\, x \in\, (c_1, c_2)$ 
contained in the interior of a Fatou component, and thus $(c_1, c_2)$ 
contains a center.
\end{proof}

\begin{proof}[Proof of \cref{thm:primitive_irreducible_implies_UFO}]
Assume that $c\in\CM$ is primitive and irreducible and let us prove the four conditions of \cref{def:UFO}.
We first prove that $J_c$ has a continuous surjective map to a Wa\.zewski dendrite $D_{S\cup\{\infty\}}$, where $S$ is the set of orders of branch points in the Hubbard tree $H_c$.

On $J_c$, consider the relation given by 
\[
    x \sim y \iff \{x = y \text{ or } x \neq y \text{ are in the closure of a common Fatou component}\}.
\]
This relation is transitive thanks to \cref{rem:primitivity}, so it is an equivalence relation and condition a of \cref{def:UFO} is satisfied.

By primitivity and \cref{rem:primitivity}, two distinct points are equivalent if and only if they lie on the same boundary of a Fatou component, i.e., they are not separated by a non-circular point. We claim that the equivalence relation is closed. Let $x_n\to x$ and $y_n\to y$ such that $x_n\sim y_n$ for all $n\in\N$. If $x$ and $y$ are separated by a non-circular point $z$ then, since connected components of the complement of $z$ are open, $x_n$, $y_n$ are not equivalent which gives a contradiction. Therefore $\sim$ is a closed (as subset of $J_c^2$) equivalence relation and so the quotient $J_c/\sim$ is a separable compact Hausdorff space with the quotient topology.
Since $J_c$ is connected and locally connected, so is the quotient space. The fact that $J_c/\sim$ is uniquely arcwise connected follows from the uniqueness of legal arcs in $K_c$
\cite[Chapter 2,Proposition 2.6]{Douady-Hubbard-English}
and thus $J_c/\sim$ is a dendrite that we denote $D_c$.

In this dendrite, the image of each circle of $J_c$ (boundary of a Fatou component) is a point of infinite order, since all points with dyadic internal argument (see \cref{sub:tuning_Hubbard_trees}) in this circle are cut points. By \cref{cor:centers_between_centers}, we know that this collection of points is arcwise dense.

To prove that, for any $s\in S$, the collection of points with order $s$ is arcwise dense, it suffices to prove that between any two points of infinite order (images of circles as described above) there is a point of order $s$.

Observe that the points of infinite order in $D_c$ are in bijection with the circles in $J_c$ which are in bijection with the Fatou components and thus with their centers. Moreover, for any non-circular point $x\in J_c$, its image in $D_c$ has the same order. So it suffices to prove that the legal arc between any two centers contains a point of order $s$, for any $s\in S$.

Now, any pair of centers is mapped by some iterate of $f_c$ to a pair of marked points in the Hubbard tree and $f_c$ preserves orders of points in $J_c$ (actually in $K_c$ as well since $f_c$ is a local homeomorphism at any non-critical point of $K_c$). Then, up to passing to $[c_1', c_2'] \subseteq [c_1, c_2]$ with $c_1' \neq c_2'$ centers,
  \[
    \exists\, n \in \N \text{ s.t. } 
    [f_c^{\,n}(c_1'), f_c^{\,n}(c_2')] = [x_i, x_j] \subseteq H_c.
  \]
where $x_i,x_j$ are some marked points in $H_c$. So, it suffices to prove that between any two marked points of $H_c$, there is a point of order $s$.

Since $c$ is irreducible, the Hubbard bonsai is a point by \cref{prop:irreducibility_Hubbard_bonsai}, which means that any two distinct marked points $x_i$ and $x_j$ are separated by an iterated preimage of $\alpha$.  In particular, some iterate under $f_c$ of $[x_i,x_j]$ contains an arc of the form $[x_k,\alpha]$ whose images under iterates of $f_c$ cover all of $H_c$ ($H_c=\cup_{l=0}^{n-1}[\alpha,x_l]$). In conclusion, for any $s\in S$, the legal arc $[x_k,\alpha]$ contains a point of order $s$ (in $J_c$) by \cref{prop:orders_branch_points} and thus the same is true for $[x_i,x_j]$ and ultimately for any arc in $D_c$ as well. This proves that $D_c$ is the Wa\.zweski dendrite $D_{S\cup\{\infty\}}$, which shows that condition b of \cref{def:UFO} is satisfied.
Since circles in $J_c$ are in bijection with points of infinite order in $D_C$, condition c is satisfied too.

Finally, recall that the root of a component is the point with internal argument $0$.
Then Condition d follows from the fact that, for any $c\in\CM$, any cut point on a circle in $J_c$ is eventually mapped to the root $p$ of the component that contains $c$, but the root of this component has order $2$ because only $2$ external rays land at $p$ (see \cite[bottom of p.293]{Milnor-periodic}).
\end{proof}

\begin{corollary}
\label{cor:irreducibles:are:rabbits:or:UFOs}
If $c\in\CM^*$ is irreducible, then $J_c$ is either a rabbit or a UFO.
\end{corollary}

\begin{proof}
Assume that $c$ is irreducible.
If $c$ is primitive, then $J_c$ is a UFO by \cref{thm:primitive_irreducible_implies_UFO}. If instead $c$ is the center of a satellite component $C$, it is an immediate satellite of some component $C_0$ and thus by the tuning theorem (\cref{app:douady_tuning_theorem}), if $c_0$ is the center of $C_0$ then $c=c_0\tune c_1$ where $J_{c_1}$ is a rabbit. In particular, irreducibility implies $c_0=0$ and thus $J_c=J_{c_1}$ is a rabbit.
\end{proof}

\section{Existence of UFOs}

To prove the existence of UFOs (\cref{thm:UFOs:exist}), we will build Hubbard trees with the right kneading sequences.
This Hubbard tree construction  will rely on the work of Bruin and Schleicher about kneading sequences \cite{admissibility}, in particular the identification of which kneading sequences come from Hubbard trees. Let us remark that Bruin and Schleicher use the term ``Hubbard tree'' for a more general notion that requires no cyclic ordering at branch points.

\subsection{Kneading sequences}

\begin{definition}
Let $c\in\CM$ with Hubbard tree $(H_c,f_c)$. We denote by $T_1$ the connected component of $H_c\setminus\{0\}$ that contains the marked point $x_1=c$. Let $T_0$ be the other one (if it exists).
The \emph{kneading sequence of $c$} is $\nu(c)=(\nu_k)_{k\in\N^*}$ where $\nu_k\in\{0,1,\ast\}$ is given by $\nu_k=i$ where $f_c^k(0)\in T_i$ and $\nu_k=\ast$ if $f_c^k(0)=0$.
\end{definition}

\begin{example}\label{ex:kneading:sequences}
Let us give a few examples of kneading sequences. We refer to \cref{sub:tuning_Hubbard_trees} for the corresponding Hubbard trees.
\begin{itemize}
    \item For an $n$-rabbit: $\overline{\underbrace{1\dots 1}_{n-1}\ast}$ (independently of the rotation number at $\alpha$).
    \item For the Airplane: $\overline{10*}$
    \item For the Kokopelli Julia set: $\overline{110*}$
\end{itemize}
\end{example}

A sequence $\nu=(\nu_k)_{k\in\N^*}$ with values in $\{0,1,\ast\}$ is called a \emph{periodic kneading sequence} if it is of the form $\overline{1\nu_2\dots \nu_{n-1}\ast}$ with $\nu_2,\dots,\nu_{n-1}\in\{0,1\}$.
(The overbar meaning that this finite sequence is repeated periodically.)

\begin{remark}\label{rmk:kneading:sequences:start:with:1}
The kneading sequence associated to a parameter $c\in\CM$ is a periodic kneading sequence with period equal to the period of $0$ under $f_c$.
\end{remark}

Among periodic kneading sequences, Bruin and Schleicher  identified which ones are associated to some parameter $c\in\CM$. Those are exactly the admissible ones by \cite[Proposition 3.10]{admissibility} and \cref{thm:lavaurs}. Let us recall the material needed to state the admissibility condition.

Let $\nu\in\{0,1,\ast\}^{\N^*}$ be a sequence. For $n\geq 1$, define
$$\rho_\nu(n)=\inf\{k>n,\ \nu_k\neq\nu_{k-n}\}.$$
It is possible that $\rho_\nu(n)=\infty$ if there is no $k>n$ such that $\nu_k\neq\nu_{k-n}$. If $\nu$ is understood, we simply write $\rho$. The $\rho$-orbit of $n\geq1$ is the sequence
$$\orb_\rho(n)=\left(n,\rho(n),\rho^2(n),\dots\right).$$
The \emph{internal address} of $\nu$ is $\orb_\rho(1)$.

\begin{example}\label{ex:rabbit_kneading_seq}
The Julia sets whose kneading sequences are described in \cref{ex:kneading:sequences} have the following internal addresses.
\begin{itemize}
    \item For an $n$-rabbit: $(1,n,\infty,\infty,\dots)$.
    \item For the Airplane: $(1,2,3,\infty,\infty,\dots)$.
    \item For the Kokopelli Julia set: $(1,3,4,\infty,\infty,\dots)$.
\end{itemize}
\end{example}

The following is an equivalent rephrasing of \cite[Definition 4.1]{admissibility} incorporating \cite[Lemma 4.4]{admissibility}.
 
\begin{definition}[Admissibility condition]\label{def:admissibility}
An $n$-periodic kneading sequence $\nu$ \emph{satisfies the admissibility condition} for $d<n$, if at least one of the following conditions holds:
\begin{enumerate}
    \item\label{def:admissibility:1} the internal address of $\nu$ contains $d$;
    \item\label{def:admissibility:2} there is $k < d$ dividing $n$ such that $\rho(k)>d$;
    \item\label{def:admissibility:3} $\rho(d)<\infty$ and, for all $r\in\{1,\dots,d\}$ congruent to $\rho(d)$ modulo $d$, $\orb(r)$ does not contain $d$.
\end{enumerate}
An $n$-periodic kneading sequence is \emph{admissible} if it satisfies the admissibility condition for all $d<n$.
\end{definition}

Let $\sigma$ be the non-trivial permutation of $\{0,1\}$.
We write $i^{k\sigma}$ to denote the image of $i$ under $\sigma^k$ in order to avoid double exponents.
For $k=1$ we simply write $i^\sigma$.

The following proposition shows how tuning modifies kneading sequences when the left parameter corresponds to a rabbit.

\begin{proposition}\label{prop:tuning:kneading:sequence}
Let $c_1\in\CM$ such that $J_{c_1}$ is an $n$-rabbit and $c_2\in\CM$ with kneading sequence $\overline{t_1\dots t_{m-1}\ast}$.
Then the kneading sequence of $c_1\tune c_2$ is 
\[\overline{\underbrace{1\dots 1}_{n-1}t_1^\sigma\, \underbrace{1\dots 1}_{n-1}t_2^\sigma\, \dots\underbrace{1\dots 1}_{n-1}t_{m-1}^\sigma\, \underbrace{1\dots 1}_{n-1}\ast}.\]
\end{proposition}

\begin{proof}
The effect of tuning on Hubbard trees is explained in \cref{sub:tuning_Hubbard_trees}. We use the notations of that section: the marked points are $x_{i,j}$ with $i\in \Z/n\Z$ and $j\in\Z/m\Z$  and $x_{i,j}$ lies in the copy of $J_{c_2}$ corresponding to the Fatou component of $K_{c_1}$ containing $f^{i}_{c_1}(0)$.

By \cref{lem:rabbits_and_stars}, the Hubbard tree of $c_1$ is a star, so for all $i\neq 0$ we have that $x_{i,j}$ lies in the component of the complement of $0$ that contains $\alpha(c_1\tune c_2)$. This implies that, if $\nu$ is the kneading sequence associated to $c_1\tune c_2$, then $\nu_i=1$ if $n\nmid i$. If $n\mid i$ then $x_{i,j}$ lies in the copy of $J_{c_2}$ corresponding to the Fatou component containing $0$ in $K_{c_1}$. The copy of the extended Hubbard tree $\overline{H_{c_2}}$ (see \cref{sub:tuning_Hubbard_trees}) corresponding to this Fatou component is attached so that $\beta(c_2)$ is glued at $\alpha_0(c_1)$ which is just $\alpha(c_1)$ for $J_{c_1}$. So, if $x_{0,j}$ corresponds to the marked point $y_j$ in $H_{c_2}$, then $x_{0,j}$ lies in the component of the complement of $0$ containing $\alpha(c_1\tune c_2)$ if and only if $y_j$ lies in the component of the complement of $0$ containing $\beta(c_2)$, i.e., $y_j$ does not lie in the component of the complement of $0$ containing $\alpha(c_2)$ (because $0$ lies in the legal arc $[\alpha(c_2),\beta(c_2)]$). Therefore $\nu_{ni}=t^\sigma_i$ for all $i=1,\dots,m-1$ and $\nu_{nm}=\ast$.
\end{proof}

\subsection{Proof of the existence}

The goal of this section is to prove the following existence result.

\begin{theorem}
\label{thm:UFOs:exist}
For any finite $S\subset \N_{\geq3}$, there is $c\in\CM$ such that $J_c$ is a UFO with order set $S$.
\end{theorem}

We will prove it by building a Hubbard tree whose Julia set is an $S$-UFO.
Note that it will not be the unique such Hubbard tree:
for example, the Hubbard tree that we will build depends on an ordering given to the set $S$.

\begin{setup}
From here on, let $S$ be a finite subset of $\N_{\geq3}$.
We enumerate its elements as $S=\{s_1,\dots,s_k\}$ so that $s_i<s_{i+1}$ and we let $n=\prod_{i=1}^ks_i$.
For all $i\geq2$, let us fix $c_i\in\CM$ such that $J_{c_i}$ is an $s_i$-rabbit.
We set $c=c_1\tune c_2\tune\dots\tune c_k$.
Let $\nu=\nu(c)=\overline{u_1\dots u_{n-1}\ast}$ be the kneading sequence of $c$ and define $\mu=\mu(c)=\overline{u_1\dots u_{n-1}0\ast}$, sequences of periods $n$ and $n+1$, respectively.
We denote by $u$ the common prefix $u_1\dots u_{n-1}$
\end{setup}

We will show that $\mu$ is an admissible kneading sequence and that its Julia set is a UFO with order set $S$ (\cref{thm:kneading_sequence_UFO}).

\begin{figure}
\centering
\begin{tikzpicture}
    \node[branch](b)at(0,0){};
    \node[marked](0)at(270:1){};
    \node[marked](10)at(30:1){};
    \node[marked](11)at(150:1){};
    \begin{scope}[shift=(270:2),rotate=270]
    \node[branch](bb)at(0,0){};
    \node[marked](9)at(-90:.5){};
    \node[marked](6)at(0:.5){};
    \node[marked](3)at(90:.5){};
    \end{scope}
    \begin{scope}[shift=(30:2),rotate=30]
    \node[branch](br)at(0,0){};
    \node[marked](7)at(-90:.5){};
    \node[marked](4)at(0:.5){};
    \node[marked](1)at(90:.5){};
    \end{scope}
    \begin{scope}[shift=(150:2),rotate=150]
    \node[branch](bl)at(0,0){};
    \node[marked](8)at(-90:.5){};
    \node[marked](5)at(0:.5){};
    \node[marked](2)at(90:.5){};
    \end{scope}
    \draw(b)to(0)to(bb);
    \draw(b)to(10)to(br);
    \draw(b)to(11)to(bl);
    \draw(bb)to(9);
    \draw(bb)to(6);
    \draw(bb)to(3);
    \draw(br)to(7);
    \draw(br)to(4);
    \draw(br)to(1);
    \draw(bl)to(8);
    \draw(bl)to(5);
    \draw(bl)to(2);
    \node[right]at(0){$x_0$};
    \node[above]at(1){$x_1$};
    \node[left]at(2){$x_2$};
    \node[above]at(3){$x_3$};
    \node[right]at(4){$x_4$};
    \node[left]at(5){$x_5$};
    \node[right]at(6){$x_6$};
    \node[right]at(7){$x_7$};
    \node[above]at(8){$x_8$};
    \node[above]at(9){$x_9$};
    \node[above]at(10){$x_{10}$};
    \node[above]at(11){$x_{11}$};
    \begin{scope}[xshift=6.5cm]
    \node[branch](b)at(0,0){};
    \node[marked](0)at(270:1){};
    \begin{scope}[shift=(270:2),rotate=270]
    \node[branch](bb)at(0,0){};
    \node[marked](12)at(-108:.5){};
    \node[marked](9)at(-36:.5){};
    \node[marked](6)at(36:.5){};
    \node[marked](3)at(108:.5){};
    \end{scope}
    \begin{scope}[shift=(30:2),rotate=30]
    \node[branch](br)at(0,0){};
    \node[marked](10)at(-108:.5){};
    \node[marked](7)at(-36:.5){};
    \node[marked](4)at(36:.5){};
    \node[marked](1)at(108:.5){};
    \end{scope}
    \begin{scope}[shift=(150:2),rotate=150]
    \node[branch](bl)at(0,0){};
    \node[marked](11)at(-108:.5){};
    \node[marked](8)at(-36:.5){};
    \node[marked](5)at(36:.5){};
    \node[marked](2)at(108:.5){};
    \end{scope}
    \draw(b)to(0)to(bb);
    \draw(b)to(br);
    \draw(b)to(bl);
    \draw(bb)to(12);
    \draw(bb)to(9);
    \draw(bb)to(6);
    \draw(bb)to(3);
    \draw(br)to(10);
    \draw(br)to(7);
    \draw(br)to(4);
    \draw(br)to(1);
    \draw(bl)to(11);
    \draw(bl)to(8);
    \draw(bl)to(5);
    \draw(bl)to(2);
    \node[right]at(0){$x_0$};
    \node[above]at(1){$x_1$};
    \node[left]at(2){$x_2$};
    \node[above]at(3){$x_3$};
    \node[right]at(4){$x_4$};
    \node[left]at(5){$x_5$};
    \node[right]at(6){$x_6$};
    \node[right]at(7){$x_7$};
    \node[above]at(8){$x_8$};
    \node[left]at(9){$x_9$};
    \node[below]at(10){$x_{10}$};
    \node[right]at(11){$x_{11}$};
    \node[above]at(12){$x_{12}$};
    \end{scope}
\end{tikzpicture}
\caption{Hubbard trees giving kneading sequences $\overline{110\, 110\, 110\, 11\ast}$ and $\overline{110\, 110\, 110\, 110\ast}$. The left tree corresponds to a 3-rabbit tuned by a 4-rabbit. The right one corresponds to a $\{3,5\}$-UFO. Observe that the list of orders of branch points is $\{3,4\}$ on the left and $\{3,5\}$ on the right.}
\label{fig:3-4_3-5}
\end{figure}
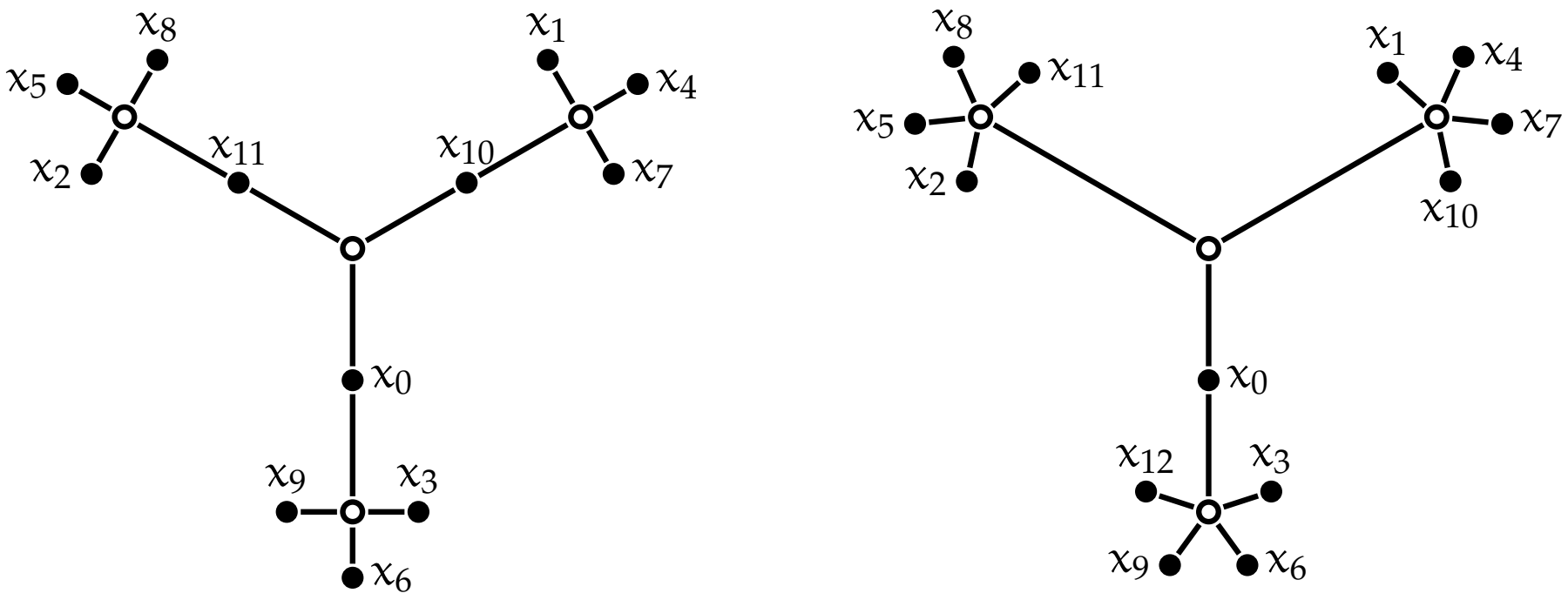

\begin{example}
In \cref{fig:douady_kokopelli,,fig:3-4_3-5}, we give the two simplest examples of the Hubbard trees corresponding to the construction that we exhibit in this subsection. The first example is the case $S=\{3\}$ and the second is $S=\{3,4\}$.
\end{example}

\begin{figure}
\centering
\begin{tikzpicture}
    \node[branch](b)at(0,0){};
    \node[marked](0)at(270:1){};
    \node[marked](1)at(30:1){};
    \node[marked](2)at(150:1){};
    \draw(b)to(0);
    \draw(b)to(1);
    \draw(b)to(2);
    \node[right]at(0){$x_0$};
    \node[above]at(1){$x_1$};
    \node[above]at(2){$x_2$};
    \begin{scope}[xshift=4cm]
    \node[branch](b)at(0,0){};
    \node[marked](0)at(270:1){};
    \node[marked](1)at(30:1){};
    \node[marked](2)at(150:1){};
    \node[marked](3)at(270:2){};
    \draw(b)to(0)to(3);
    \draw(b)to(1);
    \draw(b)to(2);
    \node[right]at(0){$x_0$};
    \node[above]at(1){$x_1$};
    \node[above]at(2){$x_2$};
    \node[right]at(3){$x_3$};
    \end{scope}
\end{tikzpicture}
\caption{The Hubbard trees corresponding to the kneading sequences $\overline{11\ast}$ and $\overline{110\ast}$. The corresponding Julia sets are the Douady rabbit and the Kokopelli Julia set. The order of the branch point is $3$ in both cases.}
\label{fig:douady_kokopelli}
\end{figure}
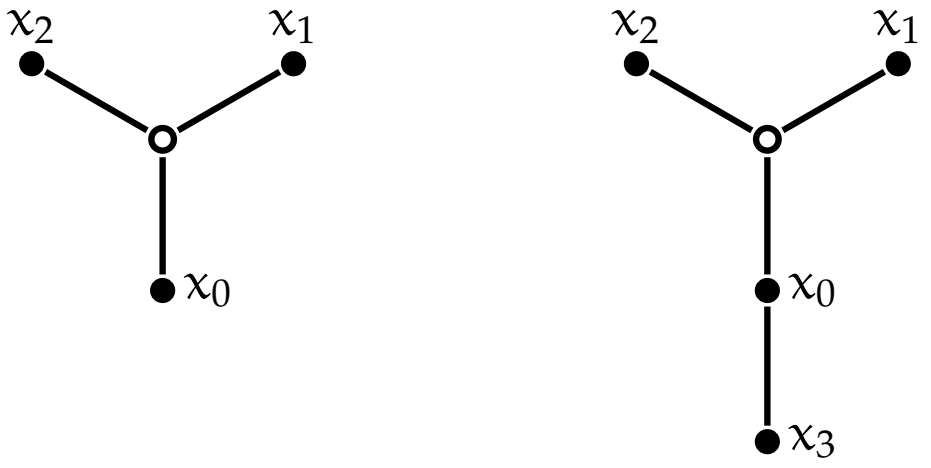

\begin{lemma}\label{lem:2:lines:proof}
The kneading sequence $\nu=\nu(c)$ is given by $\nu_i=1^{l\sigma}$ where $s_1\dots s_l\mid i$ and $s_1\dots s_{l+1}\nmid i$ (and $l=0$ if $s_1\nmid i$) for $i<n$.
\end{lemma}

\begin{proof}
By \cref{prop:tuning:kneading:sequence}, if $s_1\nmid i$ then $\nu_i=1$ and if $i=s_1\dots s_ld$ with $s_{i+1}\nmid d$ and $t=\nu(s_2\tune\dots\tune s_k)$ then $\nu_i=t^\sigma_{s_2\dots s_ld}$. Inductively, it follows that $t_{s_2\dots s_ld}=1^{(l-1)\sigma}$ and $\nu_i=1^{l\sigma}$.
\end{proof}

\begin{proposition}\label{prop:iterated:rabbit:internal:address}
The sequence $\nu$ has internal address
\[(1,s_1,s_1s_2,\dots,s_1s_2\dots s_k,+\infty).\]
\end{proposition}

\begin{proof}
Since $s_1\dots s_k=n$ is the period of $\nu$, we know that $\rho(s_1\dots s_k)=\infty$.
It remains to show that $\rho_{\nu}(s_1\dots s_l)=s_1\dots s_{l+1}$ for all $l<k$.

For all $j$ such that $s_1\dots s_l<j<s_1\dots s_{l+1}$ we have that $j\equiv j-s_1\dots s_l$ modulo $s_1\dots s_i$, for all $i=1,\dots l$, and that $s_1\dots s_{l+1}\nmid j,j-s_1\dots s_l$.
Since $j<s_1\dots s_{l+1}\leq s_1\dots s_k=n$, we can apply \cref{lem:2:lines:proof}, which shows that $\nu_j=\nu_{j-s_1\dots s_l}$.

Now, for $j=s_1\dots s_{l+1}$ we have $j-s_1\dots s_l=s_1\dots s_l(s_{l+1}-1)$, which is divided by $s_1\dots s_l$ but not by $s_1\dots s_{l+1}$, so $\nu_{s_1\dots s_{l+1}-s_1\dots s_l}=1^{l\sigma}$ by \cref{lem:2:lines:proof}.
Finally, if $l<k-1$ then $s_1\dots s_{l+1}<n$, so \cref{lem:2:lines:proof} applies and it shows that $\nu_{s_1\dots s_{l+1}}=1^{(l+1)\sigma}$.
If $l=k-1$ then $\nu_{s_1\dots s_{l+1}}=\nu_n=\ast$.
In either case, $\nu_{s_1\dots s_{l+1}}\neq\nu_{s_1\dots s_{l+1}-s_1\dots s_l}$, so $\rho_{\nu}(s_1\dots s_l)=s_1\dots s_{l+1}$.
\end{proof}

\begin{remark}\label{rmk:rho:on:same:prefix}
Let $\alpha=a_1a_2\dots$ and $\beta=b_1b_2\dots$ be elements of $\{0,1,\ast\}^{\N}$.
Assume that there exists $k$ such that $\forall i\leq k$, $a_i=b_i$.
If $\rho_{\alpha}(j)\leq k$ for some $j<k$, then $\rho_{\alpha}(j)=\rho_{\beta}(j)$.
\end{remark}

\begin{proposition}\label{prop:UFO:internal:address}
The kneading sequence  $\mu$ has internal address
\[(1,s_1,s_1s_2,\dots,s_1\dots s_{k-1},s_1\dots s_k,s_1\dots s_k+1,+\infty)\]
if $k$ is odd and
\[(1,s_1,s_1s_2,\dots,s_1\dots s_{k-1},s_1\dots s_k+1,+\infty)\]
if $k$ is even.
\end{proposition}

\begin{proof}
Recall that $\nu$ and $\mu$ agree on their first $n-1$ digits.
For all $l<k-1$, by \cref{prop:iterated:rabbit:internal:address} we have $\rho_{\nu}(s_1\dots s_l)=s_1\dots s_{l+1}\leq n-1$.
Then \cref{rmk:rho:on:same:prefix} applies, showing that $\rho_{\mu}(s_1\dots s_l)=\rho_{\nu}(s_1\dots s_l)=s_1\dots s_{l+1}$ for all $l=1,\dots,k-2$.

In order to compute $\rho_{\mu}(s_1\dots s_{k-1})$, let us compare $\mu_j$ with $\mu_{j-s_1\dots s_{k-1}}$ for $j>s_1\dots s_{k-1}$.
When $j<s_1\dots s_k=n$ we have $\mu_j=\nu_j$ and $\mu_{j-s_1\dots s_{k-1}}=\nu_{j-s_1\dots s_{k-1}}$.
Since $j\equiv j-s_1\dots s_{k-1}$ modulo $s_1\dots s_i$ for all $i=1,\dots k-1$ and $s_1\dots s_k\nmid j,j-s_1\dots s_{k-1}$, \cref{lem:2:lines:proof} shows that $\mu_j=\mu_{j-s_1\dots s_{k-1}}$.
For $j=s_1\dots s_k=n$, observe that $\mu_n=0$ by definition of $\mu$ and that $\mu_{n-s_1\dots s_{k-1}}=\nu_{n-s_1\dots s_{k-1}}=1^{(k-1)\sigma}$ by \cref{lem:2:lines:proof}.
If $k$ is even, then $\mu_{n-s_1\dots s_{k-1}}=0=\mu_n$ and $\mu_{n+1}=\ast$, so $\rho_{\mu}(s_1\dots s_{k-1})=n+1$.
If $k$ is odd, then $\mu_{n-s_1\dots s_{k-1}}=1\neq\mu_n$, so $\rho_{\mu}(s_1\dots s_{k-1})=s_1\dots s_k$ and $\rho_{\mu}(n)=n+1$ because $\mu_{n+1}=\ast$.
\end{proof}

\begin{lemma}\label{lem:rho:rabbits:smaller:than:UFO}
For all $d<s_1\dots s_k$ we have that $\rho_{\nu}(d)\leq\rho_{\mu}(d)$.
\end{lemma}

\begin{proof}
First note that, since $\ast$ in $\nu$ (at position $s_1\dots s_k$) is distinct from any previous digit,
if $\rho_{\nu}(d)>s_1\dots s_k$ then $d\geq s_1\dots s_k$ and there is nothing to prove.
Then we can assume that $\rho_{\nu}(d)\leq s_1\dots s_k$.

Since $\nu$ and $\mu$ are the same on their first $s_1\dots s_k-1$ digits, by \cref{rmk:rho:on:same:prefix} we have that $\rho_{\nu}(d)=\rho_{\mu}(d)$ for all $d$ such that $\rho_{\nu}(d)\leq s_1\dots s_k-1$.
Assume instead that $\rho_{\nu}(d)=s_1\dots s_k$ then $\rho_{\mu}(d)\geq s_1\dots s_k$ and thus $\rho_{\nu}(d)\leq\rho_{\mu}(d)$. 
\end{proof}

\begin{lemma}\label{lem:kneading:sequence:admissible}
For all $d<n$, if $d$ satisfies a condition 1, 2 or 3 from \cref{def:admissibility} for $\nu$, then it also satisfies it for $\mu$.
\end{lemma}

\begin{proof}
Assume that $d<s_1\dots s_k$ satisfies \cref{def:admissibility:1} for $\nu$.
Then by \cref{prop:iterated:rabbit:internal:address} we have $d\in\{s_1,s_1s_2,\dots,s_1s_2\dots s_{k-2},m\}$.
By \cref{prop:UFO:internal:address}, these values are also in the internal address of $\mu$, so they satisfy \cref{def:admissibility:1} for $\mu$ too, as needed.

Assume that $d<n$ satisfies \cref{def:admissibility:2} for $\nu$.
Then $\exists k<d$ such that $k\mid d$ and $d<\rho_{\nu}(k)$.
Since $k<d<n$, by \cref{lem:rho:rabbits:smaller:than:UFO} we have that $d<\rho_{\mu}(k)$.
Therefore $d$ satisfies \cref{def:admissibility:2} for $\mu$, as needed.

Finally, suppose that $d$ satisfies \cref{def:admissibility:3} for $\nu$.
Then, if $r$ is the element of $\{1,\dots,d\}$ such that $r\equiv\rho_{\nu}(d)$ modulo $d$, we have that $d\notin\orb_{\rho_{\nu}}(r)$.
Looking for a contradiction, let us assume that $d\in\orb_{\rho_{\mu}}(r)$, i.e., $\exists l\in\N$ such that $\rho_{\mu}^l(r)=d$.
Since $\rho_{\nu}$ is strictly increasing and $d<n$, by \cref{rmk:rho:on:same:prefix} we have that $\rho_{\nu}$ and $\rho_{\mu}$ agree on $\orb_{\rho_{\mu}}(r)\cap[1,d]$.
In particular, we have that $d=\rho_{\mu}^l(r)=\rho_{\nu}^l(r)$, so $d\in\orb_{\rho_{\nu}}$, which is a contradiction.
\end{proof}

\begin{proposition}\label{prop:kneading:sequence:admissible}
The sequence $\mu$ is admissible.
\end{proposition}

\begin{proof}
Let us check that, for all $d<n+1$, one of the three conditions in \cref{def:admissibility} holds.
All cases but one are taken care of \cref{lem:kneading:sequence:admissible}, so it remains to take care of the case $d=n$.
Let show that such value satisfies \cref{def:admissibility:1,def:admissibility:2} for $\mu$ distinguishing between the two cases of \cref{prop:UFO:internal:address}.
If $n$ is in the internal address of $\mu$, then $n$ it satisfies \cref{def:admissibility:1} for $\mu$.
Otherwise, $\rho_{\mu}(s_1\dots s_{k-1})=s_1\dots s_k+1>n$.
Then $s_1\dots s_{k-1}$ is a proper divisor of $n$ such that $\rho_{\mu}(s_1\dots s_{k-1})>n$, meaning that $n$ satisfies \cref{def:admissibility:2} for $\mu$.
\end{proof}

\begin{theorem}\label{thm:kneading_sequence_UFO} There is $c_S\in\CM$ such that $\nu(c_s)=\mu$ and its Julia set $J_{c_S}$ is a UFO with order set $S$ if $k$ is odd and order set $\{1,\dots,n_{k-1},n_k+1\}$ if $k$ is even.
\end{theorem}

\begin{proof}
Admissibility of the kneading sequence $\mu$ was proved in \cref{prop:kneading:sequence:admissible}.

It is proved in \cite[Proposition 4.19]{admissibility} that, if $d$ is the period of a periodic branch points of a Hubbard tree with $l$ marked points, then $d$ appears in the internal address and the order of such branch points is a number denoted $q(d)$ which depends on the integer $r\in\{1,\dots,d\}$ that is congruent to $\rho(d)$ modulo $d$.
More specifically, if $d\in\orb_\rho(r)$ then $q(d)=\frac{\rho(d)-r}{d}+1$.

Conversely, it is also proved in \cite[Proposition 4.19]{admissibility} that for any natural integer $d<l$ appearing in the internal address, there is a $d$-periodic branch point of order $q(d)$ if $q(d)\geq 3$.

By the identification of the internal address for $\mu$ (\cref{prop:UFO:internal:address}), the period $d$ of a branch point is $s_1\dots s_i$ with $i<k$ (which includes the case $i=0$, i.e., the period is $1$) and possibly $n$ if $k$ is odd.
Assume that $d=s_1\dots s_i$ with $i\leq k$ and $s_1\dots s_{i+1}$ appears in the internal address, so $\rho(d)=s_1\dots s_{i+1}$ and $r=d$ since $d\mid\rho(d)$. Thus $d\in\orb_\rho(r)$ and $q(d)=\frac{s_1\dots s_{i+1}-s_1\dots s_i}{s_1\dots s_i}+1=s_{i+1}$.  

If $k$ is even and $d=s_1\dots s_{k-1}$, then $\rho(d)=s_1\dots s_k+1$, $r=1$, $d\in\orb_\rho(r)$ and $q(d)=\frac{s_1\dots s_k+1-1}{s_1\dots s_{k-1}}+1=s_k+1$.

If $k$ is odd and $d=s_1\dots s_k$, then $\rho(d)=d+1$ and $r=1$.
So $d\in\orb_\rho(r)$ and $q(d)=\frac{s_1\dots s_k+1-1}{s_1\dots s_k}+1=2<3$. Thus here, there is no branch point of period $d$.

So the list of orders of periodic branch points in $H_{c_S}$ is $\{s_1,\dots,s_k\}$ if $k$ is odd and $\{s_1,\dots,s_{k-1},s_k+1\}$ if $k$ is even.
By \cref{prop:orders_branch_points}, the lists of orders of branch points in $J_{c_S}$ are the ones claimed.

Let us conclude that $c_S$ is irreducible and $J_{c_S}$ is not a rabbit, so it is a UFO by \cref{cor:irreducibles:are:rabbits:or:UFOs}.

Assume for a contradiction that $c_S=c\tune c'$ for some $c,c'\in\CM^*$. In this case, any periodic branch point of $H_{c_S}$ comes from $H_{c}$ or a copy of $H_{c'}$ (See \cref{sub:tuning_Hubbard_trees}). In particular, its period divides $n+1=n_1n_2$ where $n_1,n_2$ are the periods of $0$ in $H_{c}$ and $H_{c'}$. By \cite[Proposition 4.19]{admissibility} this period appears in the internal address and thus is of the form $s_1\dots s_i$ for some $i\leq k$. Since  $s_1\dots s_i$ is prime to $n+1$, this is a contradiction.
Since the kneading sequence is not $\overline{1\dots1\ast}$ (for example because it contains a zero), $J_{c_S}$ is not a rabbit and thus it is a UFO.
\end{proof}

\begin{proof}[Proof of \cref{thm:UFOs:exist}]
Let $S=\{s_1,\dots,s_k\}$ with $s_1<\dots<s_k$.
If $k$ is even then $s_k>3$ let set $S_0=\{s_1,\dots,s_k-1\}$ (possibly $s_{k-1}=s_k$ but it makes no difference) and set $S_0=S$ if $k$ is odd. By \cref{thm:kneading_sequence_UFO} applied to the set $S_0$, there is a UFO with orders set of branch points $S$.
\end{proof}

\section{Homeomorphism types of hyperbolic Julia sets}
\label{sec:homeomorphisms:of:tuned:julia:sets}

When equipped with the binary operation $\tune$, $\CM$ is a free monoid whose identity element is $0$ by \cref{prop:CM:free}.
Let $\CM^*$ denote the free semigroup $\CM \setminus \{0\}$.
For the sake of conciseness, we refer to the elements of $\CM^*$ as \emph{parameters}.
Since the semigroup $(\CM^*,\tune)$ is free, every parameter has a unique decomposition as $c_k \tune \dots \tune c_1$, where $c_i$ are irreducible parameters.

\subsection{Minimalism}

The following subsections are devoted to understanding when two distinct irreducible decompositions produce homeomorphic Julia sets.
For instance, if $a$ and $b$ respectively denote the parameters for the airplane and basilica Julia sets, a glance at \cref{fig:airplane,fig:B:by:A} suggests that $J_a$ and $J_{b\tune a}$ are homeomorphic.

\begin{definition}
\label{def:equivalent:parameters}
We write $c\cong c'$ and we say that $c$ and $c'$ are \emph{equivalent} parameters if  $J_c$ and $J_{c'}$ are homeomorphic.
\end{definition}

For a decomposition $c=c_2\tune c_1$, we say that a point $z\in J_c$ \emph{lies in a copy of} $J_{c_1}$ if there is $C\in\Circles_{J_{c_2}}$ and $\tilde z\in J_{c_1}$ such that $z=i_C(\tilde z)$ (where $i_C\colon J_{c_1}\to T(J_{c_2},J_{c_1})$ is defined in \Cref{sec:abstract_topological_model} and recall that $T(J_{c_2},J_{c_1})$ and $J_{c_2\tune c_1}$ are homeomorphic, which we will use implicitly). 

\begin{proposition}\label{prop:redundancy}
Let $c_1,c_2\in\CM^*$ such that $J_{c_1}$ is an $S$-UFO. If either
\begin{enumerate}
    \item $J_{c_2}$ is an $s$-rabbit with $s \in S\cup\{2\}$ or
    \item $J_{c_2}$ is an $S'$-UFO with $S'\subseteq S$,
\end{enumerate}
then $c_2 \tune c_1\cong c_1$.
\end{proposition}

\begin{proof}
Let $c=c_2\tune c_1$ and let us prove that $J_{c}$ is an $S$-UFO by verifying the 5 conditions of \cref{thm:UFOs} for $J_c$.

1 \& 5. By \cref{prop:tuning:circles},  for any circle $C$ of $J_c$, there is $C_1\in \Circles_{J_{c_1}}$ and $C_2\in \Circles_{J_{c_2}}$ such that $C=i_{C_2}(C_1)$. By \cref{lem:inclusion}, any cut point on $C$ has same order as its preimage in $C_1$, which is $2$ by Condition 5 of \cref{thm:UFOs}.
Moreover, since in $J_{c_1}$ the cut points on a circle are dense in that circle by condition 1 of \cref{thm:UFOs}, the same must hold in $J_c$ as well. This proves Conditions 5 and 1.

2. Assume that $x,y \in J_c$ are distinct and do not belong to a common circle. By \cref{lem:subarc_included_in_a_copy}, any arc between $x$ and $y$ contains a subarc in a copy of $J_{c_1}$ and thus Condition 2 follows because it holds in $J_{c_1}$

3. Since circles are disjoint in $J_{c_1}$ by Condition 3 of \cref{thm:UFOs} and the copies of $J_{c_1}$ can only meet at images of endpoints, the circles of $J_c$ are disjoint.

4. By \cref{lem:inclusion,prop:images_inclusions_map,prop:order_preserving_embedding}, the branch points of $J_c$ are either from copies of $J_{c_1}$ or from $J_{c_2}$ and they have the same order in $J_c$ as they have in $J_{c_2}$ or $J_{c_1}$.
Since by hypothesis $s\in S$ when $J_{c_2}$ is an $s$-rabbit and $S'\subseteq S$ when $J_{c_2}$ is an $S'$-UFO, these orders all belong to $S$ by Condition 4 of \cref{thm:UFOs} and by definition of an $s$-rabbit, as needed.\end{proof}

Since irreducible parameters give rise to rabbits or UFOs, these are the minimalist pieces of the building of hyperbolic Julia sets.

\begin{definition}
\label{def:minimalism}
A hyperbolic Julia set is \emph{minimalist} if it is a UFO or a rabbit.
\end{definition}

\begin{definition}
Let $c=c_n\tune\dots\tune c_1$ be the irreducible decomposition of $c\in\CM^*$. We define the \emph{minimalist decomposition} of $c$ to be $c=m_k\tune\dots\tune m_1$, where $m_l=c_{k_{l+1}-1}\tune\dots \tune c_{k_l}$ with $k_1=1$ and $k_l=\max\{i> k_{l-1}\mid c_{i-1}\tune\dots\tune c_{k_l}\cong c_{k_l}\}$.
\end{definition}

\begin{remark}\label{rmk:minimalist_factors}
By construction, all $J_{m_i}$ are minimalist and $m_{i-1}, m_i$ never satisfy the assumptions of \cref{prop:redundancy}.
\end{remark}

To recover topologically this minimalist, we will rely on the pretree of circles and branch points of $J_c$.

\subsection{Pretrees and quotients}

Among many generalizations of simplicial trees and betweenness relations, Bowditch introduced pretrees in \cite{Bowditch}.
In the following definition, $xyz$ should be thought as ``$y$ lies strictly between $x$ and $z$''.

\begin{definition}[Page 10 of \cite{Bowditch}]
\label{def:pretree}
A set $P$ equipped with a ternary relation, that we write as $xyz$ for any $x,y,z \in P$, is a \emph{pretree} if:
\begin{enumerate}[label=(T\arabic*)]\setcounter{enumi}{-1}
    \item $\forall x,y \in P,\ \neg xyx$;
    \item $\forall x,y,z \in P,\ xyz \iff zyx$;
    \item $\forall x,y,z \in P,\ \neg\left(xyz \land xzy \right)$;
    \item $\forall x,y,z,w \in P,\ \left(xzy \land z \neq w\right) \implies \left(xzw \lor yzw\right)$
\end{enumerate}
\end{definition}

\begin{example}\label{ex:topolocial_realization_tree}
The topological realization of a simplicial tree or a dendrite, with the relation $xyz$ when $y\notin\{x,z\}$ belongs to the unique arc between $x$ and $z$, is a pretree.
\end{example}

For all pretrees $P$ and for all $x,z \in P$, the \emph{interval} $(x,z)_P$ is defined as $\{y\in P\mid xyz\}$.
Note that $x,z\notin(x,z)_P$.

\begin{definition}
An equivalence relation $\sim$ on a pretree $P$ is \emph{full} if, for all $x,y\in P$ such that $x\sim y$, the interval $(x,y)_P$ is contained in the equivalence class of $x$ and $y$.
\end{definition}

Let us recall the following fact, which is Lemma 4.2 of \cite{Bowditch}.
If $\sim$ is a full equivalence relation on a pretree $P$, we equip $P/\sim$ with the ternary relation defined by setting $XYZ$ when
$$\exists y\in Y \mid \forall x\in X, \forall z\in Z,\ xyz.$$
As shown in \cite[Lemma 4.1]{Bowditch}, this condition is equivalent to
$$\exists (x,y,z) \in X \times Y \times Z \mid xyz.$$

The following fact is a useful excerpt of \cite[Lemma 4.2]{Bowditch}.

\begin{lemma}
\label{lem:pretree:quotient}
Assume that $\sim$ is a full equivalence relation on a pretree $P$.
Then the quotient $P/\sim$ with the relation defined above is a pretree.
\end{lemma}

\subsection{The finite interval relation}\label{sec:Finite_Interval_Relation}

In Section 4 of \cite{Bowditch}, Bowditch introduces the following relation.
Given a pretree $P$, we define a binary relation $\simeq_P$ (simply $\simeq$ when $P$ is understood) by setting $x \simeq y$ when the interval $(x,y)_P$ is finite.
This is called the \emph{finite interval relation}, or the \emph{FI-relation} for short.

It is easily proved that the FI-relation $\simeq$ is a full equivalence relation.
Therefore the quotient of a pretree under its FI-relation is itself always a pretree thanks to \cref{lem:pretree:quotient}.

\begin{remark}
\label{rmk:dense:pretrees:trivial:FI}
A pretree is dense (i.e., for all $x \neq z$ there exists $y$ such that $xyz$) if and only if no two distinct points are equivalent under the FI-relation.
\end{remark}

Following Section 4 of \cite{Bowditch}, we equip the set of all full equivalence relations on a pretree $P$ with a partial order $\leq$ where $\sim_1 \leq \sim_2$ when $\forall x,y\in P,\ x \sim_1 y \implies x \sim_2 y$.
If $S$ is a totally ordered set of equivalence relations, we write $\vee S$ to denote the union of all the elements of $S$ (each seen as a subset of $P\times P$).

For every full equivalence relation $\sim$ on a pretree $P$, we define another equivalence relation $\sim'$ on $P$ by setting $x \sim' y$ when $[x]_\sim \simeq_{P/\sim} [y]_\sim$, where $\simeq_{P/\sim}$ is the FI-relation on the quotient pretree $P/\sim$.
It is readily checked that this is a full equivalence relation on $P$  and that it is characterized as follows:
$x \sim' y$ precisely when the interval $(x,y)_P$ meets only finitely many $\sim$-equivalence classes. To each ordinal $\alpha$, Bowditch associates a full relation $\sim_\alpha$ by a process of transfinite induction as follows.
Let $\sim_0$ be the trivial relation on $P$ (i.e., $x \sim_0 y \iff x=y$).
If $\alpha = \beta+1$, set
\[ \sim_\alpha \coloneqq (\sim_\beta)'.\]
If $\alpha$ is a limit ordinal, set
\[ \sim_\alpha \coloneqq \bigvee \left\{ \sim_\beta \mid \beta<\alpha \right\}. \]
This defines a sequence $\{ \sim_\alpha \}$ of non-decreasingly coarser full equivalence relations on $P$, i.e., $\beta \leq \alpha \implies \sim_\beta \leq \sim_\alpha$.
In \cite[Lemmas 4.3 and 4.4]{Bowditch}, Bowditch shows that this sequence eventually stabilizes, i.e., that there exists $\alpha$ such that $\forall \beta \geq \alpha,\ \sim_\beta = \sim_\alpha$ (and that it stabilizes on the so-called minimal codense relation).
We say that $\alpha$ is the \emph{rank} of $P$.

\subsection{The pretree of circles and its rank}\label{sec:pretree:circles}

Throughout this subsection, let $K$ be a locally connected and connected compact subset of $\C$ such that $\C\setminus K$ is connected.
Recall that filled hyperbolic quadratic Julia sets are just as such.

Let $P(K)$ denote the subset of $K$ consisting of the centers of all its disks. Since for any finite set of $P(K)$, the union of legal arcs joining these points is the topological realization of a finite simplicial tree \cite[Proposition 2.7]{Douady-Hubbard-English}, with \cref{ex:topolocial_realization_tree} we readily have the following.

\begin{proposition}
$P(K)$ is a pretree.
\end{proposition}

\begin{example}
\label{ex:pretree:of:circles}
The rank of the unit disk $K_0$ and of a filled UFO is $0$.
Indeed, \cref{thm:UFOs} implies that there is a third circle between any two distinct circles, so the pretree is dense and we conclude by \cref{rmk:dense:pretrees:trivial:FI}.

The rank of any filled rabbit is $1$ because any two circles of a rabbit are separated by finitely many other circles \cite[Definition A.(3)]{HomeoABC}, so any two circles are equivalent.
\end{example}

Let us see that, when tuning, the finite interval relation merges equivalent disks in the copies. Let us recall that, using the topological model for a tuned Julia sets $J_{c_1\tune c_2}$ (see \cref{sec:abstract_topological_model}), for each circle $C$ of $J_{c_1}$ we have an inclusion map $i_C\colon J_{c_2}\to J_{c_1\tune c_2}$ (this is defined right before \cref{lem:connectedness}).

\begin{lemma}
\label{lem:tuning:pretree:recursion}
Let $c_1,c_2\in\CM$ and $c=c_1\tune c_2$. Two centers $x$ and $y$ of $J_c$ are equivalent if and only if there are equivalent centers $x'$ and $y'$ of $K_{c_2}$ and a circle $C$ of $K_{c_1}$ such that $x=i_C(x')$ and $y=i_C(y')$.
\end{lemma}

\begin{proof}
Let $x$ and $y$ be centers of $K_c$.
Recall that the circles of $J_{c_1\tune c_2}$ are those of the copies of $J_{c_2}$ by \cref{prop:tuning:circles}.
Therefore, $x=i_X(x')$ and $y=i_Y(y')$ for some $X,Y\in\Circles_{J_{c_1}}$ and some centers $x'$ and $y'$ of $K_{c_2}$.
Since each map $i_C$ sends centers of $K_{c_2}$ to centers of $K_c$, it also maps legal arcs of $K_{c_2}$ to legal arcs of $K_c$ contained in a copy of $K_{c_2}$.

Assume that $x$ and $y$ are equivalent, meaning that there are finitely many circles in the legal arc of $K_c$ between $x$ and $y$.
Since copies of $K_{c_2}$ are either disjoint or intersect at their dyadic endpoints (by \cref{def:tuning}) and because any legal arc of $K_{c_2}$ joining a center with an endpoint meets infinitely many circles, the points $x$ and $y$ must lie in the same copy, i.e., $X=Y$.
By \cref{prop:tuning_copies_convex}, the legal arc $(x,y)_{K_c}$ is entirely included in the copy $i_X(J_{c_2})$.
Then $(x,y)_{K_c}$ meets finitely many centers of $K_c$ if and only if $(x',y')_{K_{c_2}}$ meets finitely many centers of $K_{c_2}$, i.e., $x'$ and $y'$ are equivalent under the FI-relation of $K_{c_2}$.

Conversely, assume that $X=Y$ and that $x'$ and $y'$ are equivalent centers on $K_{c_2}$ under the FI-relation.
Then the legal arc $(x,y)_{K_c}$ is contained in the copy $i_X(K_{c_2})$ and is the image under $i_X$ of the legal arc $(x,y')_{K_{c_2}}$.
Since $x'$ and $y'$ are equivalent under the FI-relation of $K_{c_2}$, the legal arc $(x,y')_{K_{c_2}}$ meets finitely many circles of $J_{c_2}$, so the legal arc $(x,y)_{K_c}$ of $J_{c_1}$ does too.
\end{proof}

\begin{proposition}\label{prop:rank:pretree:circles}
Let $c=c_n\tune\dots\tune c_1$ be an irreducible decomposition. The rank $r$ of $P(J_c)$ is the largest $k\in\{0,\dots,n\}$ such that, for all $i\leq k$, $J_{c_{i}}$ is a rabbit. Moreover, for $i\leq r$, two circles are $\sim_i$-equivalent if they belong to a common copy of $J_{c_i\tune\dots\tune c_1}$.
\end{proposition}

This statement means that the rank, which is a purely topological invariant, of $J_c$ is the deepness of $c$ in the corresponding molecule, i.e., the number of bifurcations from the primitive component $C$ such that $c$ is the center of a satellite of $C$. More precisely, $c_n\tune \dots\tune c_{k+1}$ (or $0$ if $k=n$) is the center of this primitive component $C$ of $\M$ and $c$ is the center of a satellite component obtained by $k$ bifurcations (passage from one component to an immediate satellite) from $C$.

\begin{proof}
Assume that $r=0$, i.e., that $c_1$ is a UFO.
Then $P(J_{c_1})$ is dense, as noted in \cref{ex:pretree:of:circles}.
By \cref{prop:tuning:circles}, the circles of $J_c$ are the those of the copies of $J_{c_1}$.
Then $P(J_c)$ is dense too and we conclude by \cref{rmk:dense:pretrees:trivial:FI}.

If $r\geq1$ then $J_{c_1}$ is a rabbit and $P(J_{c_1})$ has rank $1$, as noted in \cref{ex:pretree:of:circles}, meaning that any two elements of $P(J_{c_1})$ are equivalent.
Then, by \cref{lem:tuning:pretree:recursion,,prop:tuning:circles}, two elements of $P(J_c)$ are equivalent if and only if they lie in the same copy of $J_{c_1}$.
Therefore the quotient of $P(J_c)$ by the finite interval relation is isomorphic to $P(J_{c_n\tune\dots\tune c_3\tune c_2})$, so the statement is proved by inducting on $r$.
\end{proof}

\subsection{The pretree of branch points}
\label{sec:structure_branch_points}

The set of branch points also has a pretree structure (coming from legal arcs as it does for circles). In this section we will use this structure, via the associated betweenness relation, together with the supplementary information given by orders of branch points, to reveal the layers of branch points.
 
Let us fix $c\in\CM^*$ with its minimalist decomposition $c=m_n\tune\dots\tune m_1$ and let $S_i$ denote the set of orders of the branch points of $J_{m_i}$. For two branch points $x,y\in J_c$, we define $S(x,y)$ to be the collection of orders of branch points in the legal arc $[x,y]$.

Essentially, we aim to recover topologically which $J_{m_i}$ each branch point comes from and thus deduce that the minimalist decomposition is a topological invariant. We will also deal with the fact that some $J_{m_i}$ may be basilicas or airplanes and thus introduce no branch point.

\begin{proposition}\label{prop:order_separating_branch_points}
For any  $x,y\in\Br(J_c)$ distinct, let $k\in\{1,\dots,n\}$ be the minimal index such that $x$ and $y$ are points of a common copy of $J_{m_k\tune\dots\tune m_1}$. Then, $S(x,y)=\cup_{i\leq k}S_i$.
\end{proposition}

\begin{proof}

We prove the result by induction on $k$. For $k=1$, This follows from the fact that $J_{m_1}$ is either a rabbit or an $S_1$-UFO. 

Assume the result for $k-1$. Since branch points in $J_{m_k\tune\dots\tune m_1}$ come from branch points in $J_{m_k}$ or $J_{m_{k-1}\tune\dots\tune m_1}$ (\cref{prop:images_inclusions_map}) and the inclusion maps $i_{J_{m_k}}$ and $i_C$ for $C\in\Circles_{J_{m_k}}$ preserve orders (\cref{prop:order_preserving_embedding,lem:inclusion}), we have $S(x,y)\subseteq \cup_{i\leq k}S_i$. 
By \cref{lem:subarc_included_in_a_copy}, since $x$ and $y$ are not in a common copy of $J_{m_{k-1}\tune\dots\tune m_1}$, any arc between $x$ and $y$ contains a subarc in a copy of $J_{m_{k-1}\tune\dots\tune m_1}$ including an endpoint. In particular, this subarc contains two branch points that are not in a copy of $J_{m_{k-2}\tune\dots\tune m_1}$ in $J_{m_{k-1}\tune\dots\tune m_1}$. So, by the induction hypothesis, $S(x,y)\supseteq\cup_{i\leq k-1}S_i$. 

Moreover, since $x$ and $y$ are in not a common copy of $J_{m_{k-1}\tune\dots\tune m_1}$, they lie in images of $i_C,i_C'$ for distinct $C,C'\in\Circles_{J_{m_k}}$ or at least one these points lies in the image of $i_{J_{m_k}}$, the other one being in the image of $i_{J_{m_k}}$ or in a copy of $J_{m_{k-1}\tune\dots\tune m_1}$ (\cref{prop:images_inclusions_map}).  In the first case, the points $i_{J_{m_k}}(P_C(C'))$ and $i_{J_{m_k}}(P_{C'}(C))$ are in any arc containing $x$ and $y$. Since the legal arc $[P_C(C'),P_{C'}(C)]$ contains branch points of any order in $S_k$, the same is true for their images under $i_{J_{m_k}}$ and thus $S(x,y)=\cup_{i\leq k}S_i$. In the second case, we can make a similar argument by considering two branch points in the image of $i_{J_{m_k}}$.
\end{proof}

If $c$ is irreducible and $J_c$ has no branch point, then $J_c$ is an airplane or a basilica by \cref{cor:irreducibles:are:rabbits:or:UFOs}. So we will use a grouped decomposition to take into account that the parameters corresponding to airplanes and basilicas are present in the minimalist decomposition but are transparent regarding branch points. 

Let $i_1=\min\{i\mid\ S_i\neq\emptyset\}$ and by induction define $i_2,\dots,i_l$ such that $i_{j+1}=\min\{i>i_j\mid\ S_i\neq\emptyset\}$ and $i_l=\max\{i\mid\ S_i\neq\emptyset\}$ with the convention that $l=0$ and $i_l=0$ if $\cup S_i=\emptyset$. By convention, we set $i_{l+1}=n+1$. For $k<l$, define $d_1=m_{i_1}\tune\dots\tune m_1$ and $d_k=m_{i_{k}}\tune\dots\tune m_{i_{k-1}+1}$ for $2\leq k\leq l$ and set $d_{l+1}=m_n\tune\dots\tune m_{i_{l}+1}$ if $i_l<n$. So by construction, we have
\begin{align}\label{eq:minimalist_decomposition}
    c&=\underbrace{m_n\tune\dots\tune m_{i_l+1}}_{d_{l+1}}\tune\underbrace{m_{i_l}\tune\dots\tune m_{i_{l-1}+1}}_{d_{l}}\tune\dots\tune\underbrace{m_{i_1}\tune\dots\tune m_1}_{d_1}
    \nonumber\\
    c&=d_{l+1}\tune\dots\tune d_1
\end{align}

If $i_l=n$, we have simply $c=d_{l}\tune\dots\tune d_1$. 

\begin{remark}\label{rmk:minimalist_decomposition_grouping}
Let $k\leq l$. The minimalism of each $J_{m_i}$, together with \cref{rmk:minimalist_factors} and \cref{prop:redundancy}, implies the following.
\begin{enumerate}
    \item If $J_{m_{i_k}}$ is a UFO, if $k=l$ then $i_k=n$ and if $k<l$ then $i_{l+1}=i_l+1$ and $S_{i_{l+1}}\not\subset S_{i_l}$. 
    \item If $J_{m_{i_k}}$ is a rabbit or if $k=l=0$, then $J_{m_{i_k+1}},\dots, J_{m_{i_{k+1}-2}}$ are basilicas and $J_{m_{i_{k+1}-1}}$ is either an airplane or a basilica.
\end{enumerate}
\end{remark}

We say that two circles are \emph{separated by a branch point} $b$ if the legal arc between their centers contains $b$, i.e., they lie in different branches at $b$. For example, two circles with a common point that is a branch point are separated by this branch point. 

\begin{lemma}\label{lem:circles_separated_by_branch_points}
Assume $S_1=\emptyset$. Define the binary relation $\sim$ on the set of circles of $J_c$ by setting $C\sim C'$ when $C$ and $C'$ are not separated by a branch point. Then $C\sim C'$ if and only if $C$ and $C'$ belong to the same copy of $J_{m_{i_1-1}\tune\dots\tune _1}$. In particular, the relation $\sim$ is an equivalence relation.
\end{lemma}

\begin{proof}
Since $S_1=\emptyset$, we have $i_1\geq2$. Observe that if $\cup S_i=\emptyset$ then $i_1=n+1$ and all circles are equivalent. So let us assume that $i_1\leq n$.
We use the decomposition $c=(m_n\tune\dots\tune m_{i_1})\tune(m_{i_1-1}\tune\dots\tune m_1)$. By \cref{prop:tuning:circles}, all circles of $J_c$ belong to some copy of $J_{m_{i_1-1}\tune\dots\tune m_1}$. Every two circles in $J_{m_n\tune\dots\tune m_{i_1}}$ are separated by a branch point, since $J_{m_{i_2}}$ is a rabbit or a UFO with $S_{i_2}\neq\emptyset$. Moreover, the image under $i_{J_{m_n\tune\dots\tune m_{i_1}}}$ of \cref{prop:order_preserving_embedding} of such branch point will separate circles coming from distinct copies of $J_{m_{i_1-1}\tune\dots\tune m_1}$. This follows from the fact that the points in $i_C(\DyadEnds(J)$) coincide with some points in $i_I(\NRC(I))$. Therefore, two circles are separated by a branch point if and only if they do not belong to the same copy of $J_{m_{i_1-1}\tune\dots\tune m_1}$.
\end{proof}

For $x,y\in\Br(J_c)$ distinct, let $S(x,y)$ be the subset of orders of branch points of $J_c$ in the legal arc $[x,y]$. By \cref{prop:images_inclusions_map} this is a subset of $\bigcup_{i=1}^nS_i=\bigcup_{i=1}^l S_{i_l}$.  

We say that the pair $(x,y)$ is \emph{minimal} if 
\begin{enumerate}
    \item there are no distinct $x',y'\in\Br(J_c)$ such that $S(x',y')\neq\emptyset$ is a proper subset of $S(x,y)$,
    \item $[x,y]\cap\Br(J_c)$ is a finite or dense pretree.
\end{enumerate}  

\begin{lemma}\label{lem:minimal_separation}
Let $x,y$ be distinct branch points. The pair $(x,y)$ is minimal if and only if $S(x,y)=S_{i_1}$ and $x,y$ belong to the same copy of $J_{d_1}$.
\end{lemma}

\begin{proof}
Assume that $x,y$ are distinct branch points belonging to the same copy of $J_{d_1}$. Since there is no branch point in $J_{m_{i_1-1}\tune\dots\tune m_1}$, there are $\tilde x,\tilde y\in J_{m_{i_1}}$ such that $x=i_{J_{m_{i_1}}}(\tilde x)$ and  $y=i_{J_{m_{i_1}}}(\tilde y)$. All images under $i_{J_{m_{i_1}}}$ of branch points in the legal arc $[\tilde x,\tilde y]$ appear in $[x,y]$ with the same order, so $S(x,y)=S_{i_1}$. If $J_{m_{i_1}}$ is a UFO then $[x,y]\cap\Br(J_c)$ is dense and if $J_{m_{i_1}}$ is a rabbit then $[x,y]\cap\Br(J_c)$ is finite. In conclusion, $(x,y)$ is minimal.

Conversely, assume that $(x,y)$ is minimal. By \cref{prop:order_separating_branch_points}, $S(x,y)=S_{i_1}$. If $k$ is the integer given by \cref{prop:order_separating_branch_points}, then $S(x,y)=S_{i_1}$ implies that $k\geq i_1$. If $J_{m_{i_1}}$ is a UFO then $i_2=i_1+1$ and $S_{i_2}\not\subseteq S_{i_1}$, which implies that $k=i_1$. If $J_{m_{i_1}}$ is rabbit and $k>i_1$ then $[x,y]$ contains an arc $[\xi,y']$ in a copy of $J_{d_1}$ where $\xi\in\DyadEnds(J_{d_1})$  (\cref{lem:subarc_included_in_a_copy}) and thus $[x,y]\cap\Br(J_c)$ is neither dense nor finite, since the intersection of this interval with the copy of $J_{d_1}$ is isomorphic to $\Z$ or $\N$ as a pretree. So $k=i_1$ and $x$ and $y$ lie in a common copy of $J_{d_1}$.
\end{proof}

We define the \emph{deepest layer} 
\[L_1=\{x\in \Br(J_c)\mid\exists y\neq x\in \Br(J_c)\ \text{with}\ (x,y)\ \text{minimal}\}.\]
On $L_1$, we define the equivalence relation $x\sim_1 y$ if x=y or $(x,y)$ is minimal. By \cref{lem:minimal_separation}, this is a well-defined equivalence relation corresponding to belonging to the same copy of $J_{d_1}$.

We define by induction $L_j,\sim_j$ as follows. Set $B_1=\Br(J_c)$. Assume, for $j=1,\dots, k-1$, that $L_j,\sim_j$ have been defined on $B_{j}=B_{j-1}\setminus L_{j-1}$. Set $B_k=B_{k-1}\setminus L_{k-1}$. For $x,y$ distinct in $B_{k}$, we define $S_k(x,y)$ to be the subset of orders of branch points in $[x,y]\cap B_{k}$ and we say that the pair $(x,y)$ is \emph{$k$-minimal} if $S_k(x,y)$ is minimal with respect to inclusion (among all possible $S_k(x',y')$ for $x',y'\in B_{k-1}$ distinct) and  $[x,y]\cap B_{k}$ is a finite or dense pretree. 

\begin{lemma}\label{lem:minimal_separation_bis}
Let $x,y\in B_{k}$ be distinct. Then $(x,y)$ is $k$-minimal if and only if  $S_{k}(x,y)=S_{i_k}$ and $x,y$ belong to the same copy of $J_{d_{k}\tune\dots\tune d_1}$
\end{lemma}

\begin{proof}
We prove the result by induction. The initial step for $k=1$ is \cref{lem:minimal_separation}. Let us assume the result for $k$.

Assume that $x,y\in B_{k}$ are distinct and belong to the same copy of $J_{d_{k}\tune\dots\tune d_1}$. Since these points do not belong to $L_1\cup\dots\cup L_{k-1}$, they do not belong to the same copy of $J_{d_{k-1}\tune\dots\tune d_1}$. By convexity of $J_{d_{k}\tune\dots\tune d_1}$ (\cref{prop:tuning_copies_convex}), the points in $B_k$ separating $x,y$ are points in this copy of $J_{d_{k}\tune\dots\tune d_1}$ and they are the images of branch points in $J_{d_k}$ under the map $i_{J_{d_k}}$. Since the branch points in $J_{d_{k}}$ come from $J_{c_{i_k}}$, $S_{k+1}(x,y)=S_{i_k}$. By \cref{prop:order_separating_branch_points}, $S_{k+1}(x,y)$ is minimal with respect to inclusion. Moreover since $J_{c_{i_k}}$ is a rabbit or a UFO, $[x,y]\cap B_k$ is finite or dense and thus $(x,y)$ is $k$-minimal.

Conversely, assume that $x,y\in B_{k}$ and $[x,y]$ is $k$-minimal. Let $p$ be minimal  such that $x,y$ belong to a common copy of $J_{m_p\tune\dots\tune m_1}$ (\cref{prop:order_separating_branch_points}). Since $x,y\notin \bigcup_{i\leq k-1} L_i$, $p\geq i_k$. By $k$-minimality, we have $S_{k+1}(x,y)=S_{i_k}$. If $J_{c_{i_k}}$ is a UFO then $i_{k+1}=i_k+1$ and $S_{i_{k+1}}\not\subseteq S_{i_k}$ which implies that $p=i_k$. If $J_{c_{i_k}}$ is rabbit and $p>i_k$ then $[x,y]$ contains an arc $[\xi,y']$ in a copy of $J_{d_k\tune\dots \tune d_1}$ where $\xi\in\DyadEnds(J_{d_k\tune\dots \tune d_1})$  (\cref{lem:subarc_included_in_a_copy}) and thus $[x,y]\cap B_k$ is neither dense nor finite since the intersection of this interval with the copy of $J_{d_k\tune\dots \tune d_1}$ is isomorphic to $\Z$ or $\N$ as a pretree. So $m=i_k$ and $x,y$ lies in a common copy of $J_{d_k\tune\dots \tune d_1}$.
\end{proof}

\begin{lemma}\label{lem:minimal_separation-bis}
The collection of subsets $L_1,\dots, L_l$ is a partition of $\Br(J_c)$ that is $\Homeo(J_c)$-invariant. Similarly, the equivalence relations $\sim_i$ on each $L_i$ are $\Homeo(J_c)$-invariant.
\end{lemma}

\begin{proof}
The fact that the $L_i$ are disjoint follows from their construction. The fact that their union covers $\Br(J_c)$ follows from \cref{prop:order_preserving_embedding}, i.e., all branch points of $J_c$ come from branch points of the same order of copies of the $J_{c_i}$. The definition of $S_i,L_i,\sim_i$ is purely topological and thus $\Homeo(J_c)$-invariant.
\end{proof}

\subsection{Homeomorphism types and decompositions}
The following lemma describes the situation regarding homeomorphism types when there is no branch point.
In this case, we rely on circles to topologically recover tuning.

\begin{lemma}\label{lem:same_decomposition_non_branch_point}
If $c=m_n \tune \dots \tune m_1$ and $c'=m'_k \tune \dots \tune m'_1$ are minimalist decompositions and $\Br(J_c)=\emptyset$, then $c \cong c'$ implies that $n=k$ and $m_i \cong m'_i$ for all $i\leq n$.
\end{lemma}

\begin{proof}
Let $c=c_l\tune\dots\tune c_1$ be the irreducible decomposition of $c$. We know that for all $i\leq n$, $J_{c_i}=J_{m_i}$ are basilicas except possibly $J_{c_n}$ and $J_{m_n}$, which could be airplanes and in this case we may have $l>n$, see \cref{rmk:minimalist_decomposition_grouping}. We consider the pretree $P(J_c)$ of circles of $J_c$ from \cref{sec:pretree:circles}. By \cref{prop:rank:pretree:circles}, $P(J_c)$ has rank $n$ if $J_{m_n}$ is a basilica and $n-1$ if $J_{m_n}$ is an airplane. If $r$ is the rank, this distinction reflects the fact that $P(J_c)/\sim_r$ (where $\sim_r$ is the iterated FI-relation from \cref{sec:Finite_Interval_Relation}) is either a singleton (when $J_{m_n}$ is a basilica) or a dense pretree (when $J_{m_n}$ is an airplane).
Since these are purely topological conditions, they are satisfied simultaneously for the two decompositions because $c\cong c'$. So, if we are in the first case, then all $J_{m_i'}$'s are basilicas and $n=k$ and, in the second case, $J_{m_k'}$ is an airplane and $n=k$.
\end{proof}



We can now prove that the minimalist decomposition is a topological invariant. The converse will be proved in \cref{thm:tuning_minimalist_decompositions}

\begin{theorem}
\label{thm:equivalent:non:rewritable}
Assume that $c=m_n \tune \dots \tune m_1$ and $c'=m'_m \tune \dots \tune m'_1$ are minimalist decompositions. If $c\cong c'$ then $n=m$ and $c_i \cong c'_i$.
\end{theorem}

\begin{proof}
Assume that $\varphi\colon J_c\to J_{c'}$ is a homeomorphism. We use the grouped decompositions for both parameters: $c=d_k\tune\dots\tune d_1$ and $c'=d'_{k'}\tune \dots\tune d'_1$ where $k=l$ or $l+1$ depending on the situation of \cref{eq:minimalist_decomposition}. Let us denote by $L_i, L'_i,\sim_i,\sim'_i$ the respective layers and equivalence relations for $c$ and $c'$, as introduced in \cref{sec:structure_branch_points}. Using the homeomorphism between $J_c$ and $J_{c'}$, we may assume that those are partitions of $\Br(J_c)$. Since their definitions are purely topological, we have that $m=n$, $L_i=L'_i$ and $\sim_i=\sim'_i$ for all $i=1,\dots,l$. In particular, we have that $l=l'$.

For any $1\leq i\leq l$, each $L_i$-class (resp. $L'_i$-class) corresponds to branch points coming from the same copy of $J_{d_i\tune\dots\tune d_1}$ (resp. $J_{d'_i\tune\dots\tune d'_1}$). Each such copy is exactly the closure of the set of these points. So $\varphi$ maps a copy of $J_{d_i\tune\dots\tune d_1}$ to a copy of $J_{d'_i\tune\dots\tune d'_1}$. In particular, $k=k'$ since there is a unique copy of $J_{d_k\tune\dots\tune d_1}$ (i.e., $k=l$) if and only if there is a unique copy of $J_{d'_k\tune\dots\tune d'_1}$ (i.e., $k'=l'$). 

We prove the result by induction on $k$. Assume $k=1$. If $l=0$ (i.e., if there is no branch point), the result follows from  \cref{lem:same_decomposition_non_branch_point}. If $l=1$, then $c=d_1=m_{i_1}\tune\dots\tune m_1$ and, by \cref{lem:circles_separated_by_branch_points}, two circles in $J_c$ are not separated by a branch point if and only if they belong to the same copy of $J_{m_{i_1-1}\tune\dots\tune {m_1}}$. By this property, we know that $\varphi$ maps copies of $J_{m_{i_1-1}\tune\dots\tune {m_1}}$ to copies of $J_{m'_{i_1-1}\tune\dots\tune {m'_1}}$, which are thus homeomorphic. Applying  \cref{lem:same_decomposition_non_branch_point} to $m_{i_1-1}\tune\dots\tune {m_1}$ and $m'_{i_1-1}\tune\dots\tune {m'_1}$, we have that $m_i\cong m'_i$ for all $i< i_1$. Since branch points in $J_{d_1}$ come only from $J_{m_{i_1}}$, the Julia sets $J_{m_{i_1}}$ and $J_{m'_{i_1}}$ must have same order set of branch points. They are rabbits if and only if there are circles separated by finitely many branch points in $J_c$ and $J_{c'}$, so they are either both rabbits or both UFOs. Rabbits or UFOs with the same order sets are homeomorphic (\cite[Theorem 1.25]{HomeoABC} and \cref{thm:uniqueness:UFOs}), so we are done.

Assume the result holds for $k-1$. Since $k-1\leq l$, we know that $\varphi$ maps copies of $J_{d_{m_{k-1}}\tune\dots\tune d_1}$ to copies of $J_{d'_{m_{k-1}}\tune\dots\tune d'_1}$ homeomorphically. Applying the induction assumption, we have that $m_i\cong m'_i$ for all $i\leq i_{k-1}$.
The map $C\mapsto i_C(J_{d_{m_{k-1}}\tune\dots\tune d_1})$ is bijection between the set of circles in $J_{d_k}$ and that of copies of $J_{d_{m_{k-1}}\tune\dots\tune d_1}$ in $J_c$ that preserves betweenness. In particular, $J_{d_k}$ and $J_{d'_k}$ have same pretrees of circles and branch points. This is exactly the tool we used to prove that the minimalist parameters are equivalent. Similarly, here we have $m_i\cong m'_i$ for all $i_{k-1}< i\leq n$.
\end{proof}

\subsection{Identification of the homeomorphism groups}
\label{sub:homeomorphism:groups}

In the following theorem, the isomorphism is an isomorphism of topological groups, i.e., a bicontinuous group isomorphism.

Given $S\subset\N_{\geq3}$, we write $\mathbf{Sym}(S)$ to denote the collection $(\Sym(s))_{s\in S}$.

\begin{theorem}\label{thm:identifications_groups}
Let $c=m_n \tune \dots \tune m_1$ be a minimalist decomposition with $n\geq2$ and let $c'=m_{n-1}\tune\dots\tune m_1$. 
\begin{itemize}
    \item If $J_{m_n}$ is an $s$-rabbit, then%
    \[\Homeo(J_c)\simeq \U\left(\Sym(s),\Homeo_2(J_{c'})\right).\]%
    \item If $J_{m_n}$ is an $S$-UFO, then%
    \[\Homeo(J_c)\simeq \K\left(\mathbf{Sym}(S),\Homeo_2(J_{c'})\right).\]%
\end{itemize}
\end{theorem}

\begin{proof}
We prove the result by induction on $n$, together with the fact that $\Homeo_2(J_c)$ is $2$-transitive. We assume the result for $n-1$ if $n>2$.
We have the decomposition $c=m_n\tune c'$ and will prove that $\Homeo(J_c)$ acts faithfully on the set of copies of $J_{c'}$, producing an injective group homomorphism $\Pi$ to $\U(\Sym(p),\Homeo_2(J_{c'}))$ or $\K(\mathbf{Sym}(S),\Homeo_2(J_{c'}))$, depending on the case.
Then we will show that $\Pi$ is surjective by constructing the inverse map and finally that it is bicontinuous.

\vspace{\abovedisplayskip}%
\noindent%
\emph{Recovering the copies of $\bm{J_{c'}}$ inside $\bm{J_c}$.}
We use the grouped decompositions $c=d_{k}\tune\dots\tune d_1$ from \cref{eq:minimalist_decomposition} with $k=l$ or $k=l+1$. Assume $k=l$, that is $J_{m_n}$ has branch points. The copies of $J_{d_{l-1}\tune\dots\tune d_1}$ are closures of classes in the layer $L_{l-1}$ from \cref{sec:structure_branch_points}. Since branch points in $B_l=\Br(J_c)\setminus\left(L_1\cup\dots\cup L_{l-1}\right)$ come only from $J_{m_n}$, two copies of $J_{d_{l-1}\tune\dots\tune d_1}$ lie in the same copy of $J_{c'}$ if and only if they are not separated by a branch point. This follows from the fact that the points in $i_C(\DyadEnds(J))$ coincide with some points in $i_I(\NRC(I))$ and \cref{prop:order_preserving_embedding}. Since the condition of being separated by a branch point is a topological invariant, $\Homeo(J_c)$ permutes the copies of $J_{c'}=J_{d_{l-1}\tune\dots\tune d_1}$.

Assume $k=l+1$. As before, $\Homeo(J_c)$ permutes copies of $J_{d_l\tune\dots\tune d_1}$ and as in the proof of \cref{thm:equivalent:non:rewritable}, there is a betweenness preserving bijection between copies of $J_{d_l\tune\dots\tune d_1}$ and circles in $J_{d_k}$. Let $\sim_0,\dots,\sim_r$ the iterated FI-relations from \cref{sec:pretree:circles} on the pretree of circles $P(J_{d_k})$ and $r$ is its rank. By \cref{prop:rank:pretree:circles}, this implies two copies of $J_{d_l\tune\dots\tune d_1}$ lie in the same copy of $J_{m_{n-1}\tune\dots\tune m_{i_l+1}}$ if and only if the corresponding circles in $J_{d_k}$ are $\sim_{r-1}$-equivalent if $J_{m_n}$ is a rabbit and $\sim_{r}$-equivalent if $J_{m_n}$ is a UFO. Since this is a topological condition, $\Homeo(J_c)$ also permutes copies of $J_{c'}$ in this case. Since copies of $J_{c'}$ are in bijection with $\Circles_{J_{m_n}}$ via the map $C\mapsto i_C(J_{c'})$. The action of $\Homeo(J_c)$ on copies of $J_{c'}$ gives an action of $\Homeo(J_c)$ on $\Circles_{J_{m_n}}$ and we simply denote $gC$ for the action of $g\in\Homeo(J_c)$ on a circle $C$.

\vspace{\abovedisplayskip}%
\noindent%
\emph{Doubly transitive action on $\bm{\DyadEnds(J_{c'})}$.}
The dyadic endpoints (the elements of $\DyadEnds(J_{c'})$) are the points in the grand orbit of the fixed point $\beta\in\Ends(J_{c'})$ (the point with external argument 0). By \cref{cor:equivariant_embedding_Julia_set}, these points are the images of $\DyadEnds(J_{m_{n-1}})$ under $i_{J_{m_{n-1}}}$. The Julia set $J_{m_{n-1}}$ is either a rabbit or a UFO and its dyadic endpoints form a countable dense subset of end points of the tree or dendrite of circles of $J_{m_{n-1}}$.

If $n-1>1$, denoting $c''=m_{n-2}\tune\dots\tune m_1$, by the induction assumption 
$\Homeo(J_{c'})$ is $ \U\left(\Sym(s'),\Homeo_2(J_{c''})\right)$ or  $ \K\left(\mathbf{Sym}(S'),\Homeo_2(J_{c''})\right).$

If $n-1=1$ then $J_{c'}$ is either an $s'$-rabbit or an $S'$-UFO and thus 
$\Homeo(J_{c'})$ is $ \U\left(\Sym(s'),\Aut(\Delta)\right)$ or 
$\K\left(\mathbf{Sym}(S'),\Aut(\Delta)\right).$

In any case, $\Homeo(J_{c'})$ is a universal or kaleidoscopic group with 2-transitive local actions. By \cref{prop:KD:generic} and \cref{prop:end-point:transitivity} acts transitively on triples $(p,q,D)$ where $p\neq q\in D$ and $D$ is a countable dense subset of the endpoints of the tree or dendrite of circles of $J_{c'}$. This implies that $\Homeo_2(J_{c'})$ acts doubly transitively on $\DyadEnds(J_{c'})$

\vspace{\abovedisplayskip}%
\noindent%
\emph{Definition of the group embedding $\bm{\Pi}$.}
The bijection $C\mapsto i_C(J_{c'})$ from circles of $J_{m_n}$ to copies of $J_{c'}$ in $J_c$ preserves the betweenness relation. Since $\Homeo(J_c)$ permutes the copies  of $J_{c'}$ and preserves betweenness, this gives a betweenness preserving action of $\Homeo(J_c)$ on the set of branch points of the dendrite or vertices of the tree of circles of $J_{m_n}$, depending on whether $J_{m_n}$ is a UFO or a rabbit. In the first case, this is the dendrite $D_{S\cup\{\infty\}}$ and in the second case this is the biregular tree $T_{s,\infty}$. Since the action preserves the betweenness relation, it extends to an action by homeomorphisms on $D_{S\cup\{\infty\}}$ or by automorphisms on $T_{s,\infty}$.

Let $\Pi\colon \Homeo(J_c)\to\Homeo(D_{S\cup\{\infty\}})$ or $\Homeo(J_c)\to\Aut(T_{p,\infty})$ denote the group homomorphism produced by this action. If $\Pi(h)$ is trivial for some $h\in\Homeo(J_c)$, then $h$ acts trivially on $J_c$ outside copies of $J_{c'}$, it stabilizes each such copy and fixes each dyadic endpoint. Since dyadic endpoints are dense in $J_{c'}$ (they are the image of the dyadic points in $S^1$ under the Carathéodory loop $S^1\to J_{c'}$), $h$ fixes pointwise each copy of $J_{c'}$. This proves faithfulness.

\vspace{\abovedisplayskip}%
\noindent%
\emph{Building the legal or kaleidoscoping coloring.}
Let $\Delta$ be the subset of cut points on the circle $C_0$ of $J_{m_n}$ that contains 0 in the Fatou component it encloses. This is a dense countable of this circle and we fix an arbitrary identification $\Delta\simeq[\infty]$ that we will use implicitly. The attaching map $a_{J_{c'},C_0}\colon\DyadEnds(J_{c'})\to \Delta$, which is a bijection, embeds $\Homeo_2(J_{c'})$ as a closed subgroup of $\Sym(\Delta)\simeq\Sym(\infty)$ via $h\mapsto a_{J_{c'},C_0}ha_{J_{c'},C_0}^{-1}$. Let $b_0$ be the branch point in $T_{s,\infty}$ or $D_{S\cup\{\infty\}}$ corresponding to $C_0$. Let $t_{b_0}\colon \hat{b_0}\to\Delta$ be the identification given the construction of $T_{s,\infty}$ or $D_{S\cup\{\infty\}}$. We define $\varphi_{b_0}=t_{b_0}$. Let $C$ be another circle of $J_{m_n}$ and $b$ the associated branch point in $T_{s,\infty}$ or $D_{S\cup\{\infty\}}$. Since $m_n$ is hyperbolic, this circle is eventually mapped to the periodic orbit that contains $C_0$. Let $k_C$ be the minimal $i$ such that $f_{m_n}^i(C)=C_0$. The map $f_{m_n}^{k_C}$ restricted to the cut points $\Delta_C$ of $C$ gives a bijection  from $\Delta_C$ to $\Delta$ (because for $i<k_C$ no $f_{m_n}^i(C)$ encloses the critical point). Let $t_b\colon \hat{b}\to \Delta_C$ be the identification between branches at $b$ and cut points on $C$. Let us define $\varphi_b=f_{m_n}^{k_C}\circ t_b\colon \hat{b}\to \Delta$.

If $b$ is a branch point in $D_{S\cup\{\infty\}}$ or a vertex in $T_{s,\infty}$ of finite order, we fix an arbitrary bijection $\varphi_b\colon \hat{b}\to[s]$ where $s$ is the order of $b$.

Since $\Sym(s)$ for $s$ finite and $\Homeo_2(J_{c'})$ are closed and 2-transitive permutation groups, \cref{lem:exist:legal:colorings,,lem:exist:kaleidoscopic:colorings} provide a legal or kaleidoscopic coloring $\kappa$ such that, for any branch point $b$ of infinite order in $T_{s,\infty}$ or $D_{S\cup\{\infty\}}$, we have $\kappa|_{\hat{b}}\circ\varphi_b^{-1}\in\Homeo_2(J_{c'})$.

\vspace{\abovedisplayskip}%
\noindent%
\emph{Images of the local actions.}
Let us recall that, with the coloring built above, $\Aut(T_{s,\infty})$ and $\Homeo(D_{S\cup\{\infty\}})$ are identified respectively with the groups $\U(\Sym(s),\Sym(\infty))$ and $\K(\mathbf{Sym}(S),\Sym(\infty))$. We want to prove that the image of $\Pi$ lies in a smaller universal or kaleidoscopic group where $\Sym(\infty)$ is replaced by $\Homeo_2(J_{c'})$. Intuitively, this comes from the fact that $\Homeo(J_c)$ permutes homeomorphically the copies of $J_{c'}$ mapping dyadic endpoints to dyadic endpoints. Let us prove that in detail.

For branch points or vertices of finite order $s$, the local action lies in $\Sym(s)$ and there is nothing to prove. Let $b$ be a branch point of infinite order and $g\in\Homeo(J_c)$. By definition, $\sigma_b(g)=\left(\kappa|_{\widehat{\Pi(g)b}}\right)^{-1}\circ\Pi(g)\circ\kappa|_{\hat{b}}$. Since $\kappa\circ\varphi_{b}^{-1}$ and $\kappa\circ\varphi_{\Pi(g)b}^{-1}$ belong to $\Homeo_2(J_{c'})$, to show that $\sigma_b(g)\in\Homeo_2(J_{c'})$, it suffices to prove that $\varphi_{\Pi(g)b}\circ\Pi(g)\circ\varphi_b^{-1}\in\Homeo_2(J_{c'})$.

The equivariance given by \cref{cor:equivariant_embedding_Julia_set} shows that, for any $C\in\Circles_{J_{m_n}}$,
\[i_{J_{m_n}}\circ \left(f_{m_n}^{k_C}\right)^{-1}=\left(f_c^{k_C}|_{\Delta}\right)^{-1}\circ i_{J_{m_n}}\]
on $\Ends_2(J_{c'})$ to $\Delta_C$. Moreover, the construction of the maps $t_b$ gives that 
\[t_{\Pi(g)b}\circ \Pi(g)\circ t_b^{-1}=\left(i_{J_{m_n}}|_{\Delta_{gC}}\right)^{-1}\circ g\circ i_{J_{m_n}}|_{\Delta_C}.\]

So, we have
\begin{align*}
\varphi_{\Pi(g)b}\circ\Pi(g)\circ\varphi_b^{-1}&=f_{m_n}^{k_{gC}}\circ t_{\Pi(g)b}\circ \Pi(g)\circ t_b^{-1}\circ \left(f_{m_n}^{k_C}\right)^{-1}\\
&=f_{m_n}^{k_{gC}}\circ \left(i_{J_{m_n}}|_{\Delta_C}\right)^{-1}\circ g\circ i_{J_{m_n}}\circ \left(f_{m_n}^{k_C}\right)^{-1}\\
&=i_{J_{m_n}}^{-1}\circ f_c^{k_{\Pi(g)C}}\circ g\circ \left(f_c^{k_C}\right)^{-1}\circ i_{J_{m_n}}.
\end{align*}

Since $f_c^{k_{\Pi(g)C}}\circ g\circ \left(f_c^{k_C}\right)^{-1}$ maps the copy $i_{C_0}(J_{c'})$ to itself homeomorphically preserving the image of $\DyadEnds(J_{c'})$, we have $\sigma_b(g)\in \Homeo_2(J_{c'})$.

\vspace{\abovedisplayskip}%
\noindent%
\emph{Surjectivity of $\bm{\Pi}$.}
Let us define an inverse map to $\Pi$ where $J_c=J_{m_n\tune c'}$ is identified with the topological model $T(J_{m_n},J_{c'})\subset \prod_{C\in\Circles_{J_{m_n}}}J_{c'}$.
For each $h$ in $\U(\Sym(p),\Homeo_2(J_{c'}))$ or $ \K(\mathbf{Sym}(S),\Homeo_2(J_{c'}))$, let $h_0$ denote the induced permutation of the set of branch points or vertices of infinite order.
Since the branch points of infinite order correspond to the circles of $J_{m_n}$, the permutation $h_0$ corresponds to an element of $\Sym\left(\Circles_{J_{m_n}}\right)$, so we take the liberty of writing $h_0(C)$ for any $C \in\Circles_{J_{m_n}}$.
Note that $(gh)_0 = g_0 h_0$.
Let us recall that $\sigma_b(h)\in\Homeo_2(J_{c'})$ is the local action at the branch point $b$ and it satisfies the cocycle relation
\begin{equation}\label{eq:cocycle}
\sigma_b(gh)=\sigma_{h_0b}(g)\sigma_b(h).
\end{equation}
For all $(y_C)\in T(J_{c_n},J_{c'})$ (recall \cref{def:tuning}), we set
\[H_h\left((y_C)\right)\coloneqq\left(\sigma_{h_0^{-1}(C)}(g)\left(y_{h_0^{-1}(C)}\right)\right).\]

This map $H_h$ is continuous because it is continuous on each coordinate, since $\sigma_{h_0^{-1}(C)}(h)$ is a homeomorphism of $J_{c'}$.

The map $H\colon h \mapsto H_h$ is a group homomorphism, as verified by the following computation:
\begin{gather*}
H_{gh}\left(y_C\right)=
\left(\sigma_{h_0^{-1}g_0^{-1}(C)}(gh)\left(y_{h_0^{-1}g_0^{-1}(C)}\right)\right)\overset{(\ref{eq:cocycle})}{=}
\\
\left(\sigma_{h_0\left(h_0^{-1}g_0^{-1}(C)\right)}(g)\sigma_{h_0^{-1}g_0^{-1}(C)}(h)\left(y_{h_0^{-1}g_0^{-1}(C)}\right)\right)=
\\
H_g\left(\sigma_{h_0^{-1}(C)}(h)\left(y_{h_0^{-1}(C)}\right)\right)=
H_g H_h\left(y_C\right).
\end{gather*}
It is clear that the identity of $\U(\Sym(p),\Homeo_2(J_{c'}))$ or $ \K(\mathbf{Sym}(S),\Homeo_2(J_{c'}))$ is mapped to the identical map on $T(J_{m_n},J_{c'})$, so $H_{h^{-1}}=(H_h)^{-1}$ and thus the map $h\mapsto H_h$ is bijective and so a group isomorphism. 

In order to show that $h \mapsto H_h$ and $\Pi$ are one the inverse of the other, it suffices to prove that, for all branch point $b$ of infinite order, we have $\Pi(H_h)(b)=h(b)$. Let us denote by $C_b\in J_{m_n}$ the circle corresponding to $b\in T_{s,\infty}$ or $D_{S\cup\{\infty\}}$. For all $g\in\Homeo_2(J_{c})$, we have $C_{\Pi(g)b}=gC_b$ and, using the identification between the set of copies of $J_{c'}$ and $\Circles_{J_{m_n}}$, we have that for all circles $C$ and $h\in\U(\Sym(p),\Homeo_2(J_{c'}))$ or $ \K(\mathbf{Sym}(S),\Homeo_2(J_{c'}))$, $H_hC_b=C_{h_0b}$. So
\[C_{\Pi(H_h)b}=H_h(C_b)=h_0C_b=C_{hb}\]
and thus $\Pi(H_h)=h$.

\vspace{\abovedisplayskip}%
\noindent%
\emph{Bicontinuity of $\bm{\Pi}$.}
So far we have proved that $\Pi$ is an isomorphism of abstract groups.
It is also a homeomorphism of Polish groups by \cref{prop:unique:polish:topology}, because $\Homeo(J_c)$ and $\U(\Sym(s),\Homeo_2(J_{c'}))$ or $ \K(\mathbf{Sym}(S),\Homeo_2(J_{c'}))$ are all Polish groups and we have shown that the local actions are $2$-transitive.
\end{proof}

\begin{corollary}
\label{cor:non-archimedean:polish}
For all $c\in\CM^*$, the topological group $\Homeo(J_c)$ is a non-Archimedean Polish group.
\end{corollary}

\begin{corollary}
\label{cor:oligomorphic}
Let $c=m_n \tune\dots\tune m_1$ be a minimalist decomposition.
Then the following statements are equivalent.
\begin{enumerate}
    \item The group $\Homeo(J_c)$ is oligomorphic.
    \item The action of $\Homeo(J_c)$ on the set of circles of $J_c$ is oligomorphic.
    \item For all $i=1,\dots,n$, the parameter $m_i$ is primitive.
\end{enumerate}
\end{corollary}

\begin{corollary}
\label{cor:simplicity}
Let $c\in\CM$ with minimalist decomposition $m_n \tune\dots\tune m_1$. Then $\Homeo(J_c)$ is simple if and only if $J_{m_n}$ is not a basilica. If it is not simple, its commutator subgroup is an index-$2$ simple subgroup.
\end{corollary}

\begin{proof}
By \cref{thm:identifications_groups}, either $\Homeo(J_c)$ is a kaleidoscopic group, and thus simple by \cref{prop:simple_kaleidoscopic_groups}, or it is a universal group $\U(\Sym(s),\Homeo_2(J_{c'}))$.

In the case of a universal group, let us first assume that $s \geq 3$.
The group $\Sym(s)$ is generated by its point stabilizers when $s \geq 3$.
The group $\Homeo_2(J_{c'})$ too is generated by its point stabilizers because it is $2$-transitive, as shown in the section building the legal or kaleidoscopic coloring in the proof of \cref{thm:identifications_groups}.
The group $\Sym(s)$ is transitive, so \cite[Theorem 23]{biregular} applies and shows that $\Homeo(J_c)$ is simple.

Assume now that $s=2$.
The group $\Sym(2)$ is abelian and acts freely on $[2]$. We can thus apply \cref{cor:commutator:subgroup} and conclude that the commutator subgroup of $\Homeo(J_c)$ is simple, has index $2$ and coincides with $\U(1,\Homeo_2(J_{c'}))$.
\end{proof}

We are also finally able to prove the converse of \cref{thm:equivalent:non:rewritable}.

\begin{theorem}\label{thm:tuning_minimalist_decompositions}
Let $c,c'\in\CM^*$ with minimalist decompositions $c=m_n\tune\dots\tune m_1$ and $c'=m'_n\tune\dots\tune m'_1$. If for all $i$, $c_i$ is equivalent to $c_i'$, then $c$ is equivalent to $c'$.
\end{theorem}

\begin{proof}
We prove this by induction on $n$.
The base case $n=1$ is clear, so let us assume the result holds for $n-1$. As shown in the proof of \cref{thm:identifications_groups}, $\Homeo(J_{c_{n-1}\tune\dots\tune c_1})$ acts transitively on triples $(d_1,d_2,D)$ where $d_1\neq d_2\in D$ and $D$ is a countable dense subset of $\Ends(J_{c_{n-1}\tune\dots\tune c_1})$.
By \cref{thm:abstract_tuning}, we know that $J_c\simeq T(J_{c_n},J_{c_{n-1}\tune\dots\tune c_1})$, and $J_c\simeq T(J_{c'_n},J_{c'_{n-1}\tune\dots\tune c'_1})$, so we can conclude by \cref{prop:homeomorphism_abstract_tuning}. 
\end{proof}

\begin{appendices}

\section{Tuning of Julia sets and their Hubbard trees}
\label{app:douady_tuning_theorem}

\subsection{Definition of tuning}

In this section we gather the needed material about the tuning technic of Julia sets introduced by Douady and Hubbard in \cite{Douady-Hubbard-1985}. Some results have already published proofs but some others appeared unproved. We include proofs for the sake of completeness.

\begin{figure}
    \centering
    \includegraphics[width=\textwidth]{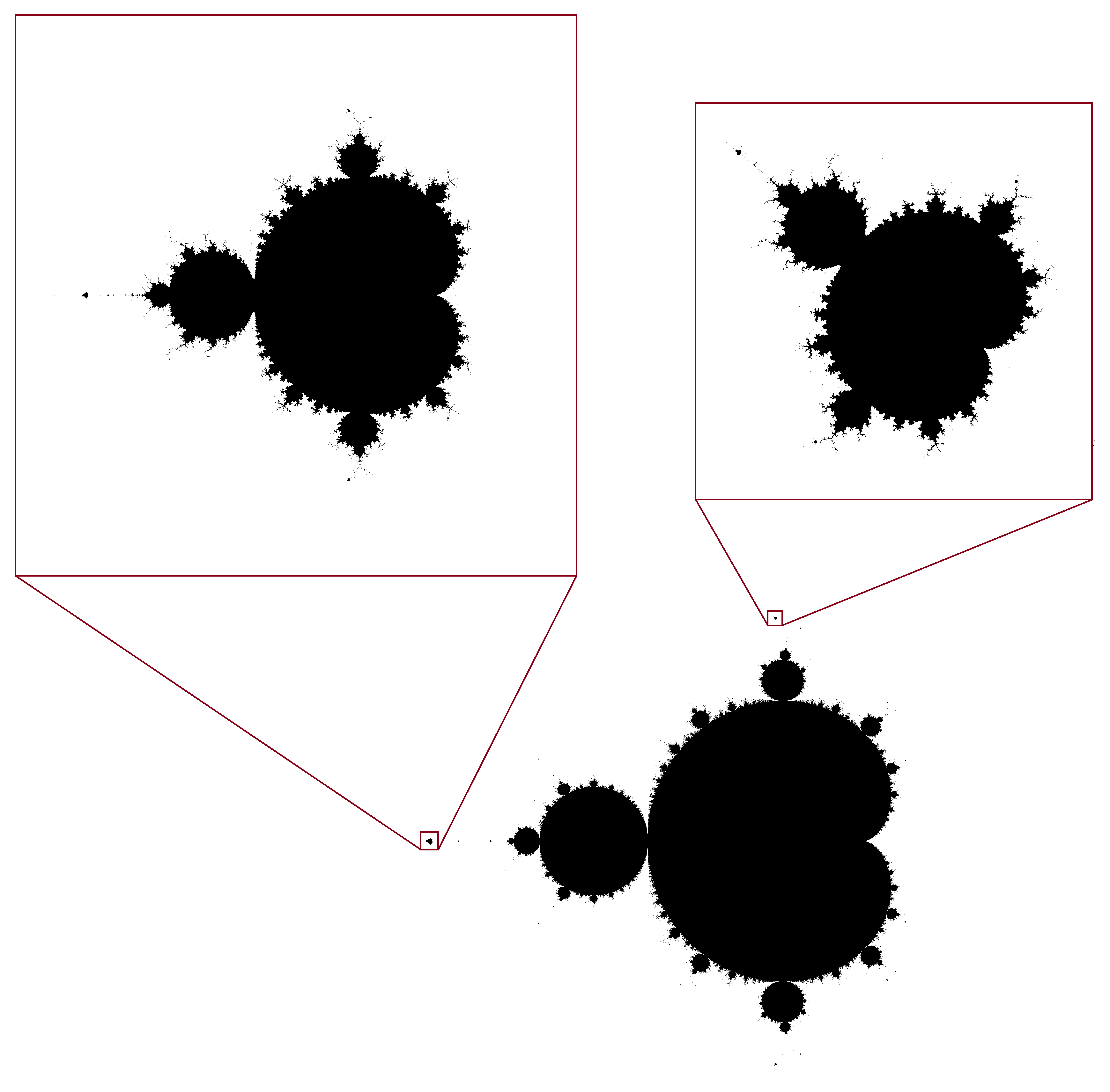}
    \caption{The Mandelbrot set and two copies in itself.}
    \label{fig:mandelbrot_small_copy}
\end{figure}

The tuning theorem recalled below was a formal explanation of the visual observation that one sees ``copies'' of the Mandelbrot set inside itself, as portrayed for example in \cref{fig:mandelbrot_small_copy}.

Let us recall that for $c\in\C$, we denote by $f_c$ the quadratic polynomial map $z\mapsto z^2+c$. A \emph{quadratic-like map} is a proper holomorphic map $f\colon U\to V$ of order $2$ where $U,V$ are open topological disks in $\C$ such that $\overline{U}\subset V$. Its \emph{filled Julia set} is $K_f=\cap_{n}f^{-n}(U)$ and its \emph{Julia set} is $J_f=\partial K_f$. Two quadratic-like maps $f_i\colon U_i\to V_i$ are \emph{hybrid equivalent} if there is a quasi-conformal map (thus in particular a homeomorphism) $\varphi\colon V_1\to V_2$ such that $\frac{\partial \varphi}{\partial\overline{z}}=0$ almost surely on $K_{f_1}$ conjugating $f_1$ and $f_2$.
 
\begin{theorem}[Douady-Hubbard tuning theorem]
Let $W$ be a hyperbolic component of the Mandelbrot set with center $c_0$, root $r$ and period $k$.

There is a neighborhood $\Lambda$ of $\overline{W}$ (or $\overline{W}\setminus\{r\}$ if $W$ is primitive) such that for any $c\in\Lambda$ there are open sets $U_c,V_c$ such that $(f_c^k,U_c,V_c)$ is quadratic-like, hybrid equivalent to $f_{\chi(c)}$ where $\chi\colon\Lambda\to\C$ is a continuous map such that the restriction of $\chi$ to $\M_{c_0}=\chi^{-1}(\M)$ is a homeomorphism onto $\M$ (onto $\M\setminus\{1/4\}$ if $W$ is primitive).
\end{theorem}

The inverse of the map $\chi\colon \M_{c_0} \to \M$ is denoted
\begin{align*}
\begin{matrix}
\M&\to&\M_{c_0}\\
s&\mapsto& c_0\tune s
\end{matrix}
\end{align*}

This reads as ``$c_0$ tuned by $s$'' and the subset $\M_{c_0}$ is called the \emph{copy of} $\M$ associated to $W$ (or to its center $c_0)$. With these notations, the correspondence between $c$ and $s$ is $c=c_0\tune s$.

\begin{lemma}\label{lem:Haissinsky}
The tuning map $s\mapsto c_0\tune s$ maps hyperbolic components homeomorphically to hyperbolic components, roots to roots and centers to centers.
\end{lemma}   

\begin{proof}
Hyperbolic parameters $c$ in the Mandelbrot set are characterized by the fact that $f_c$ has a periodic attracting cycle (which is a topological invariant, see for example \cite[\S8]{Milnor}). The point $c$ is moreover a center if the periodic cycle contains the critical point and thus the map $f_c$ is not injective on any neighborhood of the cycle. These characterizations are invariant under topological conjugation and thus tuning maps hyperbolic components to hyperbolic components preserving the centers.

Parabolic cycles are characterized by the existence of attracting petals  for $f_c^k$ (where $k$ is the period of the cycle). See for example \cite[\S10]{Milnor}. Those are topological invariants. So tuning maps parabolic points to parabolic points and in particular roots to roots, which are parabolic points with a unique attracting petal.
\end{proof}

The next proposition is part of an unproved statement by Milnor in \cite{Milnor-1989} preceded by the following comment: \textit{``The following facts are surely true, although I'm not aware of any published proof.''}
McMullen gave a counter-example to the first part of the statement (see p. 40 of \cite{milnor1992localconnectivityjuliasets} which is an online version of \cite{Milnor-1989} with errata). So, we will provide a full proof of the fact we are interested in.
    
Let $\CM$ be the collection of centers of hyperbolic components of the Mandelbrot set and $\CM^*=\CM\setminus\{0\}$. We say that a center $c\in\CM^*$ is \emph{irreducible} (Milnor says \textit{indecomposable}) when $c=c_1\tune c_2$ implies $c_1=0$ or $c_2=0$. Let us recall that a monoid is a set equipped with an associative binary operation and an identity element. It is, moreover, free if any non-identity element can be written as a finite product of irreducible elements in a unique way.

\begin{proposition}
\label{prop:CM:free}
The pair $(\CM,\tune)$ is a free monoid with identity element $0$.
\end{proposition}

\begin{proof}
First, if $c_1,c_2$ are centers of hyperbolic components, so is $c_1\tune c_2$. So tuning is a binary operation on $\CM$.

\vspace{\abovedisplayskip}%
\noindent%
\emph{Associativity.}
To prove associativity we use the algorithm described in \cite[\S 7]{Douady-86} that gives the dyadic expansion of the external arguments of the roots of the components of  $(c_1\tune c_2)\tune c_3$ and $c_1\tune (c_2\tune c_3)$. The arguments are the same, so the components are the same and thus $(c_1\tune c_2)\tune c_3=c_1\tune (c_2\tune c_3)$. We refer to \cite{Douady-86} for the background on external rays and arguments of roots of hyperbolic components.

More precisely, let $c_1,c_2,c_3\in\CM$ and $r_i$ the roots of the components of the $c_i$'s.
Let $.\overline{u_1^0\dots u_l^0}$ and $.\overline{u_1^1\dots u_l^1}$ be the (periodic) dyadic expansions of the two external arguments of $r_1$, $.\overline{v_1^0\dots v_m^0}$ and $.\overline{v_1^1\dots v_m^1}$ be the dyadic expansion of the two arguments of $r_2$ and finally, let $.\overline{w_1^0\dots w_n^0}$ and $.\overline{w_1^1\dots w_n^1}$ be the dyadic expansion of the two arguments of $r_3$. Then the algorithm given in  \cite[\S 7]{Douady-86} to compute the two arguments of $(c_1\tune c_2)\tune r_3$ and $c_1\tune( c_2\tune r_3)$ leads to the same dyadic expansions for the two external arguments:
\[.\overline{u_1^{v_1^{w_1^0}}\dots u_i^{v_j^{w_k^0}} \dots u_l^{v_m^{w_n^0}}}\]
and
\[.\overline{u_1^{v_1^{w_1^1}}\dots u_i^{v_j^{w_k^1}} \dots u_l^{v_m^{w_n^1}}},\]
where $(i,j,k)$ increases like an odometer, in the following way: the successor of $(i,j,k)$ is  $(i+1,j,k)$ except if $i=n$, in which case, the successor is $(1,j+1,k)$, except if $j=m$, in which case, it is $(1,1,k+1)$. So the two points $(c_1\tune c_2)\tune r_3$ and $c_1\tune( c_2\tune r_3)$ are the same. The tuning process maps hyperbolic components to hyperbolic components, the root of a component to the root of the image of the component and center to center, so we have that $(c_1\tune c_2)\tune c_3=c_1\tune( c_2\tune c_3)$.

\vspace{\abovedisplayskip}%
\noindent%
\emph{Existence of irreducible decompositions.}
If $c\in\CM$ and $c\neq 0$ then $0$ is periodic for $f_c$ with period $p$ at least $2$. Moreover if $c_1,c_2\in\CM$ with associated period $p_1,p_2$ then $c=c_1\tune c_2$ has associated period $p_1p_2$ (because $0$ is $p_2$-periodic for $f_c^{p_1}$). In particular if $c\in\CM$ can be written $c=c_1\tune\dots\tune c_n$ with $c_i\in\CM^*$ then $n\leq\log_{2}(p)$. Then any $c\in \CM^*$ is a finite product of irreducible centers.

\vspace{\abovedisplayskip}%
\noindent%
\emph{Uniqueness of irreducible decompositions.}
Since for any $c\in\CM$, $s\mapsto c\tune s$ is injective, it suffices to prove that if $c_1\tune c_2=c_1'\tune c'_2$ where $c_1$ and $c_1'$ are irreducible then $c_1=c'_1.$ Let $c=c_1\tune c_2=c_1'\tune c'_2$ with $c_1,c_1'$ irreducible. Let $r_1,r_1'$ be the roots of the hyperbolic components containing $c_1$ and $c_1'$. Since $c$ belongs to the wake of $r_1$ and the wake of $r_1'$ then one is included in the other. Assume that $r_1'$ is in the wake of $r_1$. The image of $\M$ by $s\mapsto c_1\tune s$ is connected. Since the union of the external rays to $r_1'$ disconnects the wake of $r_1'$ to the rest of the complex plane, $c$ belongs to this wake but not $c_1$, necessarily $r_1'$ belongs to $c_1\tune\M$ and thus $c_1'$ as well. In particular $c_1'$ can be written $c_1\tune c$ for some $c\in\CM$. By irreducibility of $c_1'$, we have $c_1=c_1'$, as needed.
\end{proof}

\begin{figure}\centering
    \includegraphics[width=\textwidth]{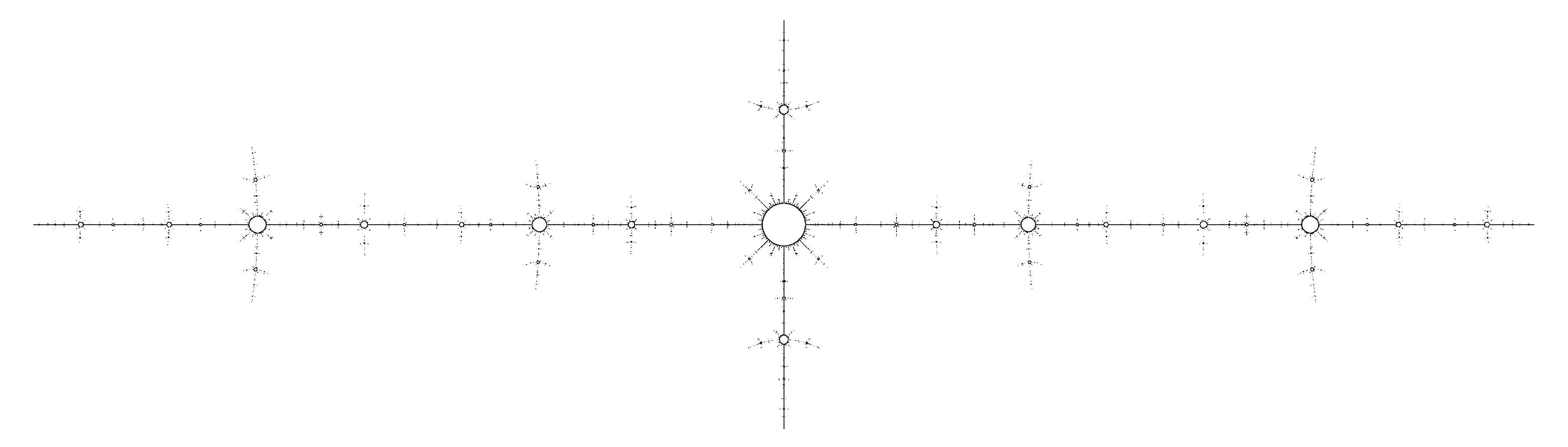}
    \caption{The Basilica tuned by the Airplane ($c\simeq-1,6255$).}
    \label{fig:B:by:A}
\end{figure}

\begin{figure}\centering
    \includegraphics[width=.8\textwidth]{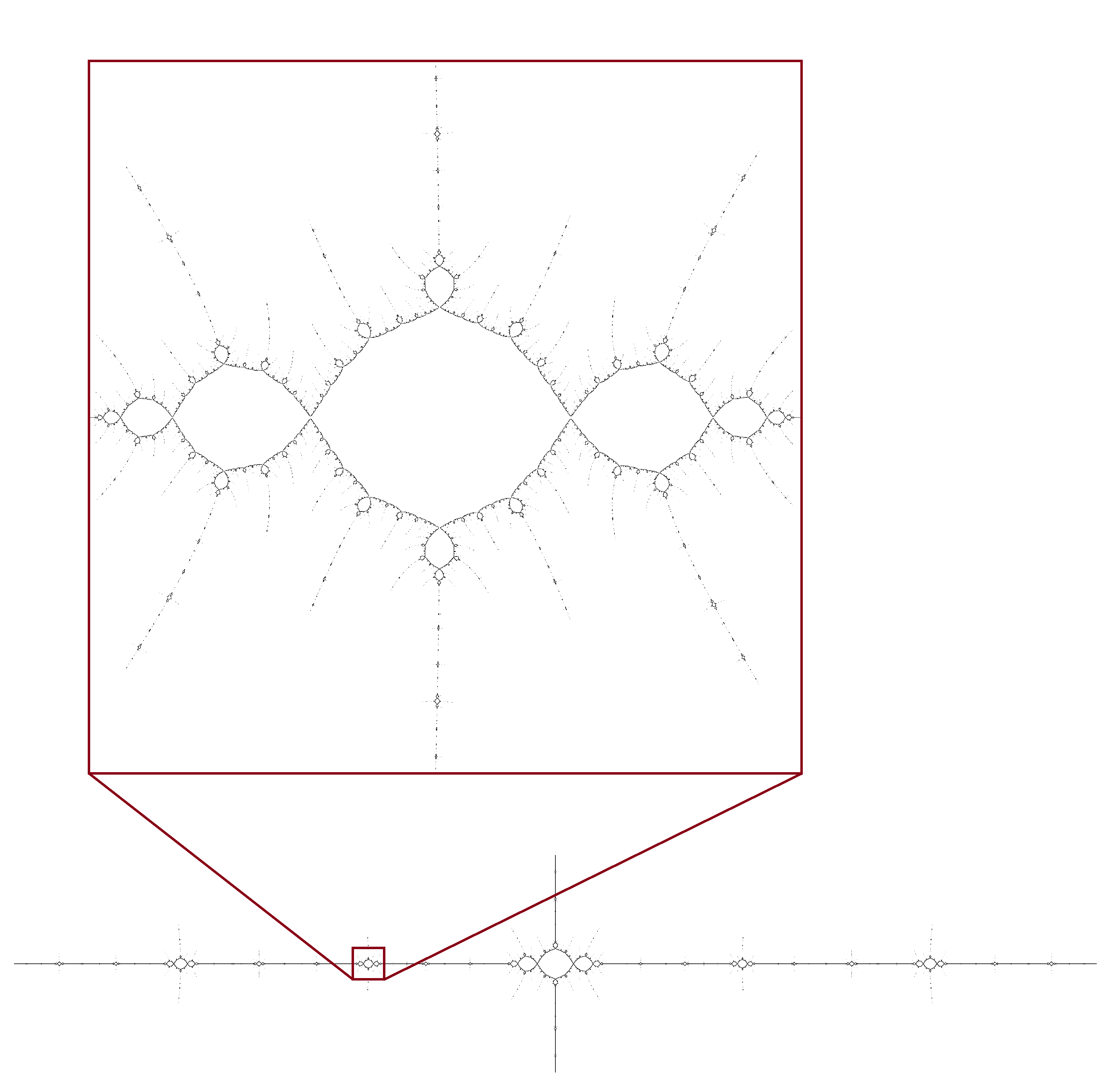}
    \caption{The Airplane tuned by the Basilica ($c\simeq-1,7729$) and a zoom on a copy of the Basilica.}
    \label{fig:A:by:B}
\end{figure}

\begin{remark}
The tuning operation is associative but not commutative as it is shown in \cref{fig:B:by:A} and \cref{fig:A:by:B}.
\end{remark}

\subsection{A topological model for tuning}\label{sec:abstract_topological_model}

In this section, we describe a topological model for tuning of hyperbolic Julia sets and prove that it is really homeomorphic to the tuned Julia set. Haïssinsky already defined a topological model for tuning in \cite[\S 5]{Haissinsky}. Compared to the Ha\"issinsky model, ours is a bit simpler, at the cost of more restricted hypotheses that are nevertheless satisfied by hyperbolic quadratic Julia sets. Moreover our model fixes a problem in Ha\"issinsky's definition: endpoints in the tuned Julia set cannot be recovered by his definition. Our identification result \cref{thm:abstract_tuning} between this model and the genuine tuning of Julia sets relies on the ideas developed by Haïssinsky, in particular his puzzles.

\begin{setup}\label{setup:K}
Let $K$ be a locally connected and connected compact subset of $\C$ such that $\C\setminus K$ is connected. We denote by $I$ its topological boundary and we make the following supplementary assumptions:
\begin{enumerate}
    \item The set of circles of $I$ is arcwise dense, i.e., for any two distinct points and any arc between them, there is an open subarc contained in a circle of $I$.
    \item For each circle $C$ of $I$, the collection of cut points of $I$ contained in $C$ is countable and dense in $C$.
\end{enumerate}
\end{setup}

Let $\Circles_I$ be the collection of circles in $I$. We define
\[
\begin{matrix}
i\colon &I&\to& \prod_{C\in\Circles_I}C\\
&x&\mapsto& p_C(x)
\end{matrix}
\]
where $p_C\colon I\to C$ is the projection to $C$ (see
\cite[Proposition 2.4]{Douady-Hubbard-English}). This map is continuous because projections to circles are so. Projections are so that, for any $x,y\in I$, for any arc $A$ between these points and for any circle $C$ of $I$, the intersection $C\cap A$ is empty, an arc with extremities $p_C(x)$ and $p_C(y)$ or a point when these projections coincide. The first point in \cref{setup:K} implies that the map $i$ is, moreover, injective. As a consequence of compactness, $I$ is homeomorphic to its image in $\prod_{C\in\Circles_I}C$.

\begin{lemma}
For any two distinct circles $C,C'\in\Circles_I$, $p_C(C')$ is a cut point of $I$. Moreover, for any cut point $x$ of $I$ on some circle $C$, there is another circle $C'$ such that $x=p_{C}(C')$
\end{lemma}

\begin{proof}
This follows from the facts that the projection to a circle $C$ is locally constant on the complement of $C$ (see %
\cite[Proposition 2.4]{Douady-Hubbard-English}%
) and that circles are connected.

Moreover, $p_C(C')$ is a cut point, since $C'$ and $C\setminus\{p_C(C')\}$ lie in distinct components of $I\setminus\{p_C(C')\}$.

Let $x\in I$ be some cut point on a circle $C$. Let $U$ be connected component of $I\setminus\{x\}$ not containing $C\setminus\{x\}$. Since $I$ is arcwise connected, $U$ contains at least two points and an arc between them. This arc meets non trivially some circle $C'$ and this (except possibly the point $x$) lies in $U$ and thus $p_C(C')=x$.
\end{proof}

The following proposition allows us to characterize $J_c$ in the product of its circles. It gives a more combinatorial nature to $I$ and is reminiscent of convex orders on trees and dendrites, for example used in \cite{Duc20}.

\begin{proposition}\label{prop:caracterization_by_circles}
Let $y=(y_C)\in\prod_{C\in\Circles_I}C$. Then $y$ belongs to $i(I)$ if and only if for any two distinct circles $C,C'$, one has $y_C=p_C(C')$ or $y_{C'}=p_{C'}(C)$.
\end{proposition}

\begin{proof}
Let $x\in I$, $y=i(x)$ and $C,C'$ distinct circles in $I$. These circles are boundaries of disks $D,D'$ in $K$. Fix centers $c,c'$ for $D,D'$ and consider the legal convex hull of $x,c,c'$ (see %
\cite[Proposition 2.4]{Douady-Hubbard-English}).
By Proposition 7 in this reference, this convex hull is a tripod. If it is not  or if $x$ is between $c,c'$, then $y_C=p_C(C')$ and  $y_{C'}=p_{C'}(C)$; otherwise $c$ is between $x$ and $c'$, so $y_C=p_C(C')$ (mutatis mutandis if $c'$ is between $x$ and $c$).

Conversely, assume that $y$ satisfies the condition. If for some $C_0$, $y_{C_0}$ is not equal to a cut point of $I$ then it is the unique such $C_0$ and $y=i(y_{C_0})$ since the condition implies that for any other circle $C'$, $y_{C'}=p_{C'}(C_0)$.

Assume that all $y_C$ are cut points. Then, for each $C\in\Circles_I$, let $E_C$ be the union of the closures of the connected components of $I\setminus C$ that contain $y_C$ and let $E^f_C$ be the union of the closures of the connected components in $K$ (from \cref{setup:K}) of $K\setminus D$ that contain $y_C$, where $\partial D=C$. That is, $E^f_C$ is the filled version of $E_C$.

The $E_{C}$'s have the finite intersection property.  More precisely, for $C_1,\dots, C_n\in \Circles_I$, let $T$ the legal convex hull of $\{y_{C_1},\dots,y_{C_n}\}$ in $K$. Each  $E^f_{C_i}$ is a legally convex subset of $K$ that includes $y_{C_i}$ and thus $E^f_{C_i}\cap T$ is a non-empty convex subset of the topological tree $T$. We claim that $\bigcap_{i=1}^n (E^f_{C_i}\cap T)\neq\emptyset$. Thanks to Carathéodory's theorem for trees, it suffices to prove that $\bigcap_{i=1}^n (E^f_{C_i}\cap T)\neq\emptyset$ for $n=2$, which is true because $E^f_C\cap E^f_{C'}$ contains $y_C$ as soon as $y_C=p_C(C')$. So $\bigcap_{i=1}^n E^f_{C_i}\neq\emptyset$. Choose $x$ in this intersection, if $x$ belongs to the interior of some disk $D$ then the legal arc $[y_{C_1},x]$ meets $\partial D$ at a point which belongs to $\bigcap_{i=1}^n E_{C_i}$, which is thus non-empty.
By compactness, $\bigcap_{C\in\Circles_I}E_C$ is non empty. Take $x$ in this intersection, we have $y=i(x)$.
\end{proof}

\begin{setup}\label{setup:J}
We assume that $I$ is as in \cref{setup:K} and, for each $C\in\Circles_I$, we fix $d_C\colon\CP(C)\to\Delta$ a map from points in $C$ that are cut points of $I$, to the dyadic numbers $\Delta\subset S^1$ which preserves the separation relation.

Let $L$ be another locally connected and connected compact subset of $\C$ such that $\C\setminus L$ is connected and let $J=\partial L$ be its boundary. In particular, the Carathéodory loop $S^1\to J$ is well-defined (see \cite[Chapter 3, Section 2]{Douady-Hubbard-English}) and we let $e_J\colon \Delta\to J$ be its restriction on $\Delta$.
We moreover assume that the image of dyadic points are endpoints, i.e. non-cut points that do not belong to circles in $J$. 
\end{setup}

For the remainder of this subsection, we assume that $I,I'$, $J,J'$, $e_J,e_{J'}$ and  $d^I,d^{I'}$ are as in \cref{setup:J}.

When $e_J$ is fixed, we call \emph{dyadic end-points} of $J$ the images of the dyadic points in $S^1$ under $e_J$ and we denote their collection by $\DyadEnds(J)$. We also write $a_{J,C}=e_J\circ d_C$, which is the \emph{attaching map} from cut points on the circle $C$ to dyadic endpoints of $J$. Set $a=(a_{J,C})_{C\in\Circles_I}$.

\begin{definition}\label{def:tuning}
The \emph{topological model} $T(I,J)$ of tuning $I$ by $J$ is the collection of those points $y$ of $J^{\Circles_I}$ such that, for all $C,C'$ distinct in $\Circles_I$, one has $y_C=a_{J,C}(p_C(C'))$ or $y_{C'}=a_{J,C'}(p_{C'}(C))$.
\end{definition}

The dependence of this definition on the attaching maps $(a_{J,C})_{C\in\Circles_I}$ is explained below in \cref{lem:homeo_abstract_tuning}.

The condition defining the topological model for tuning as a subspace of a product of compact spaces is a closed condition, so $T(I,J)$ is a compact metrizable space.

We emphasize that, even if it is not explicit in the notation $T(I,J)$, the construction does depend on the identifications $d_C$ of cut points on circles of $I$ with dyadic points and on the Carathéodory loop $e_J$ of $J$. If we want to make the dependence more explicit, we write $T_{d,e_J}(I,J)$ where $d=\left(d_C\right)_{C\in\Circles_J}$.

Let $\CCP(I)$ be the set of circular cut points of I (i.e., the cut points of $I$ that belong to some circle). We say that a bijection $f:\CCP(I)\to \CCP(I')$ \emph{preserves circles} if
\begin{itemize}
    \item for each $C\in\Circles_I$, there is $C'\in\Circles_{I'}$ such that for all $x\in\CCP(I)$, $x\in C\iff f(x)\in C'$. In this case, we write $C'=f(C)$,
    \item for all $C_1,C_2\in\Circles_I$, $f(p_{C_1}(C_2))=p_{f(C_1)}(f(C_2))$.
\end{itemize}
For example, if $f$ is a homeomorphism between $I$ and $I'$, $f$ induces a bijection between $\CCP(I)$ and $\CCP(I')$ that preserves circles.

\begin{lemma}\label{lem:homeo_abstract_tuning}
Assume that there is a bijection $f:\CCP(I)\to \CCP(I')$ preserving circles and that, for each circle $C\in\Circles_I$, there is $h_C\in\Homeo (J,J')$ such that
\begin{equation}\label{eq:compatibility_homeo_tuning}
    e_{J'}\circ d^{I'}_{f(C)}\circ f|_{\CP(C)}=h_{C}\circ e_J\circ d^I_C.
\end{equation}
Then there is a homeomorphism $T_{d^I,e_J}(I,J)\to T_{d^{I'},e_{J'}}(I',J')$.
\end{lemma}

\begin{proof}
For $y\in T_{d,e_J}(I,J)$, let us define $H((y_C))=(h_{f^{-1}(C')}(y_{f^{-1}(C')}))_{C'\in\Circles_I'}$. Set $y'=H(y)$. Then, for any two distinct circles $C_1, C_2$ of $I$, if $$y_{C_1}=e_J(d_{C_1}(p_{C_1}(C_2)))$$ then for $C'_i=f(C_i)$, with $i=1,2$, we have:
\begin{align*}
    y'_{C'_1}&=h_{C_1}(y_{C_1})\\
    &=h_{C_1}(e_J(d_{C_1}(p_{C_1}(C_2))\\
    &=e_{J'}(d'_{C'_1}(f(p_{C_1}(C_2))))\\
    &=e_{J'}(d'_{C'_1}(p_{C'_1}(C'_2)))
\end{align*}
which shows that $H$ is a well-defined bijection (with inverse given by $(y'_{C'})\mapsto(h^{-1}_C(y'_{f(C)}))_{C\in\Circles_I}$). Moreover, $H$ is readily seen to be continuous since, for a fixed $C'_0\in\Circles_{I'}$, the map $(y_C)\mapsto y'_{C'_0}$ is continuous, which follows from the continuity of $h_{C_0}$.
\end{proof}

\begin{proposition}\label{prop:homeomorphism_abstract_tuning}
Assume that $I, I'$ are homeomorphic rabbits or UFOs, that $J,J'$ are homeomorphic and that $\Homeo(J)$ acts transitively on triples $(d_1,d_2,D)$ where $d_1\neq d_2\in D$ and $D$ is a countable dense subset of $\Ends(J)$. Then $T(I,J)$ and $T(I',J')$ are homeomorphic.
\end{proposition}

\begin{proof} The goal is to build a bijective circles-preserving map $f$ from $\CCP(I)$ to itself, a collection of homeomorphisms $h_C\in\Homeo(J,J')$ satisfying \cref{eq:compatibility_homeo_tuning} and finally apply \cref{lem:homeo_abstract_tuning}. 

\vspace{\abovedisplayskip}%
\noindent%
\emph{Case where $\bm{I}, \bm{I'}$ are $\bm{s}$-rabbits.}
Since $I$ and $I'$ are homeomorphic $s$-rabbits, their trees of circles are the biregular tree $T_{s,\infty}$ where vertices of order $s$ correspond to cut points and vertices of infinite order correspond to circles. 

Let us choose base circles $C_0, C_0'$ of $I$ and $I'$, respectively. There is a homeomorphism $h_{C_0}\colon J\to J'$ mapping $\DyadEnds(J)$ bijectively to $\DyadEnds(J')$. We define $f|_{\CP(C_0)}\colon \CP(C_0)\to\CP(C'_0)$ as 
$${d'}_{C_0'}^{-1}\circ e^{-1}_{J'}\circ h_{C_0}\circ e_J\circ d_{C_0}.$$

Assume that $f$ has been defined on all circles at distance at most $2n$
from $C_0$ in $T_{s,\infty}$. Let $C$ be a circle at distance $2n$ from $C_0$ and $d\in \CP(C)$ that is not the projection of $C_0$ on $C$. There are $s-1$ circles $C_1,\dots,C_{s-1}$ attached at $d$ at distance $2(n+1)$ from $C_0$. There are also $s-1$ circles $C'_1,\dots,C'_{s-1}$ attached at $f(d)$ at distance $2(n+1)$ from $C'_0$. For each $i$, we choose a homeomorphism $h_{C_i}\colon J\to J'$ mapping $\DyadEnds(J)$ bijectively to $\DyadEnds(J')$ such that 
\[d^{-1}_{C_i'}(e_{J'}^{-1}(h_{C_i}(e_J(d_{C_i}(d)))))=f(d)\]
and we define $f|_{C_i}$ as $d^{-1}_{C_i'}\circ e_{J'}^{-1}\circ h_{C_i}\circ e_J\circ d_{C_i}$.

By induction, $f$ is a well-defined  bijection from $\CCP(I)$ to $\CCP(I')$, that preserves circles, since it comes from a tree automorphism and satisfies \cref{eq:compatibility_homeo_tuning} for all $C\in\Circles_I$.

\vspace{\abovedisplayskip}%
\noindent%
\emph{Case where $\bm{I}, \bm{I'}$ are UFOs.}
Since $I,I'$ are homeomorphic $S$-UFOs, their dendrites of circles $D,D'$ are both Wa\.zewski dendrites $D_{S\cup\{\infty\}}$. Let us denote $\pi\colon I\to D$ and $\pi'\colon I'\to D'$ the respective quotient maps. 

The points of infinite order in $D,D'$ correspond to circles in $I,I'$ and, if $d,d'$ are cut points in  circle $C\in\Circles_I, C'\in\Circles_{I'}$, then $\pi(p_C^{-1}(\{d\})), \pi(p_{C'}^{-1}(\{d'\}))$ are closures of branches at $\pi(C), \pi(C')$.

Let $(a_n),(b_n)$ be enumerations of the branch points of $D$ and $D'$. We set $C_0,C_0'$ to be the images of $a_0, b_0$ under $\pi,\pi'$. 
Using back-and-forth techniques, we will construct sequences $A_i, B_i,\gamma_i$ for $i\in\N$ such that the following conditions hold.
\begin{enumerate}
    \item $A_i$ (resp. $B_i$) is a finite center-closed subset of $D$ (resp. $D'$) such that $a_0,\dots,a_i\in A_i$ (resp. $b_0,\dots, b_i\in B_i$).
    \item For any $i\in\N$, $A_i\subseteq A_{i+1}$ and $B_i\subseteq B_{i+1}$ and the restriction of $\gamma_{i+1}$ to $A_i$ coincides with $\gamma_i$.
    \item The map $\gamma_i\colon A_i\to B_i$ is a bijection that preserves betweenness and orders of points.
    \item\label{item:point_5} For any $C\in\Circles_I$ with $x=\pi(C)\in A_i$ and $C'\in\Circles_{I'}$ with $\gamma_i(x)=\pi'(C')$, there is a homeomorphism $h_{C'}\colon J\to J'$ mapping $\Ends_2(J)$ bijectively to $\Ends_2(J')$ such that, if $B$ is a branch at $x$, $d=p_C(\pi^{-1}(B))\in\CP(C)$ and  $d'=p_{C'}(\pi'^{-1}(\gamma_i(B)))\in\CP(C')$, then
    $$e_{J'}(d_{C'}(d'))=h_{C}(e_J(d_C(d))).$$
\end{enumerate}

Assume such sequences have been constructed. For any branch point $x$ of $D$, we define $\gamma(x)$ to be $\gamma_i(x)$ for $i$ large enough such that $x\in A_i$. The map $\gamma\colon \Br(D)\to\Br(D')$ that we just defined is a betweenness-preserving bijection  thus is the restriction of some homeomorphim (\cite[Proposition 2.4]{Kaleidoscopic}) that we also denote $\gamma$. For $C\in\Circles_I$ and $d\in\CP(I)$, let us define
\[f(d)=p_{C'}\left(\pi'^{-1}\left(\gamma\left(\pi\left(p_C^{-1}\left(\{d\}\right)\right)\right)\right)\right).\]
By construction, $f$ is a bijection from $\CCP(I)$ to $\CCP(I')$ preserving circles (since there is an underlying dendrites homeomorphism $\gamma$). Moreover, \cref{eq:compatibility_homeo_tuning} is satisfied by \Cref{item:point_5}.

Now, let us construct such sequences. Let us set $\gamma_0(a_0)=b_0$ and choose a homeomorphism $h_{C_0'}\colon J\to J'$ mapping $\DyadEnds(J)$ bijectively to $\DyadEnds(J')$. 

Assume $A_i, B_i,\gamma_i$ have been constructed with the above properties. 

If $a_{i+1}\in A_i$, we set $A_i'=A_i, B_i'=B_i$ and $\gamma_i'=\gamma_i$. If $a_{i+1}\notin A_i$, let $a$ be the projection of $a_{i+1}$ to $[A_i]$, the minimal subdendrite containing $A_i$. 

If $a$ is already a point of $A_i$ (necessarily a branch point), the branch at $a$ containing $a_{i+1}$ does not contain any point of $A_i$. So let choose a point $b\in \Br(D')$ with the same order as $a_{i+1}$ in the branch $\pi'(p_{C'}^{-1}(d'))$ (with the notation from \Cref{item:point_5}) at $\gamma_i(a)$ where $d= p_C(\pi^{-1}(a_{i+1}))$. It exists by arcwise density of points of that order in $D'$. Define $A'_i=A_i\cup\{a_{i+1}\}$, $B_i'=B_i\cup\{b\}$ and $\gamma_i'$ extending $\gamma_i$ with $\gamma_i'(a_{i+1})=b$. Moreover, if $a_{i+1}$ has infinite order and thus corresponds to some $C\in\Circles_I$, choose a homeomorphism $h_{C}\colon J\to J'$ mapping $\DyadEnds(J)$ bijectively to $\DyadEnds(J')$ such that
\[h_{C}(e_J(d_C(d)))=e_{J'}(d_{C'}(d')),\]
where $d=p_C(\pi^{-1}(A_i))$, $C'=\pi'^{-1}(b)$ and $d'=p_{C'}(\pi^{-1}(B_i)).$

If $a\notin A_i$ then there are $x,y\in A_i$ such that $a\in(x,y)$ and $(x,y)\cap A_i=\emptyset$. Choose $b\in(\gamma_i(x),\gamma_i(y))$ with the same order as $a$ and if $a$ has infinite order and $C=\pi^{-1}({a})\in\Circles_I$, by 2-transitivity of $\Homeo_2(J)$, find  $h_{C}\colon J\to J'$ homeomorphism mapping bijectively $\DyadEnds(J)$ to $\DyadEnds(J')$ such that 
\[h_{C}(e_J(d_C(d)))=e_{J'}(d_{C'}(d'))\]
for $d=p_C(\pi^{-1}(x)),p_C(\pi^{-1}(y))$ and $d'=p_{C'}(\pi^{-1}(\gamma_i(x))),p_{C'}(\pi^{-1}(\gamma_i(y))).$

Choose $b'\in B$  with the same order as $a$ in the branch $\pi'(p_{C'}^{-1}(d'))$ (with the notation from \Cref{item:point_5}) at $b$ where $d=p_C(\pi^{-1}(a_{i+1}))$. Define $A_i'=A_i\cup\{a,a_{i+1}\}$, $B_i'=B_i\cup\{b,b'\}$ and define $\gamma_i'$ by extending $\gamma_i$ such that $\gamma_i'(a)=b$ and $\gamma_i'(a_{i+1})=b'$. Moreover if $a_{i+1}$ has infinite order,  choose $h_{C'}\colon J\to J'$ homeomorphism mapping bijectively $\DyadEnds(J)$ to $\DyadEnds(J')$ such that
\[h_{C}(e_J(d_C(d)))=e_{J'}(d_{C'}(d')),\]
where $C=\pi^{-1}(a_{i+1})$, $d=p_C(\pi^{-1}(A_i))$, $C'=\pi'^{-1}(b')$ and $d'=p_{C'}(\pi^{-1}(B_i)).$

Arguing similarly depending on  whether $b_{i+1}$ belongs to $B'_i$ or not, we construct $A_{i+1},B_{i+1}$ and $\gamma_{i+1}$ from $A'_i,B_i',\gamma'_i$ with the same method for the back step and one checks that all conditions are satisfied.
\end{proof}

For a fixed $C\in\Circles_I$, we define the \emph{inclusion map} $i_C\colon J\to T(I,J)$ mapping $x$ to $y=(y_{C'})_{C'\in\Circles_I}$ with $y_C=x$ and $y_{C'}=a_{J,C'}(p_{C'}(C))$ for all $C'\neq C$. The image of this inclusion map is called the \emph{copy of} $J$ in $T(I,J)$ associated to $C$. \cref{lem:inclusion} will show that this is an embedding.

\begin{lemma}\label{lem:connectedness}
Let $Y\subset T(I,J)$ be such that, for all $z,z'\in Y$ and all $C\in \Circles_I$, if $z_C, z'_C$ are distinct points of $J$ then the image by $i_C$ of an arc  in $J$ between $z_C$ and $z'_C$ is contained in $Y$. Then $Y$ is arcwise connected.
\end{lemma}

\begin{proof}
Let $z,z'\in Y$. The set of circles (which correspond to copies of $J$) between them is defined as $\Circles_{z,z'}=\{C\in\Circles_I\mid z_C\neq z'_C\}$. This set of circles (more precisely, the set of their centers) is an interval in the pretree $P(I)$ of circles of $I$ (see \cref{sec:pretree:circles} for details on $P(I)$). Indeed, if $C_1,C_2,C_3\in \Circles_I$ are not aligned then, for all $i,j,k\in\{1,2,3\}$ distinct, we have $p_{C_i}(C_j)=p_{C_i}(C_k)$, which is incompatible with $C_1,C_2,C_3\in \Circles_{z,z'}$.

Let us order the set $\Circles_{z,z'}$ by setting $C<C'$ if $z'_C=a_{J,C}(p_C(C')))$ and $z_{C'}=a_{J,C'}(p_{C'}(C)))$. For each $C\in\Circles_{z,z'}$, choose an interval $I_C=[\alpha_C,\omega_C]\subset[0,1]$ in such a way that $\alpha_C<\omega_C$ and $\omega_C<\alpha_{C'}\iff C<C'$. Now, for each $C\in \Circles_{z,z'}$, choose a continuous arc $f_C\colon[\alpha_C,\omega_C]\to J$ such that $f_C(\alpha_C)=z_C$ and $f_C(\omega_C)=z'_C$.

Now, define $f\colon[0,1]\to T(I,J)$ such that, for each $C\in\Circles_{z,z'}$, if $t<\alpha_C$ then $f(t)_C=z_C$, if $t\in[\alpha_C,\omega_C]$ then $f(t)_C=f_C(t)$, if $t>\omega_C$ then $f(t)_C=z'_C$ and if $C\notin \Circles_{z,z'}$ then $f(t)_C$ is the common value $z_C=z'_C$. One checks that $f$ is continuous and that $f(0)=z$ and $f(1)=z'$.

It remains to show that the image of $f$ is contained in $Y$. Assume that there is $x\in f([0,1])\setminus Y$. By the hypothesis on $Y$, we have that $f(\bigcup_{C\in\Circles_{z,z'}}[\alpha_C,\omega_C])\subseteq Y$ and, since $f$ is locally constant on $[0,1]\setminus\overline{\bigcup_{C\in\Circles_{z,z'}}[\alpha_C,\omega_C]}$, we have $$f\left(\bigcup_{C\in\Circles_{z,z'}}[\alpha_C,\omega_C]\right)=f([0,1])\subset Y.$$ Therefore $Y$ is arcwise connected.
\end{proof}

\begin{lemma}\label{lem:inclusion}
For all $C\in\Circles_I$, the map $i_C\colon J\to T(I,J)$ is a topological embedding of $J$ in $T(I,J)$ such that, for any $x\in J\setminus\DyadEnds(J)$, the points $x$ and $i_C(x)\in T(I,J)$ have same order.
\end{lemma}

\begin{proof}
The map $i_C$ is continuous and injective. Since $J$ is compact, it is a topological embedding.

Let $X_1,\dots,X_n$ be the connected components of $J\setminus\{x\}$. Let $D_1,\dots,D_n$ be defined by $D_i=\{y\in T(I,J)\mid y_C\in X_i\}$. Since $J$ is locally arcwise connected, each $X_i$ is open and, since $y\mapsto y_C$ is continuous, each $D_i$ is open. By definition, $T(I,J)\setminus\{i_C(x)\}=\bigsqcup_{i=1}^n D_i$.
 
To conclude that the order of $y$ is the same as that of $x$, it suffices to prove that each $D_i$ is arcwise connected, which follows from \cref{lem:connectedness}. Indeed, the lemma applies to each $D_i$ since $y_{C}$ is constant on $i_{C'}(J)$ for $C'\neq C$.
\end{proof}

Let $I$ be a Peano continuum.
We denote by $\NRC(I)$ the subset of $I$ consisting of all points that are not regular circular points, i.e., $\NRC(I)$ is the collection of points that either do not belong to a circle or are cut points on a circle.

\begin{remark}\label{rmk:non-regular_circular_points}
If $I$ is as in \cref{setup:K}, in the model $i(I)\subset \prod_{C\in\Circles_I}C$ the subset $\NRC(I)$ collects the points $y=(y_C)$ such that, for all $C\in \Circles_I$, there exists $C'\in \Circles_I$ such that $y_C=p_C(C')$.
\end{remark}

For the rest of this subsection, we assume that $I,J$ are as in \cref{setup:J}.

\begin{proposition}\label{prop:order_preserving_embedding}
There exists a continuous order-preserving map $i_I\colon \NRC(I)\to \NRC(T(I,J))$ mapping the components of the complement of a point bijectively to the components of the complement of the image.
\end{proposition}

\begin{proof}
Let us identify $I$ with its image $i(I)$ in $\prod_{C\in\Circles_{I}}C$ and define the map $i_I\colon \NRC(I)\to \NRC(T(I,J))$ as $(y_C)_{C\in\Circles_I}\mapsto \left(a_{J,C}(y_C)\right)_{C\in\Circles_I}$. 
Note that all the $y_C$'s are cut points by \cref{rmk:non-regular_circular_points}, so it makes sense to write $a_{J,C}(y_C)$.
The range of this map is well defined thanks to \cref{prop:caracterization_by_circles}.

Let $X_1,\dots, X_n$ be the connected components of $I\setminus\{x\}$ for some $x\in \NRC(I)$. A point $y\in i(I)$ lies in $i_I(X_k)$ if and only if, for each circle $C\in\Circles_{I}$ lying in $\overline{X_j}$ with $j\neq k$, one has $y_C=a_{J,C}(p_C(x))$ (that is, $x$ is between $i^{-1}(y)$ and $C$).
Let $Y_i$ be the set of points $(y_C)$ of $T(I,J)$ such that $y_C=a_{J,C}(p_C(x)))$ for each circle $C\in\Circles_{I}$ lying in $\overline{X_j}$ with $j\neq k$. Each $Y_i$ is closed and arcwise connected by \cref{lem:connectedness}. Moreover, they are disjoint and $T(I,J)=\{i_I(x)\}\cup\bigcup_{i=1}^nY_i$. So $x$ and $i_I(x)$ have same order and $i_I$ maps $X_i$ to $Y_i$.
\end{proof}

\begin{proposition}\label{prop:images_inclusions_map}
Let $x$ be a point of $T(I,J)$. Then there exist $z\in J$ and $C\in\Circles_I$ such that $x=i_C(z)$ or there exists $z\in \NRC(I)$ such that $x=i_I(z)$.
\end{proposition}

\begin{proof}
If for all $C\in\Circles_I$ one has $x_C\in \DyadEnds(J)$, then there is $z\in I$ such that $x=i_I(z)$ by \cref{rmk:non-regular_circular_points}. Otherwise there is $C$ such that $x_C\notin \DyadEnds(J)$ and in this case $x=i_C(x_C)$.
\end{proof}

\begin{proposition}
\label{prop:tuning_copies_convex}
Let $C\in\Circles_I$. If $x,y\in T(I,J)$ are distinct and belong to the same copy $i_C(J)$, then every arc between $x$ and $y$ is included in $i_C(J)$.
\end{proposition}

\begin{proof}
Thanks to \cref{prop:order_preserving_embedding} we know that, for all $z\in \DyadEnds(J)$ and $C\in\Circles_{I}$, the point $i_C(z)$ is a cut point of $T(I,J)$, since it corresponds to the point $y\in\prod_{C\in\Circles_{I}}C$ in $\NRC(I)$ given by $y_{C'}=p_{C'}(C)$ for $C'\neq C $ and $y_C=(e_{J}\circ d_C)^{-1}(z)$.

Let $f\colon[0,1]\to T(I,J)$ be an injective continuous map with $f(0)=x$ and $f(1)=y$ belong to $i_C(J)$. If there is $t$ such that $f(t)\notin i_C(J)$ then $z=i_C(f(t)_C)$ is a cut point of $T(I,J)$ (as proved in the previous paragraph).
The points $f(t)$ and $x$ (or $y$) lie in different connected components of the complement of $\{z\}$, so there are $t_1,t_2$ with $t_1<t<t_2$ such that $f(t_1)=z=f(t_2)$, contradicting the injectivity of $f$.
\end{proof}

\begin{proposition}\label{prop:tuning:circles}
If $C$ is a circle in $T(I,J)$, then there is a unique circle $C_0$ of $I$ and a unique circle $C_1$ of $J$ such that $C=i_{C_0}(C_1)$.
\end{proposition}

\begin{proof}
A circle $C$ of $T(I,J)$ is the image of a continuous map $\alpha\colon[0,1]\to T(I,J)$ such that $\alpha|_{[0,1)}$ is injective and $\alpha(0)=\alpha(1)$.

Since $\alpha$ is nonconstant, there is $C_0\in\Circles_I$ such that $\alpha_{C_0}$ is nonconstant. Since $\DyadEnds(J)$ is countable, there are $t_1,t_2\in[0,1]$ such that
$\alpha(t_1)_{C_0}\neq\alpha(t_2)_{C_0}$ and that, for $i=1,2$ $\alpha(t_i)_{C_0}\notin\DyadEnds(J)$ and thus $\alpha(t_i)\in i_{C_O}(J)$.

Up to changing the parametrization of $\alpha$, we may assume that $t_1=0$. Let $t_m=\max\{t\in[0,1]\mid\alpha(t)\in i_{C_O}(J)\}$. If $t_m<1$, by \cref{prop:tuning_copies_convex}, $\alpha([0,t_m])\subseteq i_{C_0}(J)$ and $\alpha([t_m,1])\subseteq i_{C_0}(J)$ and thus $\alpha([0,1])\subseteq i_{C_0}(J)$. This implies that, for any $C'\neq C$, the map $\alpha_{C'}$ is constant and thus $\alpha_C([0,1])$ is a circle of $i_{C_0}(J)$.
\end{proof}

\begin{theorem}\label{thm:abstract_tuning}
Let $c_1,c_2\in\CM$. The topological model $T(J_{c_1},J_{c_2})$ is homeomorphic to $J_{c_1\tune c_2}$.
\end{theorem}

\begin{proof}
Throughout this proof, we refer to \cite{Douady-Hubbard-English} for the background on quadratic Julia sets.

\vspace{\abovedisplayskip}%
\noindent%
\emph{Verification of the setups.}
Let $c_1,c_2\in \CM$. The filled Julia sets $K_{c_1},K_{c_2}$ are locally connected and connected compact subsets of $\C$ whose complements are connected. The Julia sets $J_{c_1}, J_{c_2}$ are the boundaries of $K_{c_1},K_{c_2}$.  Moreover, circles are arcwise dense in $J_{c_1}$ (\cref{lem:fatou_components_arcwise_dense}) and the cut points on a circle $C$ of $J_{c_1}$  are points with dyadic internal arguments and thus are countable and dense in $C$.
\cref{setup:K} is thus satisfied.

We consider the Carathéodory loop of $J_{c_2}$ that semiconjugates $f_{c_2}$ to multiplication by $2$ on the circle. The fixed point $\beta_{c_2}$ (which is the one with external argument $0$) is an endpoint of $J_{c_2}$ and its iterated preimages are exactly all the points with dyadic external arguments. This defines $e_{J_{c_2}}\colon\Delta\to J_{c_2}$. Since $f_{c_2}$ is a local homeomorphism at each point of $J_{c_2}$ (because the critical point lies in the interior of $K_{c_2}$), all points of $J_{c_2}$ with dyadic external arguments are endpoints.

Let $C_0$ be the circle in $J_{c_1}$ that is the boundary of the Fatou component containing $0$. If $k$ is the period of $0$, then $f^k_{c_1}$ restricted to $C_0$ is conjugated to the multiplication by $2$. This defines the internal arguments of $C_0$, i.e., a homeomorphism $\overline{d_{C_0}}\colon C_0\to S^1$.
Note that cut points on $C_0$ correspond to the dyadic points of $S^1$, as they are the iterated preimages of the projection to $C_0$ of the root of the Fatou component of $K_{c_1}$ that includes the critical value $c_1$ (which is an $f^k_{c_1}$-fixed point) on this circle. Any circle $C$ of $J_{c_1}$ is mapped to $C_0$ via $f_{c_1}^n$ for some minimal $n\in\N$ (which is thus a homeomorphism) and we denote by $d_{C}$ the map from the cut points of $C$ to $\Delta$ given by the restriction of $\overline{d_{C_0}}\circ f^n_{c_1}$ to cut points of $C$. \cref{setup:J} is thus satisfied for $I=J_{c_1}$ and $J=J_{c_2}$.

\vspace{\abovedisplayskip}%
\noindent%
\emph{Ha\"issinsky's puzzles.}
Let us set $c=c_1\tune c_2$. We aim to define a map $J_{c}\to T(J_{c_1},J_{c_2})$ and to show that it is a homeomorphism. In order to do so, we will use the puzzles introduced by Ha\"issinsky in \cite{Haissinsky} (which are inspired by Yoccoz Puzzles, but are generally not the same). We refer to this reference for all the details.

Let $D_1$ be the Fatou component of $K_{c_1}$ that contains the critical value $c_1$ and let $y_1(c_1)$ be the root of $D_1$.
There are angles $\theta_1,\theta_2$ (with $(0,\theta_1,\theta_2)$ positively oriented in the circle) such that the external rays $\mathcal{R}_{c_1}(\theta_1)$ and $\mathcal{R}_{c_1}(\theta_2)$ land at $y_1(c_1)$. These two rays are adjacent to this component, meaning there is no angle $\theta$ in the positive interval $(\theta_1,\theta_2)$ such that $\mathcal{R}_{c_1}(\theta)$ lands at $y_1(c_1)$. This splits $K_{c_1}\setminus\{y_1(c_1)\}$ into two connected components: the points with projection to the disk $C_1=\partial D_1$ equal to $y_1(c_1)$ and points with projections not equal to $y_1(c_1)$.

If $k$ is the period of $0$ for $f_{c_1}$ then the pieces of the level-0 puzzle are the closures of  the connected components of the complement in $G_{c_1}^{-1}\left([0,1]\right)$ of
\[\bigcup_{l=1}^{k}\left(\mathcal{R}_{c_1}\left(2^l\theta_1\right)\cup \left\{f^l_{c_1}(y_1(c_1))\right\}\cup\mathcal{R}_{c_1}\left(2^l\theta_2\right)\right)\]
where $G_{c_1}$ is the Green function of $J_{c_1}$. The pieces of the level-$n$ puzzle are defined by taking the connected components of the preimages of the pieces of the level-$(n-1)$ puzzle. An \emph{end} is an inclusion-decreasing sequence of pieces $X_n$ where each $X_n$ is a piece of the level-$n$ puzzle. The \emph{impression} of an end is the intersection $\bigcap_{n\geq0} X_n$.

For each cut point $x$ on a circle $C$ of $J_{c_1}$, there is $n$ such that $f^n_{c_1}$ maps the pair $(x,C)$ to $(y_1(c_1), C_1)$. Therefore, the information that a point belongs to an impression corresponds exactly to knowing the projections of this point to all disks except for at most one; when the exception occurs, this disk is exactly the impression.

For $c=c_1\tune c_2$ and $l=0,\dots,k-1$, the two external rays $\mathcal{R}_{c}(2^l\theta_1)$ and $\mathcal{R}_{c}(2^l\theta_2)$ also land at a common point (\cite[Proposition 4.1]{Haissinsky}). This allows us to define level-$n$ puzzles for $c$ similarly to those for $c_1$, in such a way that level-$n$ puzzles for $c$ and $c_1$ are homotopic (or pieces at level $n$ can be thought as finite unions of intervals of the circle bounded by preimages of $2^l\theta_2$ and $2^l\theta_1$ under multiplication by $2$ at most $n$-times).
In particular, this gives a bijection between the sets $\mathcal{I}_{c}$ and $\mathcal{I}_{c_1}$ of impressions for $c$ and $c_1$ associated to the puzzles defined by the angles $\theta_1,\theta_2$. Let us denote this bijection by $T_{c,c_1}\colon \mathcal{I}_{c}\to\mathcal{I}_{c_1}$.

Each impression in $\mathcal{I}_{c_1}$ is either a singleton or a circle. If $I$ is an impression and $C$ is a circle such that $\partial I\neq C$, then $p_C$ is constant on $I$ we denote by $p_C(I)$ the common image point.

\begin{figure}
    \centering
    \begin{tabular}{cc}
\includegraphics[width=.45\textwidth]{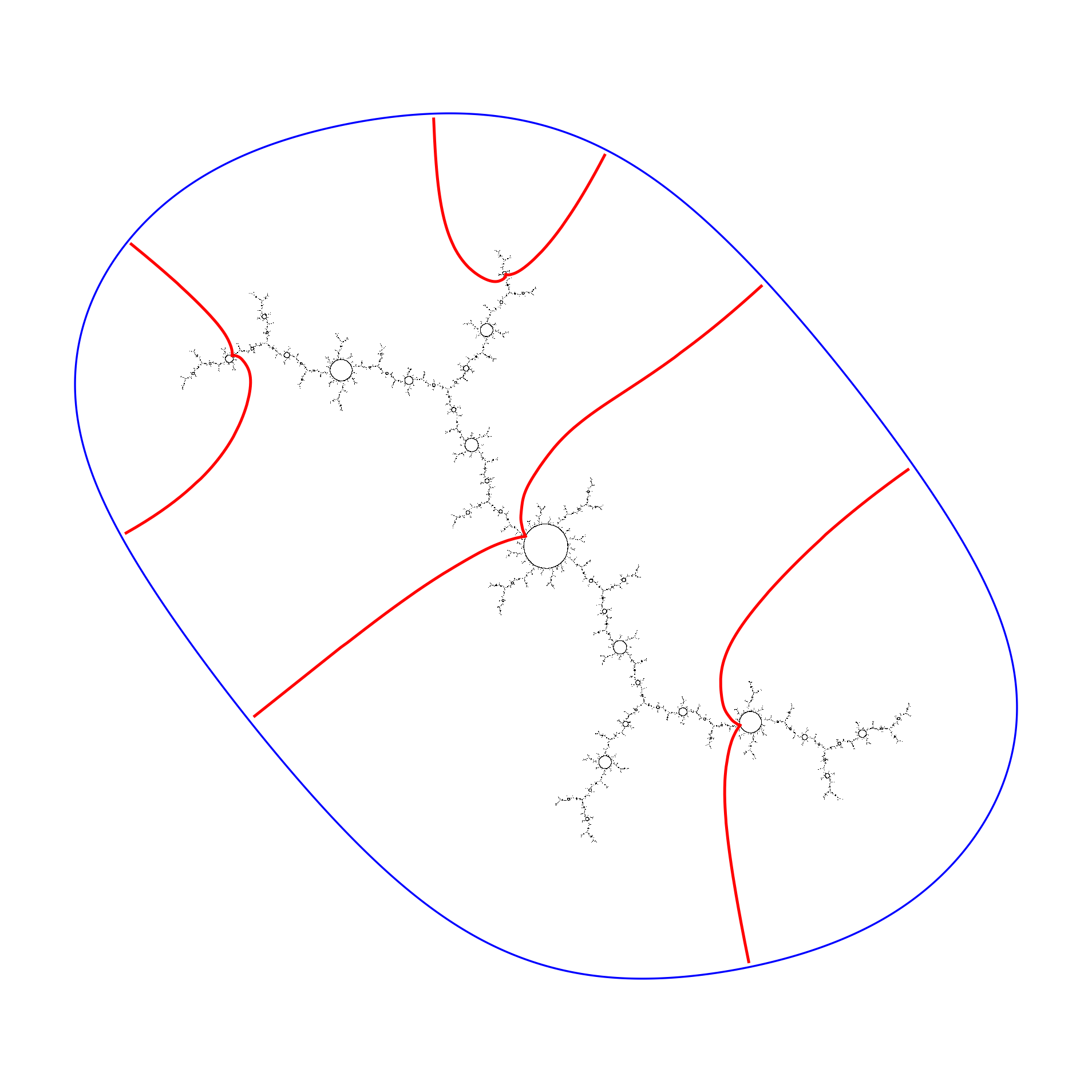}&
\includegraphics[width=.45\textwidth]{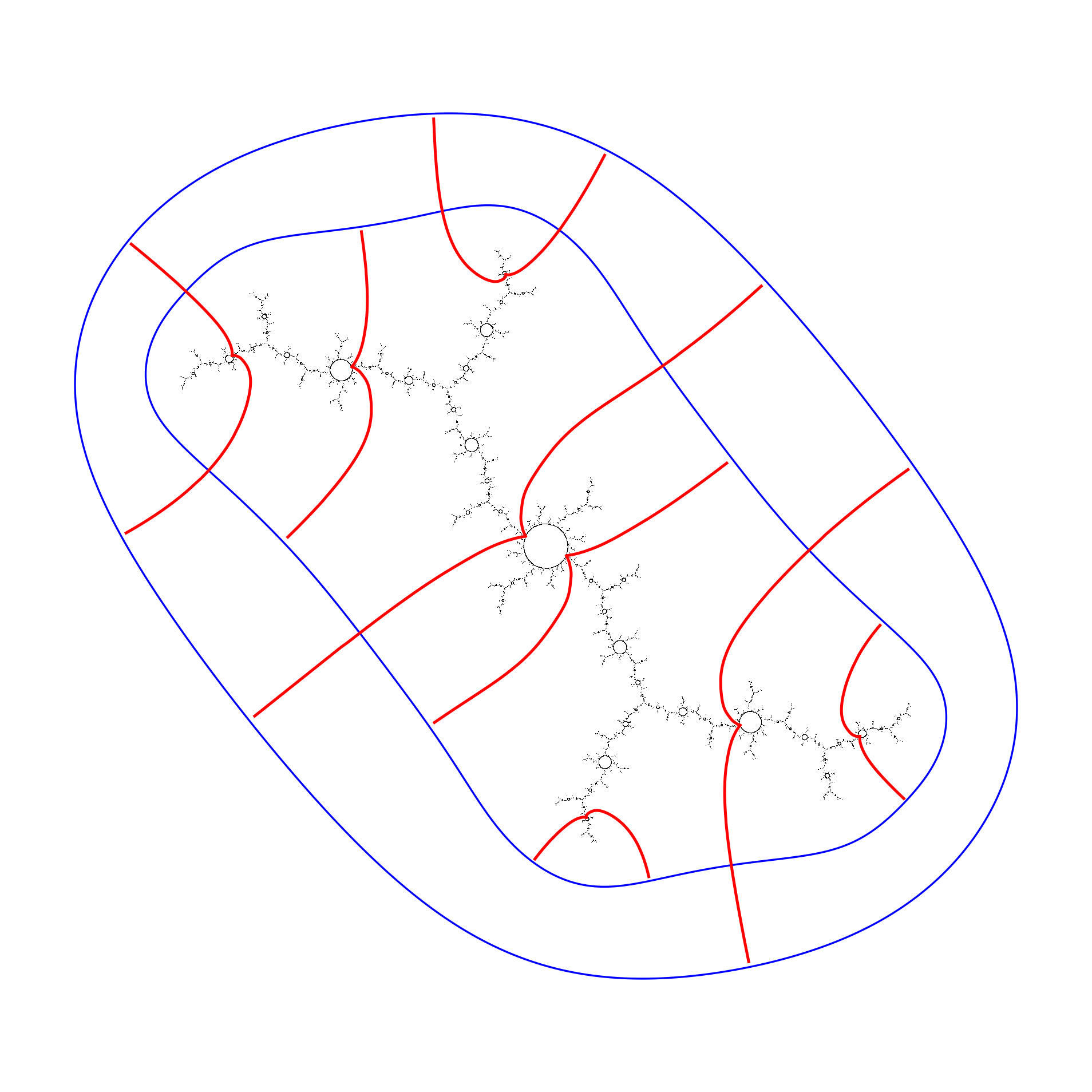}\\
\includegraphics[width=.45\textwidth]{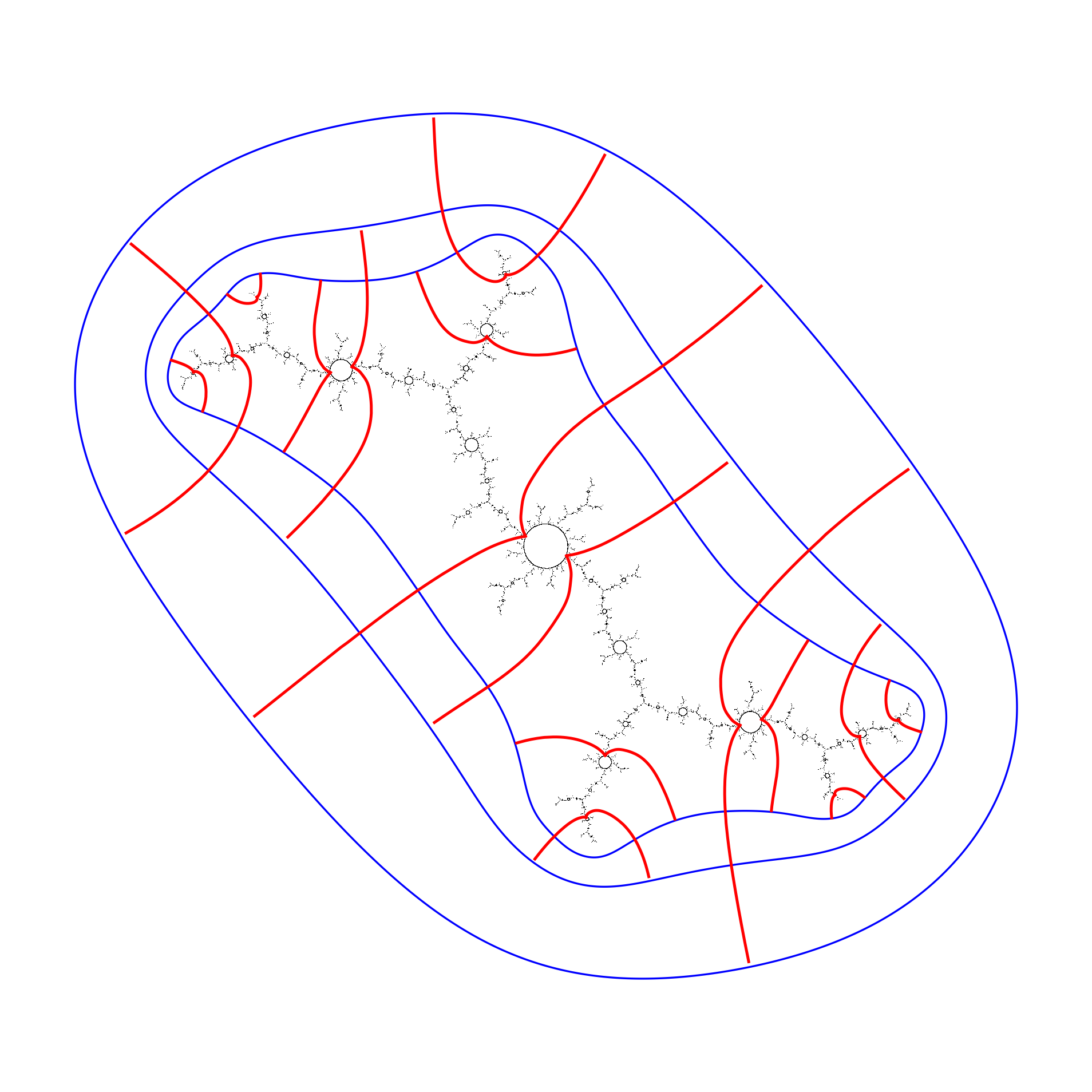}&
\includegraphics[width=.45\textwidth]{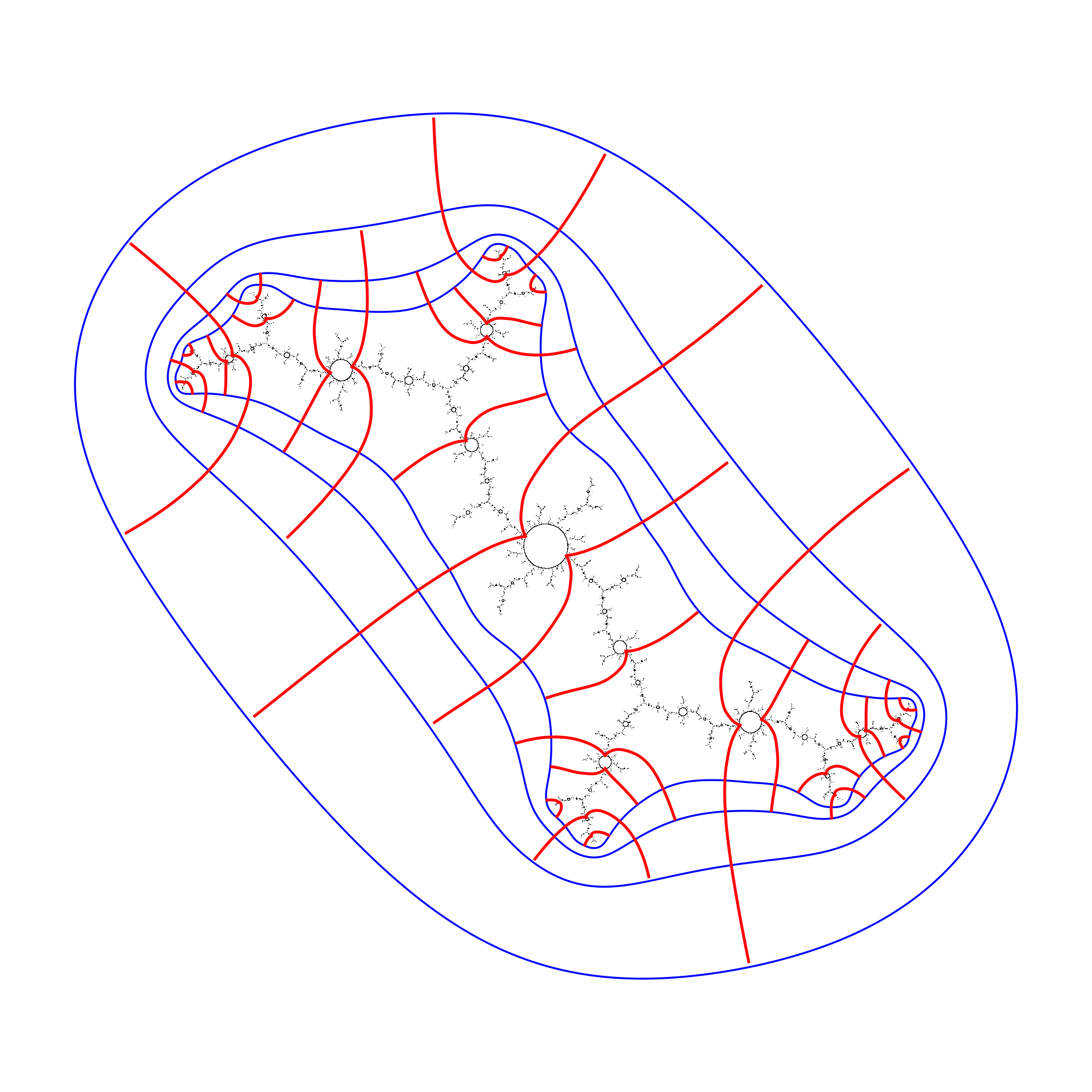}\\
\end{tabular}
    \caption{The first four steps of the Ha\"issinsky puzzle for the Kokopelli Julia set ($c\simeq -0.15652+1.0322 i$). The initial rays have arguments $3/15$ and $4/15$ which are 4-periodic. The impressions which are not points are disks. The algorithm to produce external rays is described in \cite{external_rays,zbMATH05871487}.}
    \label{fig:puzzle_kokopelli}
\end{figure}

On the other hand, each impression in $\mathcal{I}_{c}$ is either a point or a copy of $K_{c_2}$ (\cite[Proposition 4.2]{Haissinsky}). More precisely, the impression $I_0$ that contains $0$ has a neighborhood $U_0$ such that $f_{c}^k$ (where $k$ is the period of $0$ for $c_1$) restricted to $U_0$ is conjugated to $f_{c_2}$ on a neighborhood of $K_{c_2}$. Let $h_0:I_0\to K_{c_2}$ be the map conjugating (the restrictions of)  $f_{c}^k$ and $f_{c_2}$. For every other impression $I$ that is not a singleton, there is a minimal $n$ such that $f_c^n(I)=I_0$ and, since $f^m_c(I)$ does not contain the critical point for $m<n$, $f_c^n$ maps homeomorphically $I$ to $I_0$. We denote by $h_I$ the homeomorphism $h_0\circ f_c^n$ from $I$ to $K_{c_2}$.

\begin{figure}
    \centering
    \begin{tabular}{cc}
\includegraphics[width=.45\textwidth]{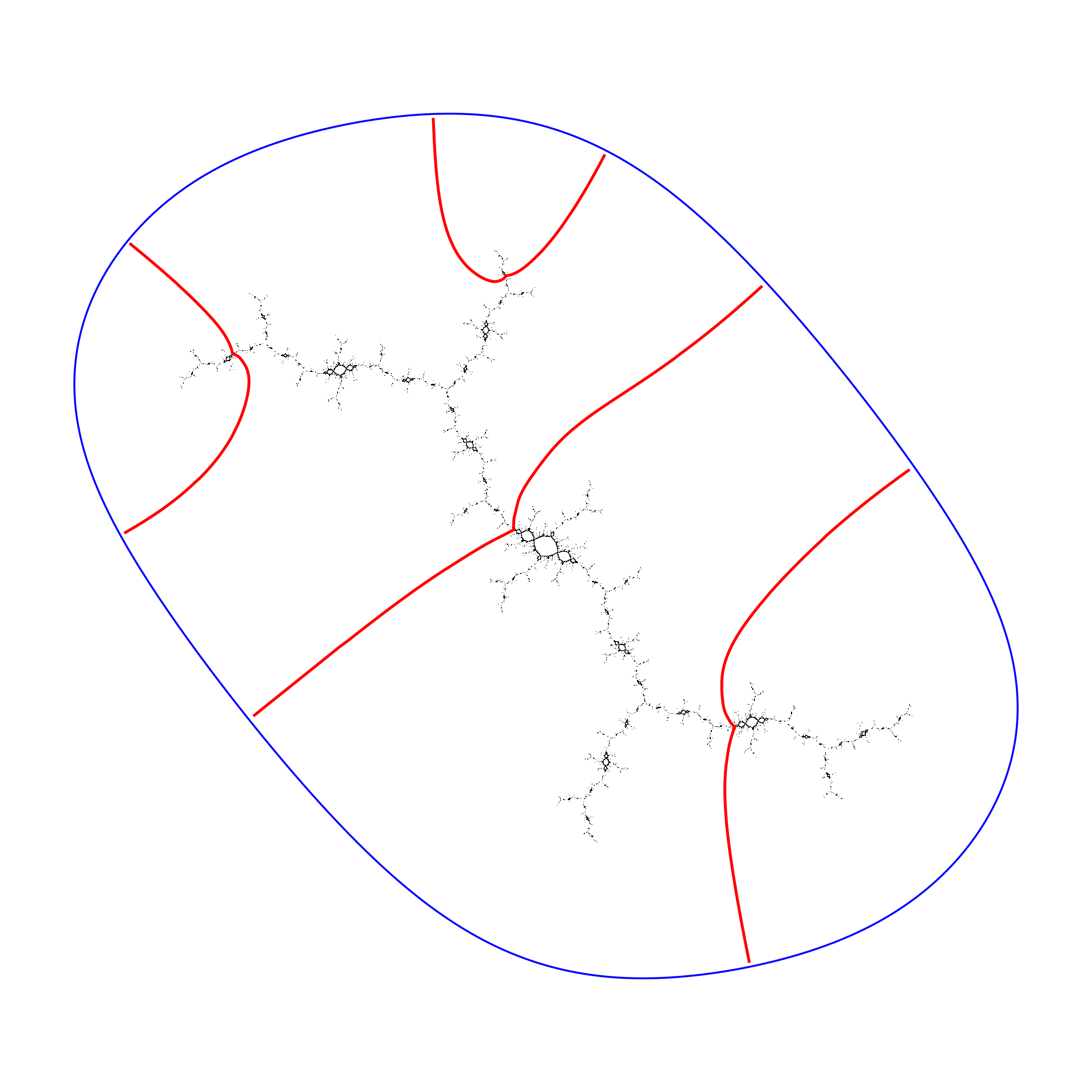}&
\includegraphics[width=.45\textwidth]{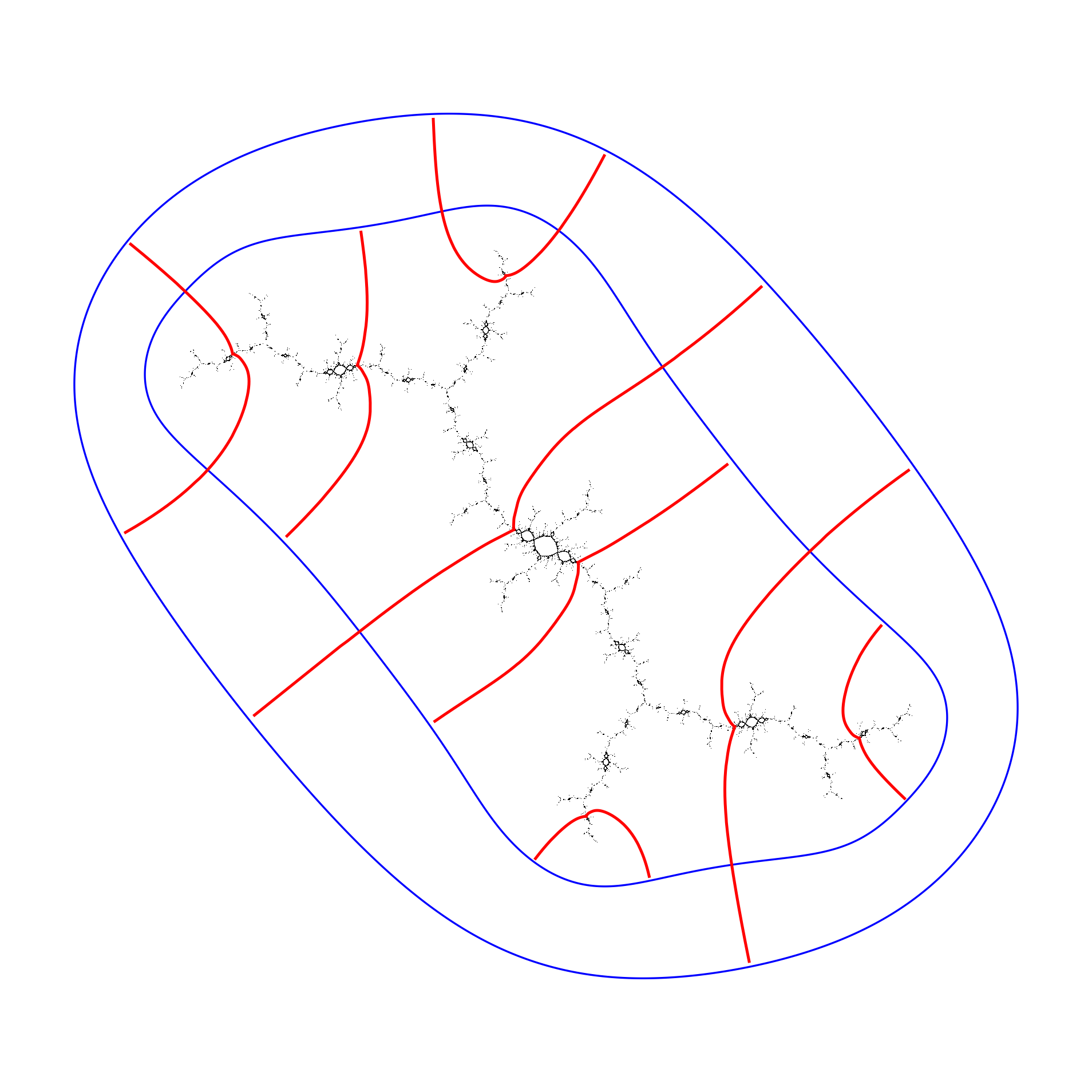}\\
\includegraphics[width=.45\textwidth]{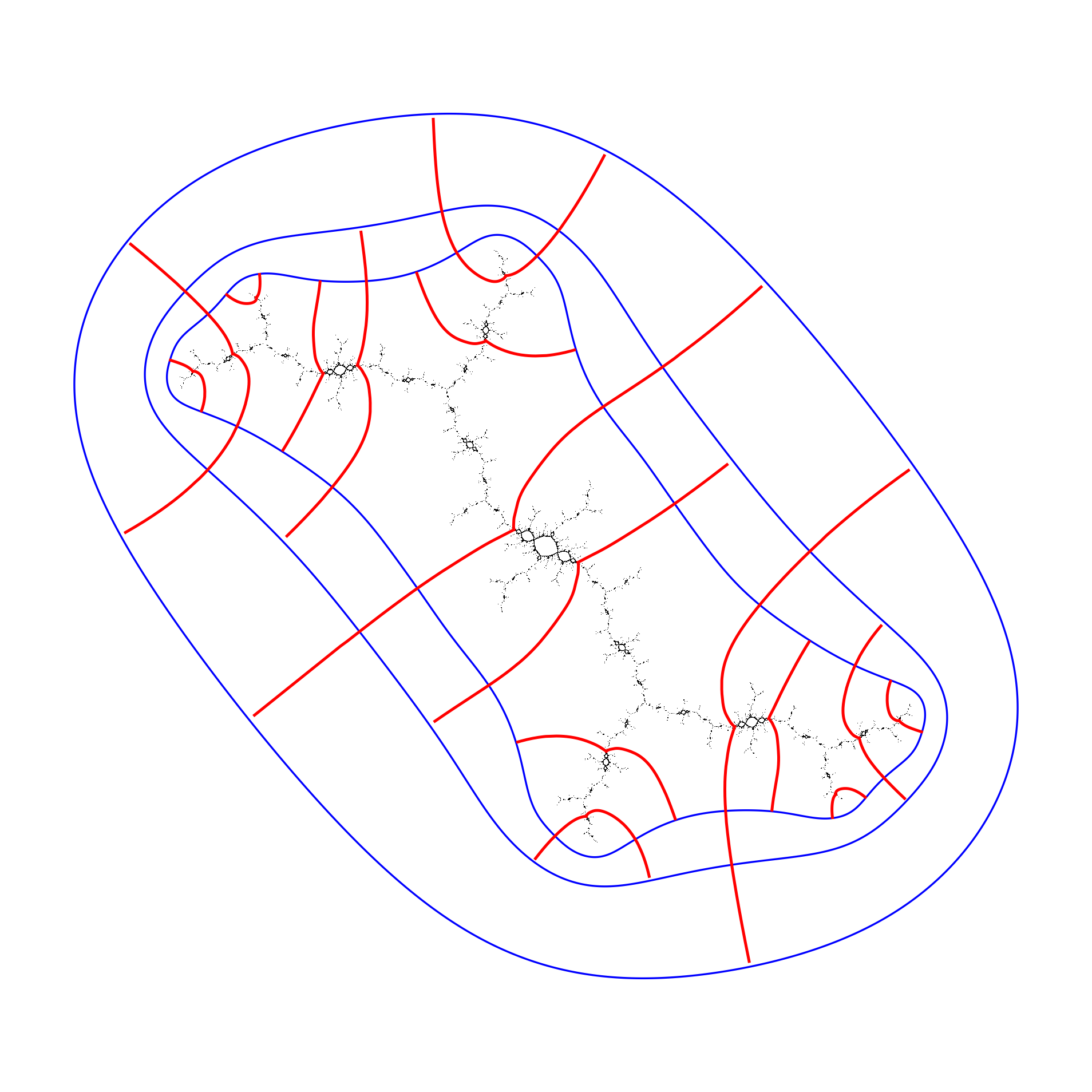}&
\includegraphics[width=.45\textwidth]{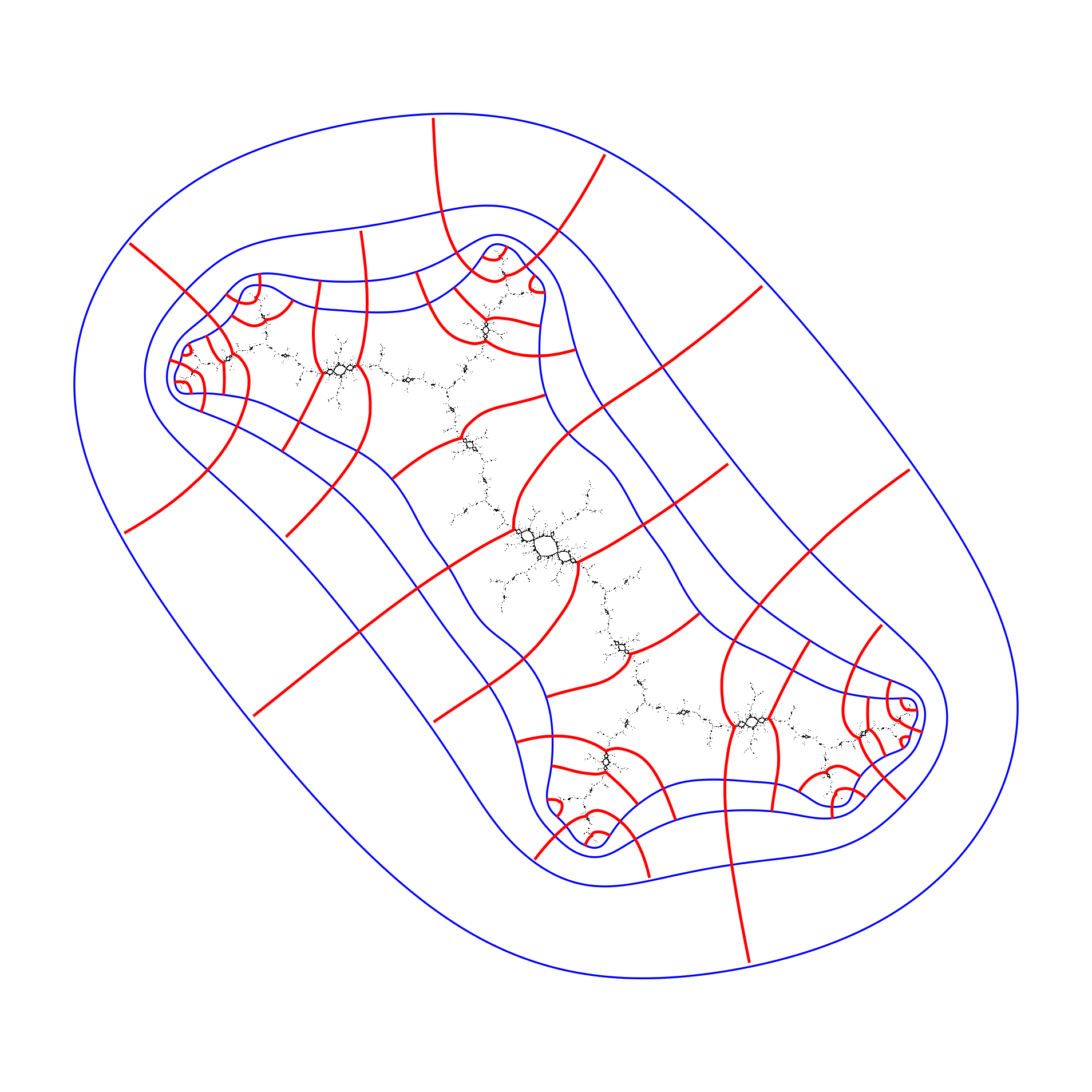}\\
\end{tabular}
    \caption{The first four steps of the Haïssinsky puzzle for the parameter $c=k\tune b\simeq -0.1630+1.0373 i$ where $k$ and $b$ are the parameters for the Kokopelli and Basilica Julia sets. The initial external rays have arguments $3/15$ and $4/15$. The impressions which are not points are copies of the filled Basilica.}
    \label{fig:puzzle_kokopelli_basilica}
\end{figure}

\vspace{\abovedisplayskip}%
\noindent%
\emph{Definition of the map $\bm{\varphi\colon J_c\to T(J_{c_1},J_{c_2})}$.}
For $z\in J_c$ that is not a preimage of $y(c)$, the point $z$ belongs to a unique impression that we denote $I(z)\in\mathcal{I}_c$.
Let us distinguish between the two cases for $I(z)$.

Assume that $I(z)=\{z\}$. For all $C\in\Circles_{J_{c_1}}$, we define
\[\varphi(z)=i_{J_{c_1}}(T_{c,c_1}(I(z))),\]
where $i_{J_{c_1}}$ comes from \cref{prop:order_preserving_embedding}.

Assume instead that $I(z)$ is a copy of $K_{c_2}$ and let $C=T_{c,c_1}(I(z))\in\Circles_{J_{c_1}}$. We define
\[\varphi(z)=i_C(h_I(z)).\]

Finally, if $z$ is a preimage of $y_1(c)$, it is the landing point of two adjacent rays $\mathcal{R}_{c}(\alpha_1),\mathcal{R}_{c}(\alpha_2)$ such that $f_c^n(\mathcal{R}_c(\alpha_i))=\mathcal{R}_c(\theta_i)$ for the minimal $n$ such that $f_c^n(z)=y_1(c)$. We denote by $z_1$ the landing point in $J_{c_1}$ of the rays $\mathcal{R}_{c_1}(\alpha_1),\mathcal{R}_{c_1}(\alpha_2)$ and define \[\varphi(z)=i_{J_{c_1}}(z_1).\]

\vspace{\abovedisplayskip}%
\noindent%
\emph{Proof that $\bm{\varphi}$ is a homeomorphism.}
Let us denote by $L\colon z\mapsto z_1$ the above bijection between the set of preimages of $y_1(c)$ in $J_c$ and the set of preimages of $y_1(c_1)$ in $J_{c_1}$. The latter are exactly all cut points on circles in $J_{c_1}$.

The map $\varphi$ is injective since, by construction, if $\varphi(z)=\varphi(z')$ then $I(z)=I(z')$ and thus $z=z'$ if these impressions are singletons or $h_I(z)=h_I(z')$ for $I=I(z)=I(z')$ and thus $z=z'$ as well.

Since $\NRC(J_{c_1})$ corresponds to points that are preimages of $y_1(c_1)$ (i.e., cut points that belong to some circle) or to points whose impression is a singleton (points that do not belong to a circle), \cref{prop:images_inclusions_map} and the definition of $\varphi$ in the different cases above gives the surjectivity of $\varphi$.

The continuity of $\varphi$ follows from the fact that projection from $J_c$ to an impression is continuous, as needed.
\end{proof}

\begin{corollary}\label{cor:equivariant_embedding_Julia_set}
If $c_1,c_2\in\CM$, $c=c_1\tune c_2$ and $I=J_{c_1}$ and $J=J_{c_2}$, the map $i_{J_{c_1}}\colon \NRC(J_{c_1})\to \NRC(J_{c})$ (under the identification $J_c\simeq T(J_{c_1},J_{c_2})$) is $(f_{c_1},f_{c})$-equivariant.
\end{corollary}

\begin{proof}
Assume that $I=J_{c_1}$ and $J=J_{c_2}$ with $c_1,c_2\in\CM$. The equivariance comes from the fact that points in $\NRC(J_{c_1})$ are exactly the intersection of the impressions that contain them. This gives the equivariance since the Ha\"issinsky puzzles are the same for $f_{c_1}$ and for $f_c$.
\end{proof}

We conclude this section with a technical result that is useful in the characterization of the homeomorphism types of hyperbolic quadratic Julia sets.

\begin{lemma}\label{lem:subarc_included_in_a_copy}
  Any arc in $T(I,J)$ contains a subarc included in a copy $i_C(J)$. Moreover, if this arc is not included in this copy then the subarc contains the image under $i_C$ of an endpoint of $J$.
\end{lemma}

\begin{proof}
    Let $x,y\in T(I,J)$ be the extremities of some arc $A$. By \cref{prop:images_inclusions_map}, they lie in the image of $i_I$ or $i_C$ for some $C\in\Circles_J$. If they lie in the image of $i_C$ for the same circle $C$ then the result is a consequence of \cref{prop:tuning_copies_convex}. Assume they are respectively in the images of the inclusions $i_C$ and $i_{C'}$ for some $C\neq C'$. Let $x'=i_C(P_C(C'))$ and $y'=i_{C'}(P_{C'}(C))$. By \cref{prop:order_preserving_embedding}, $x',y'$ separate $x$ and $y$ and thus belong to $A$. So it suffices to prove the result for points in the image of $i_I$.

    Assume that there are $\tilde x,\tilde y\in \NRC(I)$ distinct such that $x=i_I(\tilde x)$ and $y=i_I(\tilde y)$. Since circles in $I$ are arcwise dense, there is a circle $C$  that meets the legal arc from $\tilde x$ to $\tilde y$, so $P_C(\tilde x)$ and $P_C(\tilde y)$ are distinct dyadic points. The points $a_{J,C}(P_C(\tilde x))$ and $a_{J,C}(P_C(\tilde y))$ are elements of $i_C(\DyadEnds(J))$, belong to the arc from $x$ to $y$ and, by \cref{prop:tuning_copies_convex}, any arc between $a_{J,C}(P_C(\tilde x))$ and $a_{J,C}(P_C(\tilde y))$ is included in the copy $i_C(J)$.
\end{proof}

\subsection{Tuning of Hubbard trees}\label{sub:tuning_Hubbard_trees}

In this section, given two parameters $c_1,c_2\in \CM$, we explain how to construct the Hubbard tree $H_{c_1\tune c_2}$ starting from the Hubbard trees $H_{c_1}, H_{c_2}$.
The ideas were already sketched in \cite[Corollaire 7.1]{Haissinsky}.
Moreover, this description already appears in \cite[\S XVIII.2]{Douady-Hubbard-English} in the specific case where $H_{c_2}$ is a star, i.e. $c_2$ is the center of a satellite component of the main molecule, or equivalently $J_{c_2}$ is a rabbit.

For $c\in\CM$, the critical point $0$ is periodic. Let $n$ be its period. Its orbit is denoted by $x_0=0, x_1=c,x_2,\dots,x_{n-1}$ and we let $C_i$ be the Fatou component containing $x_i$. This component $C_i$ is $n$-periodic and 
$f_c^n|_{\overline{C_i}}$ is conjugated to $z\mapsto z^2$, in particular any point $z$ in $\partial C_i$ correspond to some $e^{2i\pi a}$ with $a\in[0,1)$. This number $a$ is called the \emph{internal argument} of $z$. Note that $f_c^n$ has a unique fixed point, the point with internal argument $0$, and that this point has two preimages: the points with internal arguments $0$ and $1/2$.

The \emph{extended Hubbard tree} $\overline{H_c}$ is the legal convex hull of $\{x_0,\dots,x_{n-1}\}$ and $\{\beta,-\beta\}$. Recall that $\beta$ is the $f_c$-fixed point with external argument $0$ and $-\beta$ is the other preimage of $\beta$ under $f_c$. Thus the extended Hubbard tree $\overline{H_c}$ is an $f_c$-invariant subset of the filled Julia set $K_c$. The map $f_c$ induces a tree embedding on each branch around $\alpha$ on $\overline{H_c}$, as it does for $H_c$. Note that the point $x_0$ lies in the legal arc $(\alpha,\beta)$.

Let us now explain how to tune Hubbard trees. Let $c_1,c_2\in \CM$ and let $n_1, n_2$ be the periods of $0$ under $f_{c_1},f_{c_2}$, respectively. To avoid ambiguity, for $j=1,2$ and $i=0,\dots,n_j-1$ we denote by $x_i(c_j)$ the $i$-th marked point (i.e., a point in the orbit of $0$) of the Hubbard tree $H_{c_j}$.  The Hubbard tree $H_{c_1}$ is a subset of the filled Julia set $K_{c_1}$. For each $x_i(c_1)$ (which has order $1$ or $2$ in the tree), the intersection of $H_{c_1}$ with the closure of the Fatou component containing $x_i(c_1)$ is an interval that we denote $I_i=[\alpha_i(c_1), -\alpha_i(c_1)]$ if $x_i(c_1)$ has order $2$ or $[\alpha_i(c_1), x_i(c_1)]$ if it has order $1$, where $\alpha_i(c_1)$ is the point with internal argument 0 and $-\alpha_i(c_1)$ the one with internal argument 1/2 in this Fatou component.

The Hubbard tree $H$ of $c_1\tune c_2$ is obtained by replacing $I_i$ with a copy of $\overline{H_{c_2}}$, for all $i=0,\dots, n_1-1$. This replacement is done by gluing $\beta(c_2)$ to $\alpha_i(c_1)$ and, if $I_i=[\alpha_i(c_1), -\alpha_i(c_1)]$ by gluing also $-\beta(c_2)$ to $-\alpha_i(c_1)$. The resulting tree $H$ can be embedded in the plane so that the embedding of each copy of $\overline{H_{c_2}}$ is orientation preserving at each branch point of $\overline{H_{c_2}}$. Let us denote by $E_i\colon \overline{H_{c_2}}\to H$ the embedding of $\overline{H_{c_2}}$ corresponding to the interval $I_i$.

For $i\in\Z/n_1\Z$ and $j\in\Z/n_2\Z$, let us denote by $x_{i,j}$ the copy of the point $x_j(c_2)$ in the copy of $\overline{H_{c_2}}$ that replaces $I_i$. For $k\in\Z/n_1n_2\Z$, let $i=1,\dots, n_1$ and $j=1,\dots,n_2$ be such that $k=i+(j-1)n_1$ then we let $y_k$ denote the point $x_{i,j}$.

Let us now define $F\colon H\to H$. It is defined to coincide with $f_{c_1}$ outside of $\bigcup_{i=1}^{n_1-1} E_i(\overline{H_{c_2}})$. For $i=1,\dots,n_1-1$, $F$ is defined to be $E_{i+1}\circ E_i^{-1}$ and it is $E_1\circ f_{c_2}\circ E_0^{-1}$ on $E_0(\overline{H_{c_2}})$.

The following fact can be proved with the same type of arguments developed in the previous subsection.

\begin{proposition}
The Hubbard tree $(H_{c_1\tune c_2}, F_{c_1\tune c_2})$ is $(H,F)$
\end{proposition}

\begin{figure}
\centering
\begin{tikzpicture}
    \node[branch](b)at(0,0){};
    \node[marked](0)at(270:1.2){};
    \node[marked](1)at(30:1.2){};
    \node[marked](2)at(150:1.2){};
    \node[marked](3)at(270:2.4){};
    \draw(b)to(0)to(3);
    \draw(b)to(1);
    \draw(b)to(2);
    \draw[gray,densely dotted](0)circle(.5cm);
    \draw[gray,densely dotted](1)circle(.5cm);
    \draw[gray,densely dotted](2)circle(.5cm);
    \draw[gray,densely dotted](3)circle(.5cm);
    \node[marked,Red]at(0,-.7){};
    \node[right]at(0){$x_0$};
    \node[above]at(1){$x_1$};
    \node[above]at(2){$x_2$};
    \node[right]at(3){$x_3$};
    \node[below right]at(b){$\alpha$};
    \begin{scope}[xshift=4.5cm,yshift=-.6cm]
    \node[marked](0)at(0,0){};
    \node[marked](1)at(-1.25,0){};
    \node[marked](2)at(1.25,0){};
    \draw(1)to(0)to(2);
    \node[branch,gray](alpha)at(-.65,0){};
    \draw[gray,densely dotted](0)circle(.35cm);
    \draw[gray,densely dotted](1)circle(.35cm);
    \draw[gray,densely dotted](2)circle(.35cm);
    \node[marked,Red]at(-.35,0){};
    \node[below]at(0){$x_0$};
    \node[below]at(1){$x_1$};
    \node[below]at(2){$x_2$};
    \node[above,gray]at(alpha){$\alpha$};
    \end{scope}
\end{tikzpicture}
\caption{The Hubbard trees $H_k$ and $H_a$ with Fatou components and the fixed point $\alpha$. If the intersection of the boundary of a Fatou component with the tree is just a point, then this point has internal argument $0$. Otherwise we indicate in red the point with internal argument $0$. This point can be recovered by the fact this is the unique one that is $F^n$ periodic, where $n$ is the number of marked points.}
\label{fig:tuning:trees:a:k:3}
\end{figure}
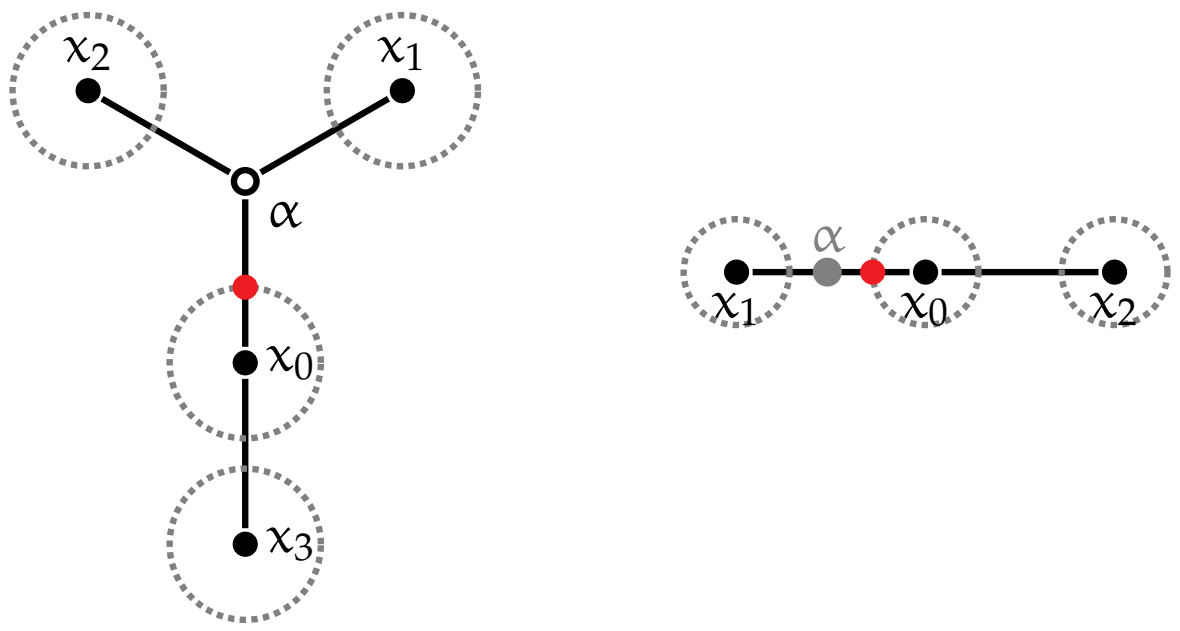

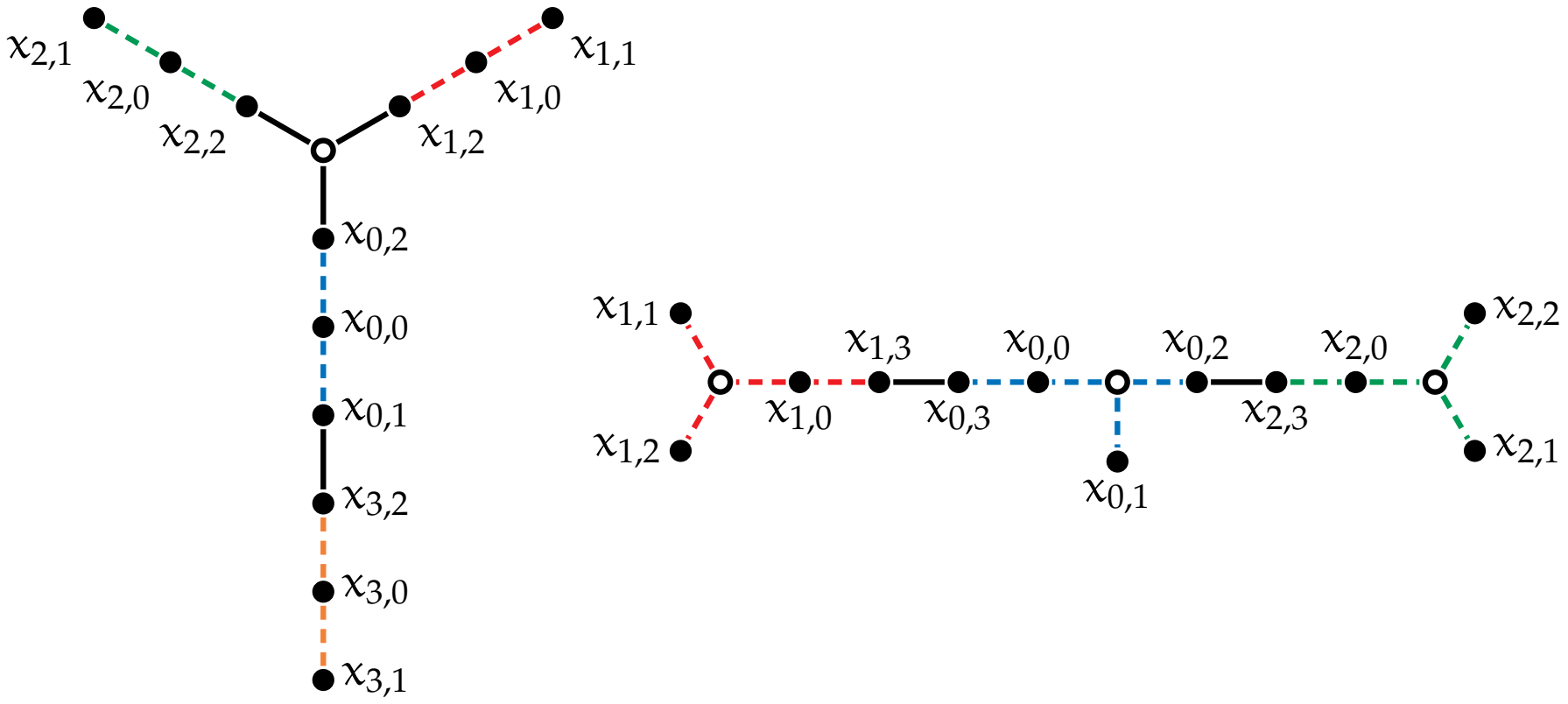
\begin{figure}
\centering
\begin{tikzpicture}
    \node[branch](b)at(0,0){};
    \node[marked](00)at(270:4/3){};
    \node[marked](12)at(30:2/3){};
    \node[marked](21)at(150:6/3){};
    \node[marked](31)at(270:12/3){};
    \node[marked](01)at(270:6/3){};
    \node[marked](10)at(30:4/3){};
    \node[marked](22)at(150:2/3){};
    \node[marked](32)at(270:8/3){};
    \node[marked](02)at(270:2/3){};
    \node[marked](11)at(30:6/3){};
    \node[marked](20)at(150:4/3){};
    \node[marked](30)at(270:10/3){};
    \draw(b)to(12);
    \draw[Red,densely dashed](12)to(10)to(11);
    \draw(b)to(22);
    \draw[ForestGreen,densely dashed](22)to(20)to(21);
    \draw(b)to(02);
    \draw[RoyalBlue,densely dashed](02)to(00)to(01);
    \draw(01)to(32);
    \draw[Orange,densely dashed](32)to(30)to(31);
    \node[right]at(00){$x_{0,0}$};
    \node[below right]at(12){$x_{1,2}$};
    \node[below left]at(21){$x_{2,1}$};
    \node[right]at(31){$x_{3,1}$};
    \node[right]at(01){$x_{0,1}$};
    \node[below right]at(10){$x_{1,0}$};
    \node[below left]at(22){$x_{2,2}$};
    \node[right]at(32){$x_{3,2}$};
    \node[right]at(02){$x_{0,2}$};
    \node[below right]at(11){$x_{1,1}$};
    \node[below left]at(20){$x_{2,0}$};
    \node[right]at(30){$x_{3,0}$};
    \begin{scope}[xshift=6cm,yshift=-1.75cm]
    \node[branch](b)at(0,0){};
    \node[branch](bl)at(-3,0){};
    \node[branch](br)at(2.4,0){};
    \node[marked](00)at(-.6,0){};
    \node[marked](03)at(-1.2,0){};
    \node[marked](13)at(-1.8,0){};
    \node[marked](10)at(-2.4,0){};
    \begin{scope}[xshift=-3cm]
    \node[marked](11)at(120:.6){};
    \node[marked](12)at(240:.6){};
    \end{scope}
    \node[marked](02)at(.6,0){};
    \node[marked](23)at(1.2,0){};
    \node[marked](20)at(1.8,0){};
    \begin{scope}[xshift=2.4cm]
    \node[marked](21)at(-60:.6){};
    \node[marked](22)at(60:.6){};
    \end{scope}
    \node[marked](01)at(0,-.6){};
    \draw[RoyalBlue,densely dashed](b)to(01);
    \draw[RoyalBlue,densely dashed](b)to(00)to(03);
    \draw(03)to(13);
    \draw[Red,densely dashed](13)to(10)to(bl);
    \draw[RoyalBlue,densely dashed](b)to(02);
    \draw(02)to(23);
    \draw[ForestGreen,densely dashed](23)to(20)to(br);
    \draw[Red,densely dashed](bl)to(11);
    \draw[Red,densely dashed](bl)to(12);
    \draw[ForestGreen,densely dashed](br)to(21);
    \draw[ForestGreen,densely dashed](br)to(22);
    \node[above]at(00){$x_{0,0}$};
    \node[left]at(11){$x_{1,1}$};
    \node[right]at(21){$x_{2,1}$};
    \node[below]at(01){$x_{0,1}$};
    \node[left]at(12){$x_{1,2}$};
    \node[right]at(22){$x_{2,2}$};
    \node[above]at(02){$x_{0,2}$};
    \node[above]at(13){$x_{1,3}$};
    \node[below]at(23){$x_{2,3}$};
    \node[below]at(03){$x_{0,3}$};
    \node[below]at(10){$x_{1,0}$};
    \node[above]at(20){$x_{2,0}$};
    \end{scope}
\end{tikzpicture}
\caption{Hubbard trees of $k\tune a$ and $a\tune k$ with temporary markings. The Hubbard  bonsai and their images under $F$, i.e., the copies of the small Hubbard tree, are colored and dashed.}
\label{fig:tuning:trees:a:k:4}
 \end{figure}

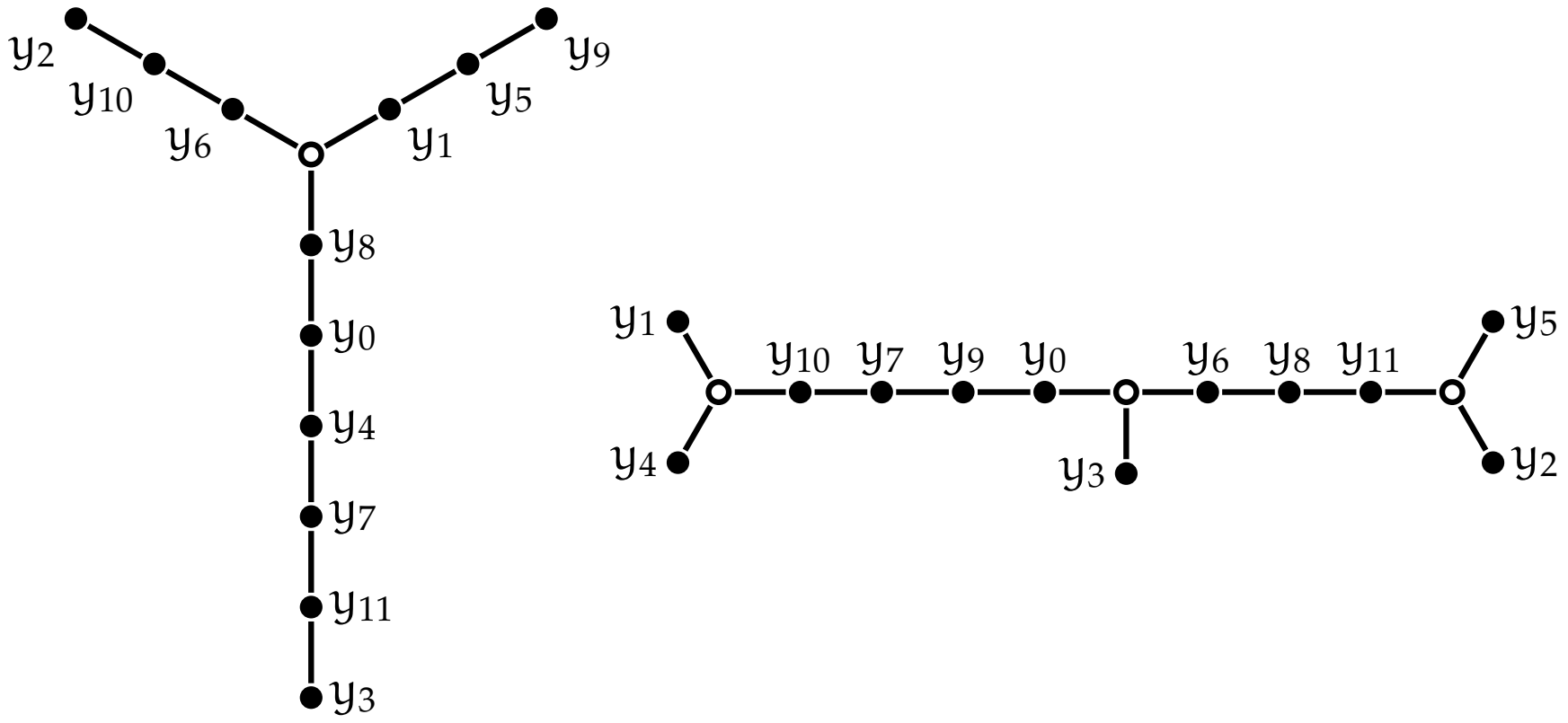
\begin{figure}
\centering
\begin{tikzpicture}
    \node[branch](b)at(0,0){};
    \node[marked](0)at(270:4/3){};
    \node[marked](1)at(30:2/3){};
    \node[marked](2)at(150:6/3){};
    \node[marked](3)at(270:12/3){};
    \node[marked](4)at(270:6/3){};
    \node[marked](5)at(30:4/3){};
    \node[marked](6)at(150:2/3){};
    \node[marked](7)at(270:8/3){};
    \node[marked](8)at(270:2/3){};
    \node[marked](9)at(30:6/3){};
    \node[marked](10)at(150:4/3){};
    \node[marked](11)at(270:10/3){};
    \draw(b)to(1)to(5)to(9);
    \draw(b)to(6)to(10)to(2);
    \draw(b)to(8)to(0)to(4)to(7)to(11)to(3);
    \node[right]at(0){$y_0$};
    \node[below right]at(1){$y_1$};
    \node[below left]at(2){$y_2$};
    \node[right]at(3){$y_3$};
    \node[right]at(4){$y_4$};
    \node[below right]at(5){$y_5$};
    \node[below left]at(6){$y_6$};
    \node[right]at(7){$y_7$};
    \node[right]at(8){$y_8$};
    \node[below right]at(9){$y_9$};
    \node[below left]at(10){$y_{10}$};
    \node[right]at(11){$y_{11}$};
    \begin{scope}[xshift=6cm,yshift=-1.75cm]
    \node[branch](b)at(0,0){};
    \node[branch](bl)at(-3,0){};
    \node[branch](br)at(2.4,0){};
    \node[marked](0)at(-.6,0){};
    \node[marked](9)at(-1.2,0){};
    \node[marked](7)at(-1.8,0){};
    \node[marked](10)at(-2.4,0){};
    \begin{scope}[xshift=-3cm]
    \node[marked](1)at(120:.6){};
    \node[marked](4)at(240:.6){};
    \end{scope}
    \node[marked](6)at(.6,0){};
    \node[marked](8)at(1.2,0){};
    \node[marked](11)at(1.8,0){};
    \begin{scope}[xshift=2.4cm]
    \node[marked](2)at(-60:.6){};
    \node[marked](5)at(60:.6){};
    \end{scope}
    \node[marked](3)at(0,-.6){};
    \draw(b)to(3);
    \draw(b)to(0)to(9)to(7)to(10)to(bl);
    \draw(b)to(6)to(8)to(11)to(br);
    \draw(bl)to(1);
    \draw(bl)to(4);
    \draw(br)to(2);
    \draw(br)to(5);
    \node[above]at(0){$y_0$};
    \node[left]at(1){$y_1$};
    \node[right]at(2){$y_2$};
    \node[left]at(3){$y_3$};
    \node[left]at(4){$y_4$};
    \node[right]at(5){$y_5$};
    \node[above]at(6){$y_6$};
    \node[above]at(7){$y_7$};
    \node[above]at(8){$y_8$};
    \node[above]at(9){$y_9$};
    \node[above]at(10){$y_{10}$};
    \node[above]at(11){$y_{11}$};
    \end{scope}
\end{tikzpicture}
\caption{Hubbard trees of $k\tune a$ and $a\tune k$ with final markings.}
\label{fig:tuning:trees:a:k:5}
\end{figure}

\begin{example}
For an example of tuned Hubbard tree  for a parameter $c_1\tune c_2$ where $c_2$ is the center of an immediate satellite of the main molecule, we refer to \cite[\S XVIII.2]{Douady-Hubbard-English}. 

Let us consider the two parameters $a,k\in \CM$ where $a$ correspond to the airplane Julia set (i.e., $a\simeq-1,7548$) and $k$ to the kokopeli Julia set (i.e., $k\simeq0,1566+1,0322i$). We describe how to build the Hubbard trees of $a\tune k$ and $k\tune a$ in \cref{fig:tuning:trees:a:k:1,fig:tuning:trees:a:k:2,fig:tuning:trees:a:k:3,fig:tuning:trees:a:k:4,fig:tuning:trees:a:k:5}.
\end{example}

\begin{figure}
\centering
\begin{tikzpicture}
    \node[branch](b)at(0,0){};
    \node[marked](0)at(270:1.2){};
    \node[marked](1)at(30:1.2){};
    \node[marked](2)at(150:1.2){};
    \node[marked](3)at(270:2.4){};
    \draw(b)to(0)to(3);
    \draw(b)to(1);
    \draw(b)to(2);
    \node[right]at(0){$x_0$};
    \node[above]at(1){$x_1$};
    \node[above]at(2){$x_2$};
    \node[right]at(3){$x_3$};
    \begin{scope}[xshift=4.5cm,yshift=-.6cm]
    \node[marked](0)at(0,0){};
    \node[marked](1)at(-1.25,0){};
    \node[marked](2)at(1.25,0){};
    \draw(1)to(0)to(2);
    \node[below]at(0){$x_0$};
    \node[below]at(1){$x_1$};
    \node[below]at(2){$x_2$};
    \end{scope}
\end{tikzpicture}
\caption{The Hubbard trees $H_k$ and $H_a$}
\label{fig:tuning:trees:a:k:1}
\end{figure}
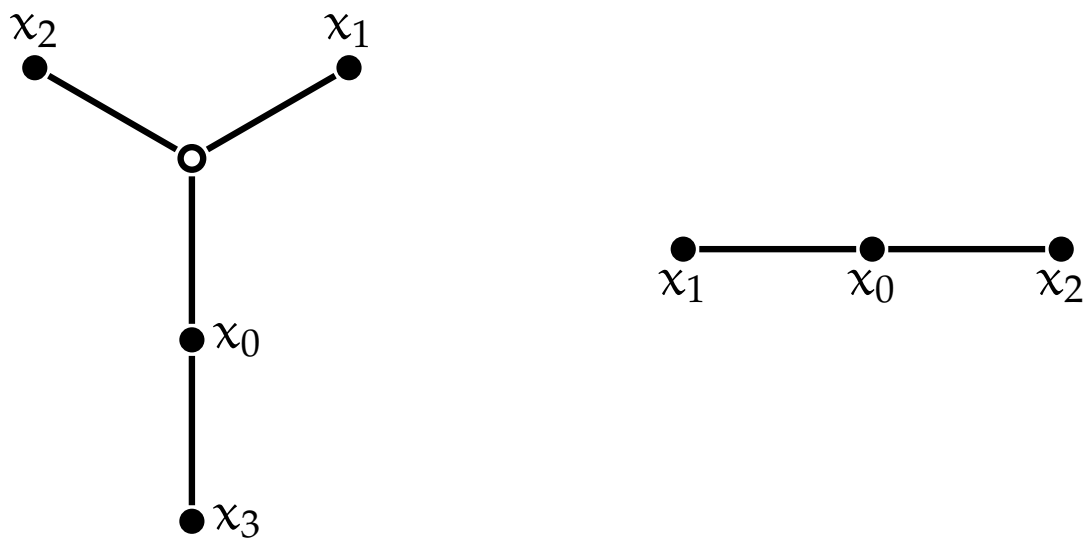

\begin{figure}
\centering
\begin{tikzpicture}
    \node[branch](b)at(0,0){};
    \node[marked](0)at(270:1.2){};
    \node[marked](1)at(30:1.2){};
    \node[marked](2)at(150:1.2){};
    \node[marked](3)at(270:2.4){};
    \node[marked,gray](beta)at(150:2.4){};
    \node[marked,gray](-beta)at(270:3.6){};
    \draw(b)to(0)to(3);
    \draw(b)to(1);
    \draw(b)to(2);
    \draw[dotted,gray](2)to(beta);
    \draw[dotted,gray](3)to(-beta);
    \node[right]at(0){$x_0$};
    \node[above]at(1){$x_1$};
    \node[above]at(2){$x_2$};
    \node[right]at(3){$x_3$};
    \node[below,gray]at(beta){$\beta$};
    \node[right,gray]at(-beta){$-\beta$};
    \begin{scope}[xshift=5.25cm,,yshift=-.6cm]
    \node[marked](0)at(0,0){};
    \node[marked](1)at(-1.25,0){};
    \node[marked](2)at(1.25,0){};
    \node[marked,gray](beta)at(2.5,0){};
    \node[marked,gray](-beta)at(-2.5,0){};
    \draw(1)to(0)to(2);
    \draw[dotted,gray](1)to(-beta);
    \draw[dotted,gray](2)to(beta);
    \node[below]at(0){$x_0$};
    \node[below]at(1){$x_1$};
    \node[below]at(2){$x_2$};
    \node[below,gray]at(beta){$\beta$};
    \node[below,gray]at(-beta){$-\beta$};
    \end{scope}
\end{tikzpicture}
\caption{The extended Hubbard trees $\overline{H_k}$ and $\overline{H_a}$}
\label{fig:tuning:trees:a:k:2}
\end{figure}
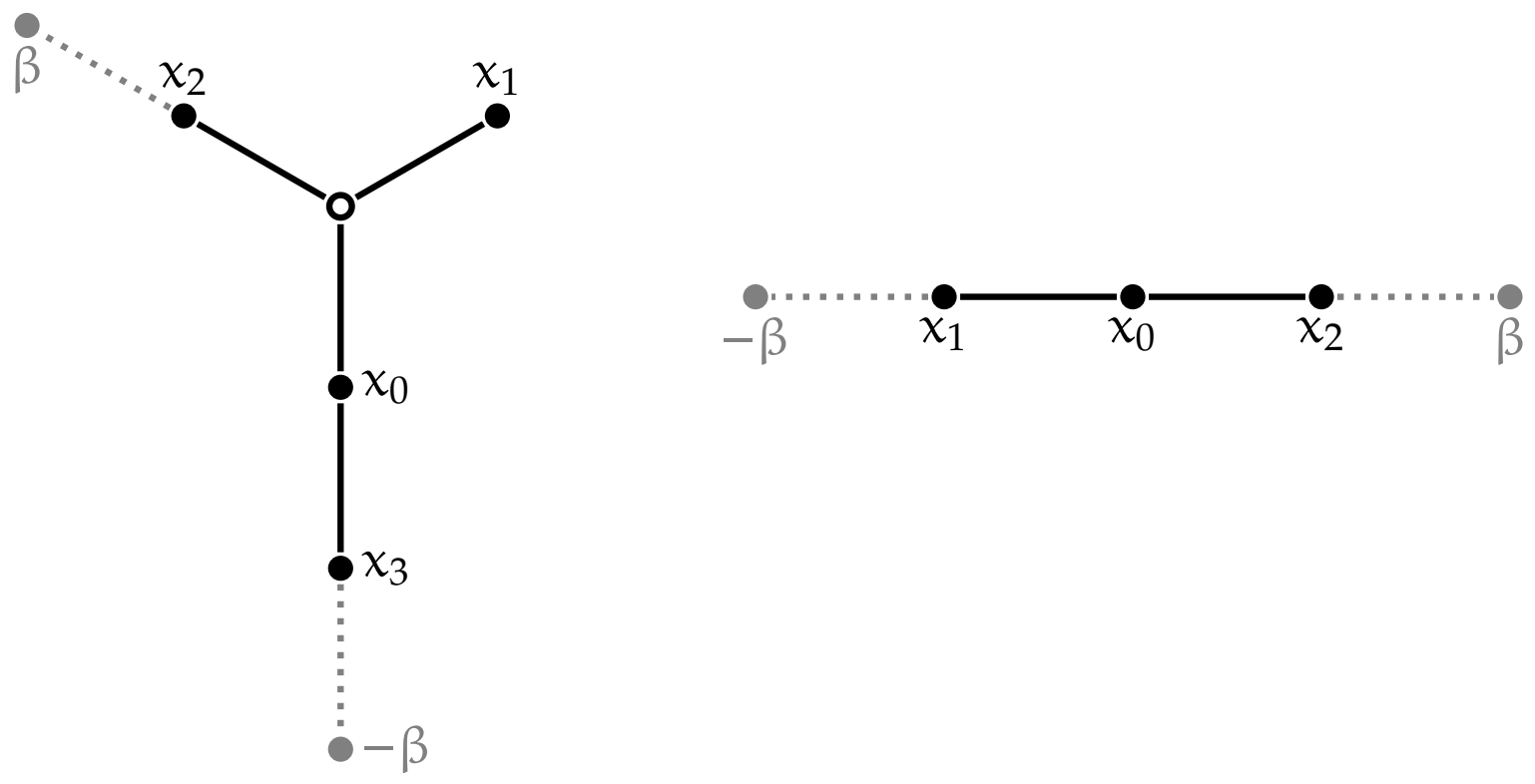
 
\end{appendices}

\clearpage

\printbibliography[heading=bibintoc]

\end{document}